\documentclass[11pt,a4paper,reqno]{amsart}
\usepackage{amsfonts,amsthm,amsmath,amscd,amssymb}
\usepackage{booktabs}
\usepackage[T1]{fontenc}
\usepackage{lmodern}
\usepackage[utf8]{inputenc}
\usepackage[mathscr]{eucal}
\usepackage{indentfirst}
\usepackage{graphicx,graphics}
\usepackage{pict2e}
\usepackage{float}
\usepackage{tikz}
\usetikzlibrary{shapes.geometric, positioning, calc, automata, arrows}
\usetikzlibrary{arrows.meta, bending}
\usetikzlibrary{decorations.pathmorphing, decorations.markings}
\usepackage{tikz-cd}
\usepackage{algorithm}
\usepackage{algpseudocode}
\usepackage[font=small,labelfont=bf]{caption}
\usepackage{subcaption}
\usepackage{epic}
\usepackage{stmaryrd}
\usepackage[symbol]{footmisc}
\usepackage[normalem]{ulem}
\numberwithin{equation}{section}
\usepackage[margin=2.9cm]{geometry}
\allowdisplaybreaks
\usepackage{multirow}
\usepackage{multicol}
\usepackage{rotating}
\usepackage{verbatim}
\usepackage{mathtools}

\usepackage{slashed}
\usepackage{setspace}
\usepackage{enumerate}
\usepackage{accents}
\usepackage{pdflscape}

\usepackage{appendix}
\RequirePackage{doi}
\usepackage{cite}

\theoremstyle{plain}
\newtheorem{theorem}{Theorem}[section]
\newtheorem{lemma}[theorem]{Lemma}

\newtheorem{proposition}[theorem]{Proposition}

\theoremstyle{definition}
\newtheorem{definition}[theorem]{Definition}
\newtheorem{remark}[theorem]{Remark}
\newtheorem{example}[theorem]{Example}

\newcommand\norm[1]{\lVert#1\rVert}

\DeclarePairedDelimiterX{\inp}[2]{\langle}{\rangle}{#1, #2}
\providecommand{\<}{\langle}
\renewcommand{\<}{\langle}
\providecommand{\>}{\rangle}
\renewcommand{\>}{\rangle}

\newcommand\myeq{\mathrel{\overset{\makebox[0pt]{\mbox{\normalfont\tiny\sffamily def}}}{=}}}

\newcommand{\cC}{{\mathcal C}}

\newcommand{\cE}{{\mathcal E}}
\newcommand{\cF}{{\mathcal F}}

\newcommand{\cL}{{\mathcal L}}

\newcommand{\cO}{{\mathcal O}}

\newcommand{\cV}{{\mathcal V}}

\newcommand{\cZ}{{\mathcal Z}}

\newcommand{\spec}{{\mathrm{Spec}}}
\newcommand{\diag}{\mathrm{diag}}
\newcommand{\coker}{\mathrm{coker}}

\newcommand{\Hom}{{\rm{Hom}}}

\newcommand{\ovl}{\overline}

\newcommand{\id}{\mathrm{Id}}
\newcommand{\re}{\mathrm{Re}}
\newcommand{\im}{\mathrm{im}}
\newcommand{\Vect}{\mathrm{Vect}}

\newcommand{\rank}{{\mathrm{rank}}}

\newcommand{\tr}{{\mathrm{Tr}}}

\newcommand{\Aut}{\mathrm{Aut}}
\newcommand{\Hol}{\mathrm{Hol}}
\newcommand{\covol}{\mathrm{covol}}
\newcommand{\Det}{\mathrm{Det}}

\newcommand{\ba}{\begin{eqnarray}}
	\newcommand{\na}{\end{eqnarray}}
\newcommand{\ban}{\begin{eqnarray*}}
	\newcommand{\nan}{\end{eqnarray*}}

\providecommand{\C}{{\mathbb C}}\renewcommand{\C}{{\mathbb C}}

\providecommand{\Q}{{\mathbb Q}}\renewcommand{\Q}{{\mathbb Q}}
\providecommand{\R}{{\mathbb R}}\renewcommand{\R}{{\mathbb R}}
\providecommand{\Z}{{\mathbb Z}}\renewcommand{\Z}{{\mathbb Z}}

\renewcommand{\thefootnote}{\fnsymbol{footnote}}

\makeatletter
\g@addto@macro{\endabstract}{\@setabstract}
\newcommand{\authorfootnotes}{\renewcommand\thefootnote{\@fnsymbol\c@footnote}}%
\makeatother

\makeatletter

\@namedef{subjclassname@2020}{%
	\textup{2020} Mathematics Subject Classification}
\makeatother

\title[]{Characteristic Classes, Twisted Laplacians, and \\ Equivariant Torsion of Graph Lifts}

\subjclass[2020]{05C50, 55R40, 57R20, 58J52, 57M15}

\keywords{Self-loop graphs, A\c{c}{\i}kme\c{s}e lift, characteristic classes, vector-bundle Laplacian, equivariant analytic torsion, 1-orbifolds}

\begin{document}

	\begin{center}
		\vspace{-1cm}
		\maketitle
		\normalsize
		\authorfootnotes
		Johnny Lim

		\par \medskip

		{\small School of Mathematical Sciences, Universiti Sains Malaysia, Penang, Malaysia}\par \bigskip

	\end{center}

	\address{School of Mathematical Sciences, Universiti Sains Malaysia, Penang, Malaysia}
	\email{johnny.lim@usm.my}

	%%%%%%%%%%%%%%%%%%%%%%%%%%%%%%%%%%%%%%%%%%%%%%%%%%%%%%%%%%%%%%%%%%%%%%%%%%%%%%%%%%%%%%%%%%%%%%%%%%%%

	\begin{abstract}
Let $G$ be a connected graph and let $\tau$ be a signing of its edges. We express the equivariant analytic torsion of a twisted A\c{c}{\i}kme\c{s}e lift as a ratio of weighted covolumes of its integral cycle lattices. We give a family of cospectral signed Laplacians for which a single self-loop separates the torsions at every positive weight. For a known graph, $b_1(G)$ exact torsion values at the common weight $1/2$ determine the first Stiefel--Whitney class of the associated real line bundle. For a finite group $\Gamma$, we prove that the torsion at a nonidentity element detects whether its conjugacy class meets the holonomy subgroup. For $\Gamma=Q_8$ this determines the subgroup, whereas the higher Borel characteristic classes of an equivariant bundle are determined by the representation at the fixed vertex.
	\end{abstract}

	%%%%%%%%%%%%%%%%%%%%%%%%%%%%%%%%%%%%%%%%%%%%%%%%%%%%%%%%%%%%%%%%%%%%%%%%%%%%%%%%%%%%%%%%%%%%%%%%%%%%
	\section{Introduction}
	\label{Sect.1}
	%%%%%%%%%%%%%%%%%%%%%%%%%%%%%%%%%%%%%%%%%%%%%%%%%%%%%%%%%%%%%%%%%%%%%%%%%%%%%%%%%%%%%%%%%%%%%%%%%%%%

Let $G$ be a finite connected simple graph of order $n$. Assigning a sign $\tau_e\in\{\pm1\}$ to every edge defines a flat real line bundle $\cL_\tau$ over $|G|$. Its first Stiefel--Whitney class is determined by the signs of cycles,
\[
(-1)^{\<w_1(\cL_\tau),[C]\>}=\prod_{e\in C}\tau_e.
\]
Thus, recovering $w_1(\cL_\tau)$ is equivalent to recovering the signing up to switching \cite[Proposition 3.2]{Zaslavsky1982}. We investigate which spectral data of an ordinary graph lift determine this class and, more generally, what they determine about the holonomy of a finite group connection.

The spectrum of the signed Laplacian alone is insufficient. For instance, the two signings of $K_8$ in \cite[Example 5.1]{CavaleriDonno2022} have cospectral adjacency matrices and are inequivalent even after switching and relabelling (see also \cite{GhorbaniEtAl2020}). Since $K_8$ is regular, their signed Laplacians are cospectral. Adding the same positive weight to all diagonal entries preserves this ambiguity. We shall vary the set of vertices at which the diagonal entries are changed.

For $\emptyset\neq S\subseteq V(G)$, attaching self-loops of weight $\gamma>0$ at $S$ gives the Laplacian $\cL(G_S;\gamma)=\cL(G)+\gamma\diag(\mathbf1_S)$ \cite{Acikmese2015,Lim2025,Lim2026}. A\c{c}{\i}kme\c{s}e's construction joins two copies of $G$ to a common vertex $v_*$ along $S$. We replace the two copies by the signed double cover of $G$ \cite{BiluLinial2006} and retain the edges to $v_*$. The resulting graph $\tilde G_{\tau,S}(\gamma)$ is connected for every signing. The involution $g$ interchanges the sheets and fixes $v_*$. The symmetric Laplacian block is independent of $\tau$, whereas the antisymmetric block is the positive definite matrix $\cL(G_S;\tau,\gamma)$. In particular, a self-loop on the base imposes a Dirichlet term on the antisymmetric block.

The determinant of a line bundle Laplacian admits a cycle-rooted spanning forest expansion due to Forman \cite{Forman1993} and Kenyon \cite{Kenyon2011}. We use Kenyon's Dirichlet formula for line bundles \cite[Theorem 7]{Kenyon2011}. His rank-two formula for an $\mathrm{SL}_2(\C)$-connection uses the quaternion determinant \cite[Theorem 9]{Kenyon2011}. For higher rank, the loop identities of Kassel and L\'evy \cite{KasselLevy2021} relate logarithmic determinants to holonomy. In our setting the cochain torsion gives the ratio
\begin{equation}\label{eq:intro-ratio}
T_{\mathrm{eq}}(\tilde G_{\tau,S}(\gamma);g)^2
=(2n+1)\frac{\det\cL(G_S;\gamma)}{\det\cL(G_S;\tau,\gamma)}.
\end{equation}
Proposition~\ref{prop:zeta-determinant-factorization} extends the untwisted resolvent formula of \cite[Theorem 5.8, (5.13)]{Lim2026} to signed lifts with a variable weight. Theorem~\ref{thm:lattice-covolume-torsion} expresses \eqref{eq:intro-ratio} in terms of the integral invariant and anti-invariant cycle lattices with the reciprocal conductance metric. The integral decomposition is a special case of the theory of dilated double covers \cite{RohrleZakharov2025,GhoshZakharov2023}. We give a direct construction using an invariant spanning tree and compare the resulting covolumes with the torsion.

Theorem~\ref{thm:coalescence-isospectrality} gives a characteristic polynomial identity for two triangles attached to a graph at distinct vertices. Equality of the two vertex-deleted Laplacian minors gives cospectrality for all uniform loop weights. Theorem~\ref{thm:single-pin} shows that placing one self-loop on a prescribed vertex of one triangle strictly separates the two torsions for every $\gamma>0$.

Recovery of cycle signs from labelled principal minors is well understood \cite{EngelSchneider1980,RisingEtAl2015,UrschelEtAl2017}. In particular, the proof of \cite[Proposition 1]{UrschelEtAl2017} uses a basis of induced cycles. Our inverse problem starts with torsion values. For each proper induced cycle $C$ in such a basis we take $S_C=V(G)\setminus V(C)$. The coefficient of $\gamma^{|S_C|}$ in the determinant difference in \eqref{eq:intro-ratio} records the sign of $C$. All coefficients of this difference are divisible by four. This yields a reconstruction from a single exact value at $\gamma=1/2$ for each basis cycle, with no limiting procedure or interpolation (Theorem~\ref{thm:cohomological-reconstruction}). For $G=C_n$ one self-loop suffices.

A graph has no ordinary cohomology in degrees at least two. To study higher characteristic classes we consider a lift with a finite group $\Gamma$ acting freely away from $v_*$. We use the Borel construction for the quotient graph of groups \cite{AdemLeidaRuan2007,Chiswell1976,Serre1980}. Restriction to $v_*$ identifies its cohomology in degrees at least two with that of $B\Gamma$. The rank and the nonidentity cochain heat supertraces of a flat equivariant bundle recover the character on the fixed fibre (Theorem~\ref{thm:orbifold-classes-supertrace}). This determines the higher classes, with the integral Euler class determined up to sign under global orientability. For complex bundles, Kim's classification \cite{Kim2017} also determines the topological equivariant bundle.

The torsion of the lift with trivial coefficients detects different information. Let $H_\tau$ denote the holonomy subgroup at a base vertex. For $a\neq 1_\Gamma$, Theorem~\ref{thm:class-detection} gives
\[
T_{\mathrm{eq}}(\tilde G_{\Gamma,\tau}(\gamma);a)<\sqrt{|\Gamma|n+1}
\quad\Longleftrightarrow\quad [a]_\Gamma\cap H_\tau\neq\emptyset.
\]
Here, $[a]_\Gamma$ denotes the conjugacy class of $a$. The proof uses walks on the lift with $v_*$ deleted, in the spirit of the monodromy formulas of Le Jan \cite{LeJan2017}. For $Q_8$ the four nonidentity conjugacy classes determine $H_\tau$, and the central involution alone detects trivial holonomy. In Theorem~\ref{thm:q8-lift-invariants}, the product of the four torsions isolates the determinant of the spinor Laplacian. The first Pontryagin class of the underlying real spinor bundle has order four and is independent of the voltage assignment.

This article is organized as follows. Section~\ref{Sect.2} fixes the conventions for connections, lifts and torsion. Section~\ref{Sect.3} studies the twisted Euler class and the weighted cycle lattices. Section~\ref{Sect.4} concerns cospectrality and reconstruction. Section~\ref{Sect.5} introduces the Borel classes and holonomy of finite group lifts.

	%%%%%%%%%%%%%%%%%%%%%%%%%%%%%%%%%%%%%%%%%%%%%%%%%%%%%%%%%%%%%%%%%%%%%%%%%%%%%%%%%%%%%%%%%%%%%%%%%%%%
	\section{Preliminaries and Definitions}
	\label{Sect.2}
	%%%%%%%%%%%%%%%%%%%%%%%%%%%%%%%%%%%%%%%%%%%%%%%%%%%%%%%%%%%%%%%%%%%%%%%%%%%%%%%%%%%%%%%%%%%%%%%%%%%%

Let $G=(V,E^\circ)$ be a finite simple undirected graph with $V=\{1,\ldots,n\}$ and $m=|E^\circ|$. Write $A(G)$ and $D(G)=\diag(d_1,\ldots,d_n)$ for its adjacency and degree matrices. Each edge $\{u,v\}$ gives two elements $e=(u,v)$ and $\bar e=(v,u)$ of $\vec E^\circ$. A reference orientation $E^\circ_{\mathrm{or}}$ contains exactly one of them. We use the conventions of \cite{Biggs1993,BrouwerHaemers2011} for graphs and \cite{KobayashiNomizu1963,KobayashiNomizu1969,MilnorStasheff1974} for bundles and characteristic classes.

	\subsection{Self-loop Laplacians and flat discrete vector bundles}
	\label{Subsect.2.1}

	Let $S \subseteq V$ be a subset of vertices of cardinality $\sigma := |S|$. Forming $G_S$ from $G$ by attaching one self-loop at every vertex in $S$, let $s = (s_1, \dots, s_n)^\top \in \{0, 1\}^n$ denote the loop vector defined by $s_i = 1$ if $i \in S$ and $s_i = 0$ if $i \notin S$, so that $s^\top s = \sigma$. Let $e_i \in \R^n$ denote the $i$-th standard basis vector and $\mathbf{1}_n = (1, \dots, 1)^\top \in \R^n$ the all-ones vector.

	\begin{definition}\label{def:self-loop-lap}
		\cite{Acikmese2015,Chung1997,Lim2026} Let $G = (V, E^\circ)$ be a simple graph of order $n$, and let $S \subseteq V$. The (unnormalized) Laplacian matrix of $G$ is $\cL(G) = D(G) - A(G)$. The Laplacian matrix of the self-loop graph $G_S$ is defined by
		\begin{equation}\label{eq:base-self-loop-lap}
			\cL(G_S) = \cL(G) + \sum_{i \in S} e_i e_i^\top = \cL(G) + \diag(s).
		\end{equation}
		More generally, for a loop weight parameter $\gamma > 0$, the $\gamma$-weighted self-loop Laplacian is defined by
		\begin{equation}\label{eq:gamma-self-loop-lap}
			\cL(G_S; \gamma) = \cL(G) + \gamma \diag(s).
		\end{equation}
		Following \cite[Definition 2.2]{Lim2026}, $G_S$ is said to be \emph{pseudo-connected} if every connected component of $G$ has nonempty intersection with $S$.
	\end{definition}

	By \cite[Lemma 2.3]{Lim2026} (strengthening \cite{Acikmese2015}), $\cL(G_S)$ is positive definite if and only if $G_S$ is pseudo-connected; the same quadratic-form argument on $x^\top \cL(G_S; \gamma) x = \sum_{\{i,j\} \in E^\circ} (x_i - x_j)^2 + \gamma \sum_{i \in S} x_i^2$ shows that $\cL(G_S; \gamma)$ is positive definite for every $\gamma > 0$ if and only if $G_S$ is pseudo-connected.

	Viewed as a $1$-dimensional CW complex $|G|$, a finite connected simple graph $G$ has $k$-th cellular cochain group $C^k(G; R) = 0$ and $k$-th singular cohomology group $H^k(G; R) = 0$ for every coefficient ring $R$ and every integer $k \ge 2$, while its first Betti number is $b_1(G) = \rank\, H_1(G; \Z) = m - n + c(G)$, where $c(G)$ denotes the number of connected components of $G$ \cite[Chapter 4]{Biggs1993}. If $G$ is connected, its fundamental group $\pi_1(|G|, v_0)$ is isomorphic to the free group $F_{b_1(G)}$ on $b_1(G)$ generators \cite[Section I.2.2]{Serre1980}.

	We next formulate discrete connections and vector-bundle Laplacians on $G$ following Gross and Tucker \cite{GrossTucker1977}, Zaslavsky \cite{Zaslavsky1982}, Forman \cite{Forman1993}, and Kenyon \cite{Kenyon2011}.

	\begin{definition}\label{def:graph-connection}
		\cite{GrossTucker1977,Kenyon2011} Let $G = (V, E^\circ)$ be a simple graph and let $K$ be a topological group (in particular, $K = O(r)$, $SO(r)$, $U(r)$, or a finite group $\Gamma$).
		\begin{enumerate}[(i)]
			\item A \emph{$K$-connection} (or \emph{$K$-voltage assignment}) on $G$ is a map $g : \vec{E}^\circ \to K$, written $(u, v) \mapsto g_{uv}$, satisfying the inversion condition
			\begin{equation}\label{eq:connection-inv}
				g_{vu} = g_{uv}^{-1} \quad \text{for all } (u, v) \in \vec{E}^\circ.
			\end{equation}
			\item Two $K$-connections $g, g' : \vec{E}^\circ \to K$ are \emph{gauge equivalent} if there exists a vertex map $\eta : V \to K$ such that
			\begin{equation}\label{eq:gauge-equiv}
				g'_{uv} = \eta_u g_{uv} \eta_v^{-1} \quad \text{for all } (u, v) \in \vec{E}^\circ.
			\end{equation}
			\item For any directed walk $W = (u_0, u_1, \dots, u_\ell)$ in $G$, the \emph{parallel transport} (or \emph{holonomy} when $u_\ell = u_0$) along $W$ is the ordered product
			\begin{equation}\label{eq:holonomy-def}
				\Hol_g(W) := g_{u_0 u_1} g_{u_1 u_2} \cdots g_{u_{\ell-1} u_\ell} \in K.
			\end{equation}
		\end{enumerate}
	\end{definition}

With the convention in \eqref{eq:holonomy-def}, $g_{uv}$ acts on column vectors from the fibre at $v$ to the fibre at $u$. A gauge change multiplies the product on the left by $\eta_{u_0}$ and on the right by $\eta_{u_\ell}^{-1}$. Trivializing the connection on a spanning tree of a connected graph identifies gauge classes with $\Hom(\pi_1(|G|,v_0),K)/K$ by simultaneous conjugation of the remaining edge labels \cite[Theorem 3.3 and Corollary 3.5]{CavaleriDonno2022}, \cite[Section 3.1]{Kenyon2011}. For $K=O(1)=\{\pm1\}$, the connection is a signing $\tau$ and the corresponding flat real line bundle is denoted by $\cL_\tau$.

	\begin{definition}\label{def:bundle-laplacian}
		\cite{Forman1993,Kenyon2011,Zaslavsky1982} Let $\mathbb{F} \in \{\R, \C\}$ and let $K \subseteq U(r)$ (with $K \subseteq O(r)$ when $\mathbb{F} = \R$). Let $\cE = (V \times \mathbb{F}^r, g)$ be a rank-$r$ unitary (or orthogonal) discrete vector bundle over $G$ equipped with connection $g : \vec{E}^\circ \to K$. Equip the $0$-cochain space $C^0(G; \cE) = \bigoplus_{u \in V} \mathbb{F}^r \cong \mathbb{F}^{rn}$ and the oriented $1$-cochain space $C^1(G; \cE) = \bigoplus_{e \in E^\circ_{\mathrm{or}}} \mathbb{F}^r \cong \mathbb{F}^{rm}$ with their standard Euclidean (or Hermitian) inner products.
		\begin{enumerate}[(i)]
			\item The \emph{twisted coboundary} $d_0^g : C^0(G; \cE) \to C^1(G; \cE)$ is defined on $\psi = (\psi_u)_{u \in V} \in C^0(G; \cE)$ by
			\begin{equation}\label{eq:twisted-d0}
				(d_0^g \psi)_{(u,v)} = \psi_u - g_{uv} \psi_v, \quad (u, v) \in E^\circ_{\mathrm{or}}.
			\end{equation}
			\item The \emph{vector-bundle Laplacian} $\cL(G; \cE) = (d_0^g)^* d_0^g : C^0(G; \cE) \to C^0(G; \cE)$ acts on $\psi \in C^0(G; \cE)$ by
			\begin{equation}\label{eq:bundle-lap-action}
				(\cL(G; \cE)\psi)_u = \sum_{v : \{u,v\} \in E^\circ} (\psi_u - g_{uv}\psi_v), \quad u \in V.
			\end{equation}
			\item Given $S \subseteq V$ and $\gamma > 0$, the \emph{self-loop vector-bundle Laplacian} is defined by
			\begin{equation}\label{eq:self-loop-bundle-lap}
				\cL(G_S; \cE, \gamma) = \cL(G; \cE) + \gamma (\diag(s) \otimes I_r),
			\end{equation}
			and we write $\cL(G_S; \cE) := \cL(G_S; \cE, 1)$. In the rank-$1$ orthogonal case $K = O(1)$ with signing $\tau : E^\circ \to \{\pm 1\}$, we write $\cL(G; \tau)$, $\cL(G_S; \tau)$, and $\cL(G_S; \tau, \gamma)$.
		\end{enumerate}
	\end{definition}

Under a gauge transformation $g'_{uv} = \eta_u g_{uv} \eta_v^{-1}$ with $\eta_u \in K \subseteq U(r)$, the block-diagonal unitary operator $D_\eta = \bigoplus_{u \in V} \eta_u$ satisfies $\cL(G_S; \cE', \gamma) = D_\eta \cL(G_S; \cE, \gamma) D_\eta^*$, so the spectrum $\spec(\cL(G_S; \cE, \gamma))$ depends only on the gauge equivalence class of $g$ \cite[Section 3.1]{Kenyon2011}.

	\begin{definition}\label{def:1d-classes}
		\cite{CheegerSimons1985,MilnorStasheff1974} Let $G = (V, E^\circ)$ be a finite simple graph.
		\begin{enumerate}[(i)]
\item For a flat $O(r)$-bundle $\cE = (\R^r, g)$ on $G$, its \emph{first Stiefel--Whitney class} $w_1(\cE) \in H^1(G; \Z_2) \cong \Hom(H_1(G; \Z), \Z_2)$ is the cohomology class of the cellular $1$-cocycle $\bar{w}_1 \in C^1(G; \Z_2)$ defined on $e = (u, v) \in E^\circ_{\mathrm{or}}$ by $(-1)^{\bar{w}_1(e)} = \det(g_{uv}) \in \{\pm 1\}$ \cite[Section 12]{MilnorStasheff1974}. For $r = 1$ and $\tau : E^\circ \to \{\pm 1\}$, $\<w_1(\cL_\tau), [C]\> \equiv \sum_{e \in C} \bar{w}_1(e) \pmod 2$ for every cycle $C$ in $G$, so $w_1(\cL_\tau) = 0$ if and only if $(G, \tau)$ is balanced in the sense of Zaslavsky \cite[Corollary 3.3]{Zaslavsky1982}.
			\item For a flat $O(1)$-line bundle $\cL_\tau \to G$, let $\Z_\tau$ denote the local coefficient system of integers on $|G|$ twisted by the orientation character $\tau : \pi_1(|G|) \to \Aut(\Z) = \{\pm 1\}$. Associated to the short exact sequence of local coefficient systems
			\begin{equation}\label{eq:bockstein-seq}
				0 \longrightarrow \Z_\tau \stackrel{\times 2}{\longrightarrow} \Z_\tau \longrightarrow \Z_2 \longrightarrow 0,
			\end{equation}
let $\beta_\tau:H^0(G;\Z_2)\to H^1(G;\Z_\tau)$ be the connecting homomorphism. The \emph{twisted integral Euler class} is $e(\cL_\tau)=\beta_\tau(1)$, where $1$ is constant on every component \cite{Melikhov2009,Whitehead1978}. We verify the identification with the Euler class in Proposition~\ref{thm:snf-euler-1d}.
			\item For a flat $U(r)$-bundle $\cE = (\C^r, g)$ on $G$, its \emph{holonomy character} (or \emph{flat degree-two Cheeger--Simons character}; cf.\ \cite[Section 1, Theorem 1.1, and Section 2]{CheegerSimons1985} on smooth manifolds) is the cohomology class $\hat{c}_1(\cE) \in H^1(|G|; \R/\Z) \cong \Hom(H_1(G; \Z), \R/\Z)$ defined on each oriented $1$-cycle $C$ in $G$ by $\exp(2\pi\sqrt{-1}\<\hat{c}_1(\cE), [C]\>) = \det(\Hol_g(C)) \in U(1)$. When $r = 1$ and $g_{uv} = e^{\sqrt{-1}\theta_{uv}}$ ($\theta_{vu} = -\theta_{uv} \in \R$), $\<\hat{c}_1(\cL_\theta), [C]\> \equiv \frac{1}{2\pi}\sum_{e \in C} \theta_e \pmod{\Z}$, where the edge angles follow the orientation of $C$.
		\end{enumerate}
	\end{definition}

	\subsection{Twisted and \texorpdfstring{$\Gamma$}{Gamma}-branched A\c{c}{\i}kme\c{s}e lifts}
	\label{Subsect.2.2}

	We recall the untwisted A\c{c}{\i}kme\c{s}e lift $\tilde{G}$ of a self-loop graph $G_S$ \cite[Definition 2.4]{Lim2026}, and extend it first to $O(1)$-twisted $2$-sheeted lifts (incorporating the signed $2$-lift construction of Bilu and Linial \cite{BiluLinial2006}) and then to general finite-group $\Gamma$-branched lifts (combining permutation voltage lifts \cite{GrossTucker1977} with central vertex cones).

	\begin{definition}\label{def:twisted-gamma-lifts}
		\cite{Acikmese2015,BiluLinial2006,GrossTucker1977,Lim2026} Let $G_S$ be a self-loop graph of order $n$ with $\sigma = |S| \ge 1$.
		\begin{enumerate}[(i)]
			\item Let $\tau : E^\circ \to \{\pm 1\}$ be a signing on $G$. The \emph{$\tau$-twisted A\c{c}{\i}kme\c{s}e lift} $\tilde{G}_\tau = (\tilde{V}, \tilde{E}_\tau)$ is the simple undirected graph of order $2n + 1$ with vertex set
			\[
			\tilde{V} = \{1, \dots, n\} \sqcup \{v_*\} \sqcup \{1', \dots, n'\} \quad (v_* := n + 1,\; i' := i + n + 1),
			\]
			and edge set $\tilde{E}_\tau$ defined by:
			\begin{enumerate}[(a)]
				\item for each $\{i, j\} \in E^\circ$ with $\tau_{ij} = +1$, include $\{i, j\}$ and $\{i', j'\}$ in $\tilde{E}_\tau$;
				\item for each $\{i, j\} \in E^\circ$ with $\tau_{ij} = -1$, include $\{i, j'\}$ and $\{i', j\}$ in $\tilde{E}_\tau$;
				\item for each $i \in S$, include $\{i, v_*\}$ and $\{v_*, i'\}$ in $\tilde{E}_\tau$.
			\end{enumerate}
			When $\tau \equiv +1$, $\tilde{G}_{+1} = \tilde{G}$ coincides with the A\c{c}{\i}kme\c{s}e lift \cite[Definition 2.4]{Lim2026}. Assigning edge weight $\gamma > 0$ to the $2\sigma$ edges incident with $v_*$ and weight $1$ to all $2m$ edges arising from $E^\circ$ defines the edge-weighted lift $\tilde{G}_\tau(\gamma)$.
\item More generally, let $\Gamma$ be a finite group and let $\tau : \vec{E}^\circ \to \Gamma$ be a $\Gamma$-connection ($\tau_{ji} = \tau_{ij}^{-1}$). The \emph{$\Gamma$-branched A\c{c}{\i}kme\c{s}e lift} $\tilde{G}_{\Gamma, \tau} = (\tilde{V}_\Gamma, \tilde{E}_{\Gamma, \tau})$ is the simple undirected graph of order $|\Gamma|n + 1$ with vertex set $\tilde{V}_\Gamma = (V \times \Gamma) \sqcup \{v_*\}$ and edge set $\tilde{E}_{\Gamma, \tau}$ consisting of $\{(i, h), (j, h\tau_{ij})\}$ for every $(i, j) \in \vec{E}^\circ$ and $h \in \Gamma$, together with $\{(i, h), v_*\}$ for every $i \in S$ and $h \in \Gamma$. Left multiplication $a \cdot (i, h) := (i, ah)$ and $a \cdot v_* := v_*$ ($a \in \Gamma$) defines a faithful left $\Gamma$-action by graph automorphisms on $\tilde{G}_{\Gamma, \tau}$ fixing $v_*$ and acting freely on $V \times \Gamma$ and on $\tilde{E}_{\Gamma, \tau}$. This action is graphical in the sense of \cite[Definition 1.4]{Kim2017}. Each edge has endpoints in distinct vertex orbits, so no group element interchanges its endpoints. We write $\tilde G_{\Gamma,\tau}(\gamma)$ when each edge at $v_*$ has conductance $\gamma$ and all other edges have conductance one. When comparing loop sets we include $S$ in the subscript of the lift.
		\end{enumerate}
	\end{definition}

	When $\Gamma = \Z_2 = \{1, g\}$ ($g^2 = 1$), $\tilde{G}_{\Z_2, \tau}$ is canonically isomorphic to $\tilde{G}_\tau$ via $(i, 1) \mapsto i$ and $(i, g) \mapsto i'$. Let $T \in O(2n + 1)$ be the permutation matrix of the involution $g$ swapping $i \leftrightarrow i'$ and fixing $v_*$ \cite[eq.~(3.2)]{Lim2026}. Under the orthogonal matrix $U = (U_-, U_+) \in O(2n + 1)$ of \cite[Theorem 3.5]{Lim2026}, a direct block multiplication paralleling \cite[Theorem 3.5(ii)]{Lim2026} (with off-diagonal sheet coupling $\pm 1$ from $\tau_{ij} = \pm 1$ adding in $(\R^{\tilde{V}})^+$ and subtracting with sign $\tau_{ij}$ in $(\R^{\tilde{V}})^-$) yields the orthogonal isotypic decomposition
	\begin{equation}\label{eq:twisted-isotypic}
		U^\top \cL(\tilde{G}_\tau(\gamma)) U = \begin{pmatrix} \cL(G_S; \tau, \gamma) & 0 \\ 0 & M_{\mathrm{sym}}(G_S; \gamma) \end{pmatrix}, \quad M_{\mathrm{sym}}(G_S; \gamma) := \begin{pmatrix} 2\gamma\sigma & -\sqrt{2}\gamma s^\top \\ -\sqrt{2}\gamma s & \cL(G_S; \gamma) \end{pmatrix}.
	\end{equation}
In particular, the symmetric block $M_{\mathrm{sym}}(G_S; \gamma)$ is completely independent of the signing $\tau$. At $\gamma = 1$, we write $M_{\mathrm{sym}}(G_S) := M_{\mathrm{sym}}(G_S; 1)$, matching \cite[eq.~(3.10)]{Lim2026}. More generally, by the representation-quotient decomposition of $\Gamma$-equivariant operators \cite[Proposition 2.6(2), (2.15)]{BandBerkolaikoJoynerLiu2026} and Peter--Weyl decomposition of the left regular representation $\C[\Gamma] \cong \bigoplus_{\rho \in \widehat{\Gamma}} V_\rho^{\oplus \dim \rho}$ \cite[Section 2.4]{Serre1977}, the Laplacian of $\tilde{G}_{\Gamma, \tau}$ splits over $\C$ as
	\begin{equation}\label{eq:peter-weyl-split}
		\cL(\tilde{G}_{\Gamma, \tau}) \cong_{\mathrm{unit}} M_{\mathrm{sym}}^{(|\Gamma|)}(G_S) \oplus \bigoplus_{\substack{\rho \in \widehat{\Gamma} \\ \rho \neq \rho_{\mathrm{triv}}}} \cL(G_S; \cE_\rho)^{\oplus \dim \rho}, \quad M_{\mathrm{sym}}^{(|\Gamma|)}(G_S) := \begin{pmatrix} |\Gamma|\sigma & -\sqrt{|\Gamma|}s^\top \\ -\sqrt{|\Gamma|}s & \cL(G_S) \end{pmatrix},
	\end{equation}
	where $\cE_\rho$ is the flat unitary bundle on $G$ with connection $g_{ij} = \rho(\tau_{ij}) \in U(\dim \rho)$, because $(V_\rho)^\Gamma = \{0\}$ annihilates the fixed-point coordinate $v_*$ for every non-trivial irreducible representation $\rho \in \widehat{\Gamma}$.

	\subsection{Graph orbifolds, graphs of groups, and Borel characteristic classes}
	\label{Subsect.2.3}

	Throughout this paper, we use the term \emph{$1$-orbifold} (or \emph{graph orbifold}) for the quotient of a finite graph by a finite group acting without edge inversions, modeled combinatorially by its Bass--Serre graph of finite groups \cite[Chapter 1]{AdemLeidaRuan2007}, \cite{Chiswell1976}, \cite[Part I]{Serre1980} (noting that vertices of valence at least three carry no classical $1$-manifold orbifold interval chart), and we take its cohomology to be that of its Borel classifying space.

	\begin{definition}\label{def:orbifold-cohomology}
\cite{AdemLeidaRuan2007,AtiyahSegal1968,Chiswell1976,Kim2017,Serre1980} Let $\mathbf{Y} = (Y, \{\Gamma_v\}_{v \in V(Y)}, \{\Gamma_e\}_{e \in E(Y)})$ be a finite connected graph of finite groups, consisting of a finite connected graph $Y = (V(Y), E(Y))$ (allowing multiple edges), finite vertex and edge groups $\Gamma_v$ and $\Gamma_e$ ($\Gamma_{\bar{e}} = \Gamma_e$), and injective group homomorphisms $\iota_e : \Gamma_e \hookrightarrow \Gamma_{o(e)}$ into the initial vertex group $o(e)$ of each oriented edge $e$ \cite[Section I.5.1]{Serre1980}. Let $\pi_1^{\mathrm{orb}}(\mathbf{Y})$ denote its fundamental group in the sense of Bass--Serre theory and $\widetilde{Y}$ its universal covering tree, on which $\pi_1^{\mathrm{orb}}(\mathbf{Y})$ acts without inversions with quotient $Y$.
		\begin{enumerate}[(i)]
			\item When a finite group $\Gamma$ acts without edge inversions on a finite connected graph $\tilde{\Gamma}$, the quotient $\cO = [\tilde{\Gamma} / \Gamma]$ defines a graph of finite groups over $Y = \tilde{\Gamma} / \Gamma$ whose vertex and edge groups are the stabilizers $\Gamma_{\tilde{v}}$ and $\Gamma_{\tilde{e}}$ of chosen orbit representatives, with $\pi_1^{\mathrm{orb}}(\cO)$ fitting into the short exact sequence $1 \to \pi_1(|\tilde{\Gamma}|) \to \pi_1^{\mathrm{orb}}(\cO) \to \Gamma \to 1$. Its \emph{classifying space} is the Borel homotopy quotient
			\begin{equation}\label{eq:borel-space}
				B\cO := E\Gamma \times_\Gamma |\tilde{\Gamma}| \simeq B\pi_1^{\mathrm{orb}}(\cO),
			\end{equation}
and for any coefficient ring $R$, the \emph{orbifold (equivariant Borel) cohomology} of $\cO$ is defined by $H^*_{\mathrm{orb}}(\cO; R) := H^*_\Gamma(|\tilde{\Gamma}|; R) = H^*(B\cO; R)$ \cite[Example 2.11]{AdemLeidaRuan2007}, \cite{AtiyahSegal1968}. The rational \emph{orbifold Euler characteristic} of $\mathbf{Y}$ is $\chi^{\mathrm{orb}}(\mathbf{Y}) := \sum_{v \in V(Y)} \frac{1}{|\Gamma_v|} - \sum_{e \in E(Y)_{\mathrm{or}}} \frac{1}{|\Gamma_e|} \in \Q$ \cite{Wall1961}, \cite[Section II.2.9]{Serre1980}.
\item A \emph{rank-$r$ orthogonal (resp.\ unitary) orbibundle} $\cE$ over $\cO = [\tilde{\Gamma} / \Gamma]$ is a $\Gamma$-equivariant vector bundle $\cE \to |\tilde{\Gamma}|$ with structure group $K = O(r)$ (resp.\ $K = U(r)$). For the complex case, see \cite[Definition 2.3]{Kim2017}. Applying the Borel construction produces a genuine topological $K$-bundle $E\Gamma \times_\Gamma \cE \to B\cO$, and the \emph{orbifold characteristic classes} of $\cE$ are defined as its classical characteristic classes in Borel cohomology \cite[Section 2.3, after Definition 2.28]{AdemLeidaRuan2007}.
			\begin{equation}\label{eq:orbifold-classes}
				\begin{aligned}
					w_k^{\mathrm{orb}}(\cE) &:= w_k(E\Gamma \times_\Gamma \cE) \in H^k_{\mathrm{orb}}(\cO; \Z_2), \\
					c_k^{\mathrm{orb}}(\cE) &:= c_k(E\Gamma \times_\Gamma \cE) \in H^{2k}_{\mathrm{orb}}(\cO; \Z), \\
					p_k^{\mathrm{orb}}(\cE) &:= p_k(E\Gamma \times_\Gamma \cE) = (-1)^k c_{2k}^{\mathrm{orb}}(\cE \otimes_\R \C) \in H^{4k}_{\mathrm{orb}}(\cO; \Z), \\
					e^{\mathrm{orb}}(\cE) &:= e(E\Gamma \times_\Gamma \cE) \in H^r_{\mathrm{orb}}(\cO; \Z) \quad (\text{when } w_1^{\mathrm{orb}}(\cE) = 0 \text{ and } E\Gamma \times_\Gamma \cE \text{ is oriented}).
				\end{aligned}
			\end{equation}
		\end{enumerate}
	\end{definition}

For constant coefficients $R$, Chiswell's exact sequence \cite[Theorem 2]{Chiswell1976} contains the segment
\begin{equation}\label{eq:chiswell-seq}
\bigoplus_{e\in E(Y)_{\mathrm{or}}} H^{k-1}(B\Gamma_e;R)
\longrightarrow H^k_{\mathrm{orb}}(\mathbf Y;R)
\longrightarrow \bigoplus_{v\in V(Y)} H^k(B\Gamma_v;R)
\longrightarrow \bigoplus_{e\in E(Y)_{\mathrm{or}}} H^k(B\Gamma_e;R).
\end{equation}
	For the $\Gamma$-branched A\c{c}{\i}kme\c{s}e $1$-orbifold $\cO_{\Gamma, \tau} := [\tilde{G}_{\Gamma, \tau} / \Gamma]$, the quotient graph $Y = G *_S v_*$ is obtained from $G$ by adjoining the cone vertex $v_*$ connected to each $i \in S$, with $\Gamma_{v_*} = \Gamma$ and $\Gamma_v = \{1\}$ ($v \neq v_*$), $\Gamma_e = \{1\}$ for all $e \in E(Y)_{\mathrm{or}}$.

\subsection{Equivariant heat characters and cochain torsion}
	\label{Subsect.2.4}

Let a finite group $\Gamma$ act without edge inversions on a finite simple graph $\tilde\Gamma$. Orient one edge in each orbit and transport the orientation by $\Gamma$. Let $\cE$ be a flat unitary or orthogonal bundle whose $\Gamma$-action $\alpha$ preserves parallel transport and the fibre metric. For $a\in\Gamma$ the induced actions are
\[
(\rho_0(a)\psi)_u=\alpha_a(a^{-1}u)\psi_{a^{-1}u},\qquad
(\rho_1(a)\eta)_e=\alpha_a(o(a^{-1}e))\eta_{a^{-1}e}.
\]
They intertwine $d_0^{\cE}$ and its adjoint, so $\Delta_0^{\cE}=(d_0^{\cE})^*d_0^{\cE}$ and $\Delta_1^{\cE}=d_0^{\cE}(d_0^{\cE})^*$ are equivariant. For invariant positive edge conductances $c_e$, we multiply the row of $d_0^{\cE}$ at $e$ by $\sqrt{c_e}$, keeping the standard inner products.

	\begin{definition}\label{def:equiv-analytic-torsion}
In the setting above, let $P_{\ker \Delta_q^{\cE}}$ ($q \in \{0, 1\}$) denote the orthogonal projection onto $\ker \Delta_q^{\cE} \cong H^q(\tilde{\Gamma}; \cE)$, and write $(\Delta_q^{\cE})' := \Delta_q^{\cE}|_{(\ker \Delta_q^{\cE})^\perp}$.
		\begin{enumerate}[(i)]
			\item Extending \cite[Definition 5.1]{Lim2026} to both cochain degrees, the \emph{$q$-cochain equivariant heat character} ($q \in \{0, 1\}$) at time $t > 0$ and element $\gamma \in \Gamma$ is
			\begin{equation}\label{eq:q-heat-char}
				\chi_{q,t}^{\tilde{\Gamma}, \cE}(\gamma) \myeq \tr_{C^q(\tilde{\Gamma}; \cE)}\!\left(e^{-t\Delta_q^{\cE}} \rho_q(\gamma)\right).
			\end{equation}
			When $\cE = \underline{\R}$ is the trivial rank-$1$ bundle on $\tilde{G}_\tau$, $\chi_{0,t}^{\tilde{G}_\tau, \underline{\R}}(\gamma) = \chi_t^{\tilde{G}_\tau}(\gamma)$ recovers \cite[eq.~(5.5)]{Lim2026}.
			\item For $\gamma \in \Gamma$ and $\re(z) > 0$, the \emph{$q$-cochain equivariant spectral zeta function} (cf.\ \cite[Definition 7.1, Lemma 7.1 and Corollary 7.1]{LimWang2024}) is the Mellin transform
			\begin{equation}\label{eq:q-equiv-zeta}
				\begin{aligned}
					\zeta_{q, \gamma}(z; \tilde{\Gamma}, \cE)
					&\myeq \tr_{(\ker \Delta_q^{\cE})^\perp}\!\left(((\Delta_q^{\cE})')^{-z} \rho_q(\gamma)\right) \\
					&= \frac{1}{\Gamma(z)} \int_0^\infty t^{z-1} \left(\chi_{q,t}^{\tilde{\Gamma}, \cE}(\gamma) - \tr_{\ker \Delta_q^{\cE}}(\rho_q(\gamma))\right) dt,
				\end{aligned}
			\end{equation}
			which is an entire Dirichlet polynomial in $z$ because $(\ker \Delta_q^{\cE})^\perp$ is finite-dimensional.
\item We use the Ray--Singer sign convention \cite{RaySinger1971,LottRothenberg1991} for the finite cochain complex. For determinant metrics and their equivariant counterparts see \cite{BismutZhang1992} and \cite[Sections 1 and 2]{BismutZhang1994}. We define the \emph{equivariant analytic torsion} by
			\begin{equation}\label{eq:bz-torsion-def}
				\log T_{\mathrm{eq}}(\tilde{\Gamma}, \cE; \gamma) \myeq \frac{1}{2} \sum_{q=0}^1 (-1)^q q\, \zeta'_{q, \gamma}(0; \tilde{\Gamma}, \cE) = -\frac{1}{2} \zeta'_{1, \gamma}(0; \tilde{\Gamma}, \cE),
			\end{equation}
so that $(T_{\mathrm{eq}}(\tilde{\Gamma}, \cE; \gamma))^2 = \exp(-\zeta'_{1, \gamma}(0; \tilde{\Gamma}, \cE)) = \det_\zeta^\gamma((\Delta_1^{\cE})')$ coincides with the $\gamma$-equivariant regularized $\zeta$-determinant of $(\Delta_1^{\cE})'$ \cite[Definition 7.3]{LimWang2024}. When $\cE = \underline{\R}$, we write $T_{\mathrm{eq}}(\tilde{\Gamma}; \gamma) := T_{\mathrm{eq}}(\tilde{\Gamma}, \underline{\R}; \gamma)$. For complex coefficients \eqref{eq:bz-torsion-def} specifies the logarithm before exponentiation. With real coefficients the torsion is positive.
		\end{enumerate}
	\end{definition}

	For any positive semidefinite Hermitian matrix $A$, we write $\Det'(A) := \prod_{\lambda \in \spec(A) \setminus \{0\}} \lambda$ for the product of its positive eigenvalues counted with multiplicity (with the convention $\Det'(0) = 1$). Finally, if $\Lambda \subset V_{\R}$ is a full-rank lattice inside a finite-dimensional real inner-product space $(V_{\R}, \inp{\cdot}{\cdot})$ of rank $r \ge 0$, its \emph{covolume} is $\covol(\Lambda) := \sqrt{\det(\inp{b_i}{b_j})_{1 \le i,j \le r}}$ for any $\Z$-basis $\{b_1, \dots, b_r\}$ of $\Lambda$ (with $\covol(\{0\}) := 1$), which is independent of the choice of $\Z$-basis since every element of $GL_r(\Z)$ has determinant $\pm 1$ \cite[Chapter 1]{Cassels1997}.

	%%%%%%%%%%%%%%%%%%%%%%%%%%%%%%%%%%%%%%%%%%%%%%%%%%%%%%%%%%%%%%%%%%%%%%%%%%%%%%%%%%%%%%%%%%%%%%%%%%%%
	\section{Flat Bundles on Graphs and Equivariant Analytic Torsion}
	\label{Sect.3}
	%%%%%%%%%%%%%%%%%%%%%%%%%%%%%%%%%%%%%%%%%%%%%%%%%%%%%%%%%%%%%%%%%%%%%%%%%%%%%%%%%%%%%%%%%%%%%%%%%%%%

	Throughout this section, let $G = (V, E^\circ)$ be a connected simple graph of order $n = |V|$ and size $m = |E^\circ|$, with first Betti number $b_1(G) = m - n + 1$. We first record the topological classification of vector bundles over $|G|$ and determine the integral local-coefficient cohomology of the twisted coboundary operator associated with a flat $O(1)$-bundle.

	\begin{proposition}\label{prop:1d-classification}
		Let $G = (V, E^\circ)$ be a connected simple graph with geometric realization $|G|$.
		\begin{enumerate}[(i)]
			\item For every abelian coefficient group $A$ and every integer $k \ge 2$, $H^k(|G|; A) = 0$.
			\item Every complex vector bundle $\cE_{\C} \to |G|$ of rank $r \ge 1$ is topologically isomorphic to $|G| \times \C^r$, and $c_k(\cE_{\C}) = 0$ for all $k \ge 1$.
			\item Topological isomorphism classes of real vector bundles $\cE \to |G|$ of rank $r \ge 1$ are classified bijectively by the first Stiefel--Whitney class
			\begin{equation}\label{eq:w1-bijection}
				w_1 : \Vect_\R^r(|G|) \stackrel{\sim}{\longrightarrow} H^1(G; \Z_2) \cong \Z_2^{b_1(G)}.
			\end{equation}
			Moreover, $w_k(\cE) = 0$ for all $k \ge 2$, $p_k(\cE) = 0$ for all $k \ge 1$, and every oriented real vector bundle $\cE \to |G|$ ($w_1(\cE) = 0$) is topologically trivial, satisfies $e(\cE) = 0$ when $r \ge 2$, and admits a lift of its structure group from $SO(r)$ to $\mathrm{Spin}(r)$ for all $r \ge 2$.
		\end{enumerate}
	\end{proposition}

	\begin{proof}
Collapsing a spanning tree gives $|G|\simeq\bigvee^{b_1(G)} S^1$, which proves (i). Principal $K$-bundles are classified by $[|G|,BK]$ \cite[Theorem 7.4]{Mitchell2011}. These classes are $b_1(G)$-tuples in $\pi_1(BK)=\pi_0(K)$ modulo simultaneous conjugation. For $U(r)$ and $SO(r)$ the group of components is trivial. For $O(r)$ the determinant identifies it with $\Z_2$, and the resulting class is $w_1$. In particular, $\cL_\tau\oplus\underline{\R}^{r-1}$ realizes each prescribed class by the Whitney sum formula \cite[Section 4, Axiom 3]{MilnorStasheff1974}. The higher classes vanish by (i). The trivial oriented frame bundle has the product spin lift.
	\end{proof}

For a real line bundle, the Euler class can survive in degree one with local coefficients. We record how it occurs in the cokernel of the signed incidence matrix. The Smith factors follow from the incidence image in \cite[Proposition 9.7]{ReinerTseng2014}. For the unsigned incidence matrix ($\tau\equiv-1$), see \cite{GrossmanKulkarniSchochetman1995}.

\begin{proposition}\label{thm:snf-euler-1d}
		Let $G = (V, E^\circ)$ be a connected simple graph of order $n$ and size $m$, and let $\tau : E^\circ \to \{\pm 1\}$ be a signing with flat real line bundle $\cL_\tau \to |G|$ and local integer coefficient system $\Z_\tau$.
		\begin{enumerate}[(i)]
			\item If $w_1(\cL_\tau) = 0$, the invariant factors of $d_0^\tau \in \Z^{m \times n}$ are $(1, \dots, 1)$ ($n - 1$ ones). If $w_1(\cL_\tau) \neq 0$, the invariant factors of $d_0^\tau \in \Z^{m \times n}$ are $(1, \dots, 1, 2)$ ($n - 1$ ones and one $2$).
			\item The local-coefficient cohomology groups of $(G, \Z_\tau)$ are given by
			\begin{equation}\label{eq:local-cohom-Ztau}
				H^0(G; \Z_\tau) \cong \begin{cases} \Z, & w_1(\cL_\tau) = 0, \\ 0, & w_1(\cL_\tau) \neq 0, \end{cases} \qquad
				H^1(G; \Z_\tau) \cong \begin{cases} \Z^{b_1(G)}, & w_1(\cL_\tau) = 0, \\ \Z^{b_1(G)-1} \oplus \Z_2, & w_1(\cL_\tau) \neq 0. \end{cases}
			\end{equation}
\item If $w_1(\cL_\tau) = 0$, then $e(\cL_\tau) = 0$. If $w_1(\cL_\tau) \neq 0$, then $e(\cL_\tau) = \beta_\tau(1)$ is the unique nonzero $2$-torsion class in $H^1(G; \Z_\tau)$, represented in $\coker(d_0^\tau) = \Z^m / \im(d_0^\tau)$ by the integer $1$-cochain $\bar{e}_\tau \in \Z^m$ with $\bar{e}_\tau((u, v)) = \frac{1}{2}(1 - \tau_{uv}) \in \{0, 1\}$, satisfying $2\bar{e}_\tau = d_0^\tau \mathbf{1}_n$. In both cases $e(\cL_\tau)\bmod 2=w_1(\cL_\tau)$.
		\end{enumerate}
\end{proposition}

	\begin{proof}
With edge coefficients taken at the initial vertex, the cellular cochain complex is $\Z^n\xrightarrow{d_0^\tau}\Z^m$. In the balanced case, switching changes only row and column signs and reduces $d_0^\tau$ to the ordinary coboundary \cite[Corollary 3.3]{Zaslavsky1982}. Its rank is $n-1$, and a spanning tree gives a reduced minor of determinant $\pm1$ \cite[Propositions 4.3 and 5.3]{Biggs1993}. In the unbalanced case, \cite[Proposition 9.7]{ReinerTseng2014} gives
\[
\im (d_0^\tau)^\top=\{x\in\Z^n:\textstyle\sum_i x_i\in2\Z\}.
\]
The cokernel of the transpose is therefore $\Z_2$. Transposition preserves the nonzero Smith factors, which proves (i). Taking the kernel and cokernel of $d_0^\tau$ gives (ii).

Lifting $1$ to $\mathbf1_n$ in \eqref{eq:bockstein-seq} represents $\beta_\tau(1)$ by $\tfrac12d_0^\tau\mathbf1_n$. Its reduction on $(u,v)$ is $(1-\tau_{uv})/2\bmod 2$, the cocycle defining $w_1$. By (ii), this class vanishes in integral cohomology with local coefficients in the balanced case and generates the torsion subgroup otherwise.

For the universal real line over $\R P^\infty$, the cellular complex with sign coefficients starts with $\Z\xrightarrow{2}\Z\xrightarrow{0}\Z$. Thus, reduction modulo two gives an isomorphism $H^1(\R P^\infty;\Z_{\mathrm{sgn}})\cong H^1(\R P^\infty;\Z_2)$. The twisted Euler class reduces to the top Stiefel--Whitney class by reduction of the Thom class \cite{MilnorStasheff1974,Melikhov2009}. The universal Bockstein of $1$ has the same reduction. Naturality proves (iii).
	\end{proof}

For the signed lift of Definition~\ref{def:twisted-gamma-lifts}(i) with $S\ne\emptyset$, the involution $g$ fixes only $v_*$. We relate switching to isomorphisms of this lift.

	\begin{lemma}\label{lem:lift-gauge-cut}
		Let $G = (V, E^\circ)$ be a connected simple graph of order $n$, let $\emptyset \neq S \subseteq V$, and let $\gamma > 0$.
		\begin{enumerate}[(i)]
			\item For two signings $\tau, \tau' : E^\circ \to \{\pm 1\}$, there exists a $\Z_2$-equivariant weighted graph isomorphism $\Phi : \tilde{G}_\tau(\gamma) \stackrel{\sim}{\longrightarrow} \tilde{G}_{\tau'}(\gamma)$ fixing $v_*$ if and only if there exists $\varphi \in \Aut(G)$ with $\varphi(S) = S$ such that $\varphi^*(w_1(\cL_{\tau'})) = w_1(\cL_\tau)$ in $H^1(G; \Z_2)$.
			\item The graph $\tilde{G}_\tau$ is connected, and $v_*$ is a cut-vertex of $\tilde{G}_\tau$ if and only if $w_1(\cL_\tau) = 0$.
		\end{enumerate}
	\end{lemma}

	\begin{proof}
(i) In sheet coordinates every equivariant bijection fixing $v_*$ has the form $(i,h)\mapsto(\varphi(i),\eta_i h)$ for a permutation $\varphi$ and signs $\eta_i$. It preserves the cone edges precisely when $\varphi(S)=S$, and the remaining edges precisely when $\varphi\in\Aut(G)$ and $\tau'_{\varphi(i)\varphi(j)}=\eta_i\tau_{ij}\eta_j$. The latter sign condition is equivalent to equality of cycle signs \cite[Proposition 3.2]{Zaslavsky1982}.

(ii) A path from any vertex to $S$ lifts from either sheet and extends to $v_*$. After deleting $v_*$, the two sheets over a given vertex are connected exactly when a closed walk based there has negative sign. Such a walk exists precisely when $w_1(\cL_\tau)\ne0$.
	\end{proof}

Orient both lifts of each ordinary edge according to $E^\circ_{\mathrm{or}}$ and orient all cone edges towards $v_*$. Then, $g$ permutes the oriented edges $\tilde E_{\tau,\mathrm{or}}$ in $m+\sigma$ pairs. The weighted coboundary $d_{0,\gamma}:\R^{\tilde V}\to\R^{\tilde E_{\tau,\mathrm{or}}}$ is given by
	\[
	(d_{0,\gamma}\psi)_{(u,w)} = \psi_u - \psi_w
	\]
	on the $2m$ unit-weight edges and
	\[
	(d_{0,\gamma}\psi)_{(u,v_*)} = \sqrt{\gamma}(\psi_u - \psi_{v_*})
	\]
	on the $2\sigma$ edges incident with $v_*$, so that
	\[
	\Delta_0(\gamma) := d_{0,\gamma}^\top d_{0,\gamma} = \cL(\tilde{G}_\tau(\gamma)), \quad \Delta_1(\gamma) := d_{0,\gamma} d_{0,\gamma}^\top.
	\]
	Let $T \in O(2n + 1)$ and $T_1 \in O(2m + 2\sigma)$ denote the permutation matrices of $g$ on $\R^{\tilde{V}}$ and $\R^{\tilde{E}_{\tau,\mathrm{or}}}$, respectively. Following \cite[Definitions 7.1 and 7.3]{LimWang2024}, for any positive definite $g$-equivariant operator $A$ we write $\det_\zeta^g(A) := \exp(-\zeta'_{A,g}(0))$ for its $g$-equivariant regularized $\zeta$-determinant, where $\zeta_{A,g}(z) = \tr(A^{-z}\rho(g))$. For $p>0, \gamma>0,$ define
	\[
	\cZ_{\mathrm{eq}}(p, \gamma; \tau) := \frac{\det\big(p I_{n+1} + M_{\mathrm{sym}}(G_S; \gamma)\big)}{\det\big(p I_n + \cL(G_S; \tau, \gamma)\big)}.
	\]
For $\tau\equiv+1$ and $\gamma=1$, the resolvent identity below is \cite[Theorem 5.8, (5.13)]{Lim2026}. The signed case requires the antisymmetric determinant in the denominator.
	\begin{proposition}\label{prop:zeta-determinant-factorization}
		Let $G = (V, E^\circ)$ be a connected simple graph of order $n$ and size $m$, let $\emptyset \neq S \subseteq V$ ($\sigma = |S| \ge 1$), let $\gamma > 0$, and let $\tau : E^\circ \to \{\pm 1\}$.
		\begin{enumerate}[(i)]
			\item For all $t > 0$ and all $z \in \C$,
			\begin{equation}\label{eq:lefschetz-cochain}
				\chi_{0,t}^{\tilde{G}_\tau(\gamma)}(g) - \chi_{1,t}^{\tilde{G}_\tau(\gamma)}(g) = 1, \qquad \dim H^1_+(\tilde{G}_\tau; \R) = \dim H^1_-(\tilde{G}_\tau; \R) = b_1(G) + \sigma - 1,
			\end{equation}
			and $\zeta_{1,g}(z; \tilde{G}_\tau(\gamma)) = \zeta_{0,g}(z; \tilde{G}_\tau(\gamma)) = \tr\big((M_{\mathrm{sym}}(G_S; \gamma)')^{-z}\big) - \tr\big(\cL(G_S; \tau, \gamma)^{-z}\big)$.
			\item For every $p > 0$ and $\gamma > 0$, the equivariant resolvent determinant ratio satisfies
			\begin{equation}\label{eq:master-factorization}
				\cZ_{\mathrm{eq}}(p, \gamma; \tau)
				%&\myeq \frac{\det\big(p I_{n+1} + M_{\mathrm{sym}}(G_S; \gamma)\big)}{\det\big(p I_n + \cL(G_S; \tau, \gamma)\big)} \nonumber \\
				= p\Big((2n + 1) - 2p\, \mathbf{1}_n^\top \big(p I_n + \cL(G_S; \gamma)\big)^{-1} \mathbf{1}_n\Big) \frac{\det\big(p I_n + \cL(G_S; \gamma)\big)}{\det\big(p I_n + \cL(G_S; \tau, \gamma)\big)}.
			\end{equation}
			\item For every $\gamma > 0$, $\Det'(M_{\mathrm{sym}}(G_S; \gamma)) = (2n + 1)\det \cL(G_S; \gamma)$, and the squared equivariant analytic torsion \eqref{eq:bz-torsion-def} coincides with the $g$-equivariant $\zeta$-determinants \cite[Definition 7.3]{LimWang2024} of $\Delta_1(\gamma)'$ and $\Delta_0(\gamma)'$:
			\begin{align}\label{eq:torsion-det-ratio}
				\big(T_{\mathrm{eq}}(\tilde{G}_\tau(\gamma); g)\big)^2 &= \det_\zeta^g\!\big(\Delta_1(\gamma)'\big) = \det_\zeta^g\!\big(\Delta_0(\gamma)'\big) \nonumber \\
				&= \frac{\Det'\big(M_{\mathrm{sym}}(G_S; \gamma)\big)}{\det \cL(G_S; \tau, \gamma)} = \frac{(2n + 1)\det \cL(G_S; \gamma)}{\det \cL(G_S; \tau, \gamma)}.
			\end{align}
		\end{enumerate}
	\end{proposition}

	\begin{proof}
		(i) Since $g$ preserves edge weights and orientations on $\tilde{E}_{\tau,\mathrm{or}}$, we have $T_1 d_{0,\gamma} = d_{0,\gamma} T$ and $d_{0,\gamma}^\top T_1 = T d_{0,\gamma}^\top$. Set $W := d_{0,\gamma}(\Delta_0(\gamma)')^{-1/2} : (\ker \Delta_0(\gamma))^\perp \to (\ker \Delta_1(\gamma))^\perp$. Then, $W^\top W = (\Delta_0(\gamma)')^{-1/2} d_{0,\gamma}^\top d_{0,\gamma} (\Delta_0(\gamma)')^{-1/2} = I_{(\ker \Delta_0(\gamma))^\perp}$ and $\im(W) = \im(d_{0,\gamma}) = (\ker d_{0,\gamma}^\top)^\perp = (\ker \Delta_1(\gamma))^\perp$, so $W$ is an orthogonal isomorphism satisfying $W \Delta_0(\gamma)' = \Delta_1(\gamma)' W$. Since $T$ commutes with $\Delta_0(\gamma)$, spectral functional calculus \cite[Section 2.5]{HornJohnson2013} implies $T(\Delta_0(\gamma)')^{-1/2} = (\Delta_0(\gamma)')^{-1/2} T$ on $(\ker \Delta_0(\gamma))^\perp$, whence $T_1 W = W T$. Consequently, $(\Delta_0(\gamma)', T|_{(\ker \Delta_0(\gamma))^\perp})$ and $(\Delta_1(\gamma)', T_1|_{(\ker \Delta_1(\gamma))^\perp})$ are orthogonally equivalent. This yields $\zeta_{1,g}(z; \tilde{G}_\tau(\gamma)) = \zeta_{0,g}(z; \tilde{G}_\tau(\gamma))$ for all $z \in \C$, and for all $t > 0$,
		\[
		\chi_{0,t}^{\tilde{G}_\tau(\gamma)}(g) - \chi_{1,t}^{\tilde{G}_\tau(\gamma)}(g) = \tr_{\ker \Delta_0(\gamma)}(T) - \tr_{\ker \Delta_1(\gamma)}(T_1),
		\]
		which is independent of $t$ \cite{AtiyahBott1967,McKeanSinger1967}. Letting $t \to 0^+$ gives $\tr(T) - \tr(T_1) = 1 - 0 = 1$, since $g$ fixes $v_*$ and zero edges. Since $\tilde{G}_\tau$ is connected (Lemma~\ref{lem:lift-gauge-cut}(ii)), $\ker \Delta_0(\gamma) = \R\mathbf{1}_{2n+1}$ has $\tr_{\ker \Delta_0(\gamma)}(T) = 1$, forcing $\tr_{\ker \Delta_1(\gamma)}(T_1) = 0$. Since $\dim \ker \Delta_1(\gamma) = (2m + 2\sigma) - (2n + 1) + 1 = 2(b_1(G) + \sigma - 1)$, the $+1$ and $-1$ eigenspaces $H^1_\pm(\tilde{G}_\tau; \R)$ of $T_1$ on $\ker \Delta_1(\gamma)$ satisfy $\dim H^1_+ + \dim H^1_- = 2(b_1(G) + \sigma - 1)$ and $\dim H^1_+ - \dim H^1_- = 0$, proving \eqref{eq:lefschetz-cochain}. For $x \in \R^n$,
		\[
		x^\top \cL(G_S; \tau, \gamma) x = \sum_{(u,v) \in E^\circ_{\mathrm{or}}} (x_u - \tau_{uv}x_v)^2 + \gamma \sum_{i \in S} x_i^2.
		\]
If this quadratic form vanishes, then $x_i = 0$ for all $i \in S$ and $|x_u| = |x_v|$ for all $\{u, v\} \in E^\circ$, so connectivity of $G$ gives $x = 0$. Thus, $\cL(G_S; \tau, \gamma)$ is positive definite, and by \eqref{eq:twisted-isotypic} and connectivity of $\tilde G_\tau$, $M_{\mathrm{sym}}(G_S; \gamma)$ has a simple zero eigenvalue, yielding the stated trace formula for $\zeta_{0,g}$.

		(ii) Put $L_\gamma := \cL(G_S; \gamma) = \cL(G) + \gamma\diag(s)$. Applying the Schur complement determinant formula \cite[Section 0.8.5]{HornJohnson2013} to $p I_{n+1} + M_{\mathrm{sym}}(G_S; \gamma)$ in \eqref{eq:twisted-isotypic} gives
		\begin{equation}\label{eq:schur-gamma}
			\frac{\det(p I_{n+1} + M_{\mathrm{sym}}(G_S; \gamma))}{\det(p I_n + L_\gamma)} = p + 2\gamma\sigma - 2\gamma^2 s^\top (p I_n + L_\gamma)^{-1} s.
		\end{equation}
		Since $\cL(G)\mathbf{1}_n = 0$, we have $L_\gamma \mathbf{1}_n = \gamma s$ and $\gamma s^\top = \mathbf{1}_n^\top L_\gamma$. Using $L_\gamma(p I_n + L_\gamma)^{-1} = I_n - p(p I_n + L_\gamma)^{-1}$ twice yields
		\begin{align*}
			\gamma^2 s^\top (p I_n + L_\gamma)^{-1} s &= \gamma s^\top \big(I_n - p(p I_n + L_\gamma)^{-1}\big)\mathbf{1}_n \\
			&= \gamma\sigma - p\, \mathbf{1}_n^\top L_\gamma (p I_n + L_\gamma)^{-1}\mathbf{1}_n \\
			&= \gamma\sigma - p\, \mathbf{1}_n^\top \big(I_n - p(p I_n + L_\gamma)^{-1}\big)\mathbf{1}_n \\
			&= \gamma\sigma - pn + p^2 \mathbf{1}_n^\top (p I_n + L_\gamma)^{-1}\mathbf{1}_n.
		\end{align*}
		Substituting this identity into \eqref{eq:schur-gamma} cancels $2\gamma\sigma$ and multiplying by $\frac{\det(p I_n + L_\gamma)}{\det(p I_n + \cL(G_S; \tau, \gamma))}$ yields \eqref{eq:master-factorization}.

		(iii) By (i), $\zeta_{1,g}(z; \tilde{G}_\tau(\gamma)) = \zeta_{0,g}(z; \tilde{G}_\tau(\gamma))$, so \eqref{eq:bz-torsion-def} and \cite[Remark 7.3 and Definition 7.3]{LimWang2024} give
		\[
		(T_{\mathrm{eq}}(\tilde{G}_\tau(\gamma); g))^2 = \exp(-\zeta'_{1,g}(0; \tilde{G}_\tau(\gamma))) = \det_\zeta^g(\Delta_1(\gamma)') = \det_\zeta^g(\Delta_0(\gamma)').
		\]
		Differentiating $\displaystyle \zeta_{0,g}(z; \tilde{G}_\tau(\gamma)) = \sum_{j=1}^n \nu_j(\gamma)^{-z} - \sum_{i=1}^n \lambda_i(\tau, \gamma)^{-z}$ at $z = 0$ gives
		\[
		-\zeta'_{0,g}(0; \tilde{G}_\tau(\gamma)) = \log \Det'(M_{\mathrm{sym}}(G_S; \gamma)) - \log \det \cL(G_S; \tau, \gamma),
		\]
		establishing the third equality in \eqref{eq:torsion-det-ratio}. Since $L_\gamma$ and $\cL(G_S; \tau, \gamma)$ are invertible, dividing \eqref{eq:master-factorization} by $p$ and taking the limit $p \to 0^+$ gives the last equality in \eqref{eq:torsion-det-ratio}, completing the proof.
	\end{proof}

	\begin{remark}\label{rem:lim-wang-boundary-modulus}
The grading of $D_\gamma=\left(\begin{smallmatrix}0&d_{0,\gamma}^\top\\ d_{0,\gamma}&0\end{smallmatrix}\right)$ pairs the opposite nonzero eigenvalues equivariantly. Hence, $\eta_g(D_\gamma)=0$. On the orthogonal complement of the kernel, $\zeta_g((D_\gamma')^2,z)=2\zeta_{1,g}(z)$ vanishes at zero by \eqref{eq:lefschetz-cochain}. The phase in \cite[Corollary 7.2, (7.18)]{LimWang2024} is therefore trivial and $\det_\zeta^g(D_\gamma')=T_{\mathrm{eq}}(\tilde G_\tau(\gamma);g)^2$. The antisymmetric functions vanish at $v_*$, whereas symmetric functions retain the central coordinate. This gives a finite graph analogue of the boundary comparison proposed in \cite[Conjecture 8.1, (8.2)]{LimWang2024}. The graph calculation is independent of that conjecture.
	\end{remark}

We now express \eqref{eq:torsion-det-ratio} in terms of integral cycles. Write $X=\tilde G_\tau$ and $Y=G*_S v_*$. The map $X\to Y$ is a dilated double cover with one dilated vertex and no dilated edges. In the notation of \cite[Proposition 4.20]{RohrleZakharov2025}, $(m_d,n_d,d)=(0,1,1)$ and $(A,B,C)=(b_1(Y),0,0)$. This gives the integral module in part (i) below. We construct a basis adapted to the involution to compute both covolumes. For related Prym volumes see \cite[Theorem 3.11 and Propositions 3.13 and 3.14]{GhoshZakharov2023}. At unit weight the tree product in part (ii) also follows from the graph of groups formulas of \cite[Sections 3--5]{MeyerZakharov2025}. The vertex weights are $2,1,\ldots,1$, the edge weights are one and the edges at $v_*$ supply the diagonal terms of the signed Laplacian. A tree of $G$ together with one such edge gives a unimodular incidence minor.

For a connected weighted graph $X$, let $\kappa_\gamma(X)=\sum_T\prod_{e\in T}c_e$ be the sum over spanning trees, where $c_e=\gamma$ on the edges incident with $v_*$ and $c_e=1$ elsewhere. At $\gamma=1$ we omit the subscript. On the ordinary integral cycle lattice $H_1(X;\Z)=\ker\partial_1$ we use the reciprocal conductance metric
\[
\langle x,y\rangle_\gamma=\sum_{e\in E(X)_{\mathrm{or}}} c_e^{-1}x_e y_e,\qquad
H_1^\pm(X;\Z)=\{x\in H_1(X;\Z):g_*x=\pm x\}.
\]
Write $\covol_\gamma$ for covolume in the real span with the restricted metric. In particular, the anti-invariant lattice carries the ambient metric, without rescaling by a Prym polarization. The boundary $\partial_1$ is integral and independent of $\gamma$.

\begin{theorem}\label{thm:lattice-covolume-torsion}
Let $G$ be connected, $\emptyset\ne S\subseteq V$, $\sigma=|S|$, $r=b_1(G)+\sigma-1$ and $\gamma>0$. Let $X=\tilde G_\tau$ for any signing $\tau$.
\begin{enumerate}[(i)]
\item There is a $g$-invariant spanning tree of $X$. As a $\Z[\Z_2]$-module, $H_1(X;\Z)\cong\Z[\Z_2]^r$. Its Tate cohomology vanishes in every degree, and $H_1^+(X;\Z)\oplus H_1^-(X;\Z)$ is an orthogonal sublattice of index $2^r$.
\item The weighted tree sum and covolumes satisfy
\begin{equation}\label{eq:kappa-factorization}
\gamma^{2\sigma}\covol_\gamma(H_1(X;\Z))^2
=\kappa_\gamma(X)
=\det\cL(G_S;\gamma)\det\cL(G_S;\tau,\gamma),
\end{equation}
\begin{equation}\label{eq:isotypic-covolumes}
\begin{aligned}
\covol_\gamma(H_1^+(X;\Z))^2&=2^r\gamma^{-\sigma}\det\cL(G_S;\gamma),\\
\covol_\gamma(H_1^-(X;\Z))^2&=2^r\gamma^{-\sigma}\det\cL(G_S;\tau,\gamma).
\end{aligned}
\end{equation}
\item The equivariant analytic torsion is
\begin{equation}\label{eq:cheeger-muller-covol}
T_{\mathrm{eq}}(\tilde G_\tau(\gamma);g)
=\sqrt{2n+1}\,\frac{\covol_\gamma(H_1^+(X;\Z))}{\covol_\gamma(H_1^-(X;\Z))}.
\end{equation}
\end{enumerate}
\end{theorem}

\begin{proof}
(i) Lift a spanning tree of $G$. Its inverse image is a pair of disjoint trees interchanged by $g$. For any $i_0\in S$, adjoining the two edges over $\{i_0,v_*\}$ joins them through $v_*$ and gives an invariant spanning tree $\tilde T$. Orient edges in pairs. The $2r$ chords of $\tilde T$ form $r$ free orbits. The corresponding fundamental cycles, each with coefficient $1$ on its own chord, form an integral basis \cite[Lemma 2]{Bacher1997}. Indeed, subtracting the chord coefficients times these cycles leaves a cycle supported on a tree, hence zero. The basis is permuted in pairs, proving freeness. Tate cohomology vanishes by \cite[Section VI.5, (5.3)]{Brown1982}. The sum and difference of each pair have index two in its span. The two eigenspaces are orthogonal since $g$ preserves conductances.

(ii) For any connected weighted graph $Z$, let $F$ have the fundamental cycles as rows in oriented edge coordinates. Cauchy--Binet gives
\[
\det(F\diag(c_e^{-1})F^\top)
=\sum_{|J|=b_1(Z)}\det(F_{:,J})^2\prod_{e\in J}c_e^{-1}
=\frac{\kappa_\gamma(Z)}{\prod_{e\in E(Z)}c_e}.
\]
Indeed, restriction to $J$ identifies the integral cycle lattice with $\Z^J$ if its complement is a spanning tree, by the chord basis for that tree. Otherwise the complement has $|V(Z)|-1$ edges and contains a cycle, so the restriction has a kernel. For $Z=X$ the product of the conductances is $\gamma^{2\sigma}$. Deleting $v_*$ from the Laplacian of $X$ gives the direct sum of $\cL(G_S;\gamma)$ and $\cL(G_S;\tau,\gamma)$ in sheet sum and difference coordinates. The weighted matrix-tree theorem \cite{Chaiken1982} proves \eqref{eq:kappa-factorization}.

On edges of $Y$ let $\Phi_1$ take each oriented edge to the sum of its two lifts. On vertices let $\Phi_0(i)=i+i'$ for $i\in V$ and $\Phi_0(v_*)=2v_*$. Then, $\partial_1\Phi_1=\Phi_0\partial_1$. Since $\Phi_0$ is injective and $\Phi_1$ maps the edge lattice bijectively onto the invariant edge lattice, $\Phi_1$ identifies $H_1(Y;\Z)$ with $H_1^+(X;\Z)$. It doubles the inner product. Now $b_1(Y)=r$, $\prod_{e\in E(Y)}c_e=\gamma^\sigma$ and $\kappa_\gamma(Y)=\det\cL(G_S;\gamma)$ by deletion of $v_*$. This proves the first identity in \eqref{eq:isotypic-covolumes}. Part (i) gives
\[
\covol_\gamma(H_1^+(X;\Z))\covol_\gamma(H_1^-(X;\Z))
=2^r\covol_\gamma(H_1(X;\Z)).
\]
Squaring and using \eqref{eq:kappa-factorization} proves the second identity. Part (iii) follows by substitution in \eqref{eq:torsion-det-ratio}.
\end{proof}

The line bundle formula below is the weighted Dirichlet expansion of Forman and Kenyon \cite{Forman1993}, \cite[Sections 7.1 and 8, Theorem 7]{Kenyon2011} applied to $G*_S v_*$. For signed incidence determinants and the signed matrix-tree formula see \cite[Lemma 8A.2 and Theorem 8A.4]{Zaslavsky1982}. For arbitrary rank, the comparison also follows from the loop identity in \cite[Proposition 3.6]{KasselLevy2021} by taking traces and subtracting the trivial connection with the same killing rates. The degree factors in the normalized operators cancel. We include the elementary walk proof to exhibit the equality condition.

Denote by $\cC\cF(G, S)$ the set of $n$-element subsets $U = F \sqcup R_S \subseteq E^\circ \sqcup S$ ($F \subseteq E^\circ$, $R_S \subseteq S$, $|F| + |R_S| = n$) such that every connected component $K$ of $(V, F)$ satisfies either (a) $K$ is a tree and $|V(K) \cap R_S| = 1$, or (b) $K$ is unicyclic in $E^\circ$ and $V(K) \cap R_S = \emptyset$. Write $\mathrm{Cycles}(U)$ for the set of cycles in $(V, F)$, and for a signing $\tau : E^\circ \to \{\pm 1\}$, let $\cC\cF_{\mathrm{odd}}(G, S; w_1) \subseteq \cC\cF(G, S)$ consist of those $U$ with $|\mathrm{Cycles}(U)| \ge 1$ such that $\<w_1(\cL_\tau), [C]\> = 1$ for every $C \in \mathrm{Cycles}(U)$.

	\begin{theorem}\label{thm:crf-unitary-rigidity}
		Let $G = (V, E^\circ)$ be a connected simple graph of order $n$, let $\emptyset \neq S \subseteq V$, and let $\gamma > 0$.
		\begin{enumerate}[(i)]
			\item Let $\cL_\theta = (\C, e^{\sqrt{-1}\theta})$ be a flat $U(1)$-line bundle over $G$ ($\theta_{vu} = -\theta_{uv} \in \R$) with holonomy character $\hat{c}_1(\cL_\theta) \in H^1(|G|; \R/\Z) \cong \Hom(H_1(G; \Z), \R/\Z)$ given on oriented cycles by $\<\hat{c}_1(\cL_\theta), [C]\> \equiv \frac{1}{2\pi}\sum_{e \in C} \theta_e \pmod{\Z}$. Then,
			\begin{equation}\label{eq:u1-crf-det}
				\det \cL(G_S; \cL_\theta, \gamma) = \det \cL(G_S; \gamma) + \sum_{\substack{U = F \sqcup R_S \in \cC\cF(G, S) \\ |\mathrm{Cycles}(U)| \ge 1}} \gamma^{|R_S|} \prod_{C \in \mathrm{Cycles}(U)} 4\sin^2\!\big(\pi\<\hat{c}_1(\cL_\theta), [C]\>\big).
			\end{equation}
			In particular, for any flat $O(1)$-line bundle $\cL_\tau$ ($\theta_e \in \{0, \pi\}$),
			\begin{equation}\label{eq:o1-torsion-crf}
				\big(T_{\mathrm{eq}}(\tilde{G}_\tau(\gamma); g)\big)^2 = \frac{(2n + 1)\det \cL(G_S; \gamma)}{\det \cL(G_S; \gamma) + \displaystyle \sum_{U = F \sqcup R_S \in \cC\cF_{\mathrm{odd}}(G, S; w_1)} \gamma^{|R_S|}\, 4^{|\mathrm{Cycles}(U)|}} \le 2n + 1,
			\end{equation}
			with equality $T_{\mathrm{eq}}(\tilde{G}_\tau(\gamma); g) = \sqrt{2n + 1}$ if and only if $w_1(\cL_\tau) = 0$ (equivalently, by Proposition~\ref{thm:snf-euler-1d}(iii), if and only if $e(\cL_\tau) = 0 \in H^1(G; \Z_\tau)$).
			\item Let $r \ge 1$ and let $\cE = (\C^r, g)$ be any flat $U(r)$-bundle over $G$. Then,
			\begin{equation}\label{eq:ur-det-rigidity}
				\det \cL(G_S; \cE, \gamma) \ge \big(\det \cL(G_S; \gamma)\big)^r,
			\end{equation}
			with equality if and only if $\Hol_g(W) = I_r$ for every closed walk $W$ in $G$ (equivalently, $\cE$ is gauge-equivalent to the trivial flat bundle $\underline{\C}^r$).
		\end{enumerate}
	\end{theorem}

	\begin{proof}
(i) Take $v_*$ as Dirichlet boundary and extend the connection by the identity on the cone edges of conductance $\gamma$. Deleting the boundary row and column gives $\cL(G_S;\cL_\theta,\gamma)$. In \cite[Theorem 7 and Section 8]{Kenyon2011}, removing $v_*$ from the rooted component leaves trees each with one marked vertex in $S$. Their cone edges contribute $\gamma^{|R_S|}$. Every unicycle with holonomy $z_C$ contributes
\[
2-z_C-z_C^{-1}=4\sin^2\!\big(\pi\<\hat c_1(\cL_\theta),[C]\>\big).
\]
The terms with no cycles sum to $\det\cL(G_S;\gamma)$ by the same expansion for the trivial connection. Separating them gives \eqref{eq:u1-crf-det}.
		When $\theta_e \in \{0, \pi\}$ (so $\tau_e := e^{\sqrt{-1}\theta_e} \in \{\pm 1\}$ and $\cL_\theta = \cL_\tau \otimes_\R \C$), viewing $\<w_1(\cL_\tau), [C]\> \in \{0, 1\}$ gives $\<\hat{c}_1(\cL_\theta), [C]\> \equiv \frac{1}{2}\<w_1(\cL_\tau), [C]\> \pmod 1$ and $4\sin^2(\pi\<\hat{c}_1(\cL_\theta), [C]\>) = 4\<w_1(\cL_\tau), [C]\> \in \{0, 4\}$ (matching $|H^1_{\mathrm{tors}}(C; \Z_\tau)|^2 = 4$ when $\<w_1(\cL_\tau), [C]\> = 1$ by Proposition~\ref{thm:snf-euler-1d}(ii)), and substituting \eqref{eq:u1-crf-det} into \eqref{eq:torsion-det-ratio} gives \eqref{eq:o1-torsion-crf}.
		If $w_1(\cL_\tau) = 0$, then $\cC\cF_{\mathrm{odd}}(G, S; w_1) = \emptyset$ and $T_{\mathrm{eq}}(\tilde{G}_\tau(\gamma); g) = \sqrt{2n + 1}$. Conversely, if $w_1(\cL_\tau) \neq 0$, extending $C \setminus \{e_0\}$ for a cycle $C$ with $\<w_1(\cL_\tau), [C]\> = 1$ to a spanning tree $T_1$ of connected $G$ gives $U_0 = (E(T_1) \cup \{e_0\}) \sqcup \emptyset \in \cC\cF_{\mathrm{odd}}(G, S; w_1)$ contributing $\gamma^0 \cdot 4^1 = 4 > 0$ to the denominator of \eqref{eq:o1-torsion-crf}, forcing $T_{\mathrm{eq}}(\tilde{G}_\tau(\gamma); g) < \sqrt{2n + 1}$.

(ii) We use the loop expansion of Brydges, Fr\"ohlich and Seiler \cite[Section 3.3, (3.19) of the IHES preprint]{BrydgesFrohlichSeiler1979}. Let $\Delta := \max_{u \in V} d_G(u)$ and set $\alpha := 2\Delta + \gamma + 1$. For every nonzero $\psi \in C^0(G; \cE)$,
		\[
		\inp{\psi}{\cL(G_S; \cE, \gamma)\psi} = \sum_{(u,v) \in E^\circ_{\mathrm{or}}} \norm{\psi_u - g_{uv}\psi_v}_{\C^r}^2 + \gamma \sum_{i \in S} \norm{\psi_i}_{\C^r}^2 \le (2\Delta + \gamma)\norm{\psi}^2 < \alpha\norm{\psi}^2,
		\]
		while $\inp{\psi}{\cL(G_S; \cE, \gamma)\psi} = 0$ forces $\psi_i = 0$ on $S \neq \emptyset$ and $\norm{\psi_u} = \norm{g_{uv}\psi_v} = \norm{\psi_v}$ across all edges of connected $G$, so $\cL(G_S; \cE, \gamma)$ is positive definite. Hence, both $B_{+1} := \alpha I_n - \cL(G_S; \gamma)$ and $B_g := \alpha I_{rn} - \cL(G_S; \cE, \gamma)$ are Hermitian positive definite with spectral radii strictly smaller than $\alpha$. Applying the power series $\log(I - X) = -\sum_{k=1}^\infty \frac{1}{k} X^k$ for $\rho(X) < 1$ \cite[Section 5.6]{HornJohnson2013} gives
		\begin{align}\label{eq:log-det-walk-diff}
			\log \det \cL(G_S; \cE, \gamma) - r \log \det \cL(G_S; \gamma) &= \tr\log\!\Big(I_{rn} - \frac{1}{\alpha}B_g\Big) - r\,\tr\log\!\Big(I_n - \frac{1}{\alpha}B_{+1}\Big) \nonumber \\
			&= \sum_{k=1}^\infty \frac{1}{k\alpha^k}\Big(r\,\tr(B_{+1}^k) - \tr(B_g^k)\Big).
		\end{align}
		In $n \times n$ block form on $\bigoplus_{u \in V} \C^r$, $(B_g)_{uu} = b_u I_r$ with $b_u := \alpha - d_u - \gamma s_u = (B_{+1})_{uu} \ge \Delta + 1 > 0$, while for $u \neq v$, $(B_g)_{uv} = g_{uv}$ if $\{u, v\} \in E^\circ$ and $0$ otherwise. Expanding matrix powers over all closed walks $W = (u_0, u_1, \dots, u_k = u_0)$ of length $k$ on $V$ in which each step either stays at $u_q = u_{q+1}$ (contributing scalar weight $b_{u_q}$ and fiber factor $I_r$) or traverses an edge $\{u_q, u_{q+1}\} \in E^\circ$ (contributing weight $1$ and fiber factor $g_{u_q u_{q+1}}$), we obtain
		\[
		r\,\tr(B_{+1}^k) - \tr(B_g^k) = \sum_{|W| = k} w(W)\Big(r - \re\,\tr\big(\Hol_g(W)\big)\Big), \quad w(W) := \prod_{q : u_{q+1} = u_q} b_{u_q} > 0.
		\]
For $U\in U(r)$, $r-\re\,\tr U=\frac12\tr((I_r-U)^*(I_r-U))\ge0$, with equality precisely for $U=I_r$. All walk weights in the expansion are positive. Thus, equality in \eqref{eq:ur-det-rigidity} holds precisely when every closed walk has trivial holonomy, equivalently when the connection is gauge equivalent to the trivial one \cite[Theorem 3.3 and Corollary 3.5]{CavaleriDonno2022}.
	\end{proof}

\begin{figure}[htbp]
		\centering
		\begin{subfigure}[b]{0.25\textwidth}
			\centering
			\begin{tikzpicture}[scale=0.90, every node/.style={font=\footnotesize},
				vtx/.style={circle, draw=black, fill=white, inner sep=1.5pt, minimum size=13pt}]
				\node[vtx] (1) at (0, 1.25) {$1$};
				\node[vtx] (2) at (-0.95, -0.45) {$2$};
				\node[vtx] (3) at (0.95, -0.45) {$3$};
				\draw[semithick] (1) -- (2) node[midway, left=1pt] {$+$};
				\draw[semithick] (1) -- (3) node[midway, right=1pt] {$+$};
				\draw[semithick, dashed] (2) -- (3) node[midway, below=1pt] {$-$};
				\draw[semithick] (1) to[out=125, in=55, looseness=6] (1);
				\node at (0, 2.15) {\scriptsize $S=\{1\}$};
				\path (0, -1.35);
			\end{tikzpicture}
			\caption{Base $(G_{\{1\}}, \tau)$}
			\label{fig:theta-lift-a}
		\end{subfigure}
		\hfill
		\begin{subfigure}[b]{0.36\textwidth}
			\centering
			\begin{tikzpicture}[scale=0.86, every node/.style={font=\footnotesize},
				vtx/.style={circle, draw=black, fill=white, inner sep=1.2pt, minimum size=13pt},
				starv/.style={circle, draw=black, fill=black!15, inner sep=1.2pt, minimum size=14pt}]
				\node[starv] (vs) at (0, 0) {$v_*$};
				\node[vtx] (1) at (-1.15, 0) {$1$};
				\node[vtx] (2) at (-2.25, 0.95) {$2$};
				\node[vtx] (3) at (-2.25, -0.95) {$3$};
				\node[vtx] (1p) at (1.15, 0) {$1'$};
				\node[vtx] (2p) at (2.25, -0.95) {$2'$};
				\node[vtx] (3p) at (2.25, 0.95) {$3'$};
				\draw[semithick] (vs) -- (1) (vs) -- (1p);
				\draw[semithick] (1) -- (2) -- (3) -- (1);
				\draw[semithick] (1p) -- (2p) -- (3p) -- (1p);
				\path (0, -1.45);
			\end{tikzpicture}
			\caption{Untwisted lift $\tilde{G}_{+1}$ ($w_1=0$)}
			\label{fig:theta-lift-b}
		\end{subfigure}
		\hfill
		\begin{subfigure}[b]{0.36\textwidth}
			\centering
			\begin{tikzpicture}[scale=0.86, every node/.style={font=\footnotesize},
				vtx/.style={circle, draw=black, fill=white, inner sep=1.2pt, minimum size=13pt},
				starv/.style={circle, draw=black, fill=black!15, inner sep=1.2pt, minimum size=14pt}]
				\node[starv] (vs) at (0, 0) {$v_*$};
				\node[vtx] (1)  at (-1.65, 0) {$1$};
				\node[vtx] (1p) at (1.65, 0)  {$1'$};
				\node[vtx] (2)  at (-0.85, 1.15)  {$2$};
				\node[vtx] (3p) at (0.85, 1.15)   {$3'$};
				\node[vtx] (3)  at (-0.85, -1.15) {$3$};
				\node[vtx] (2p) at (0.85, -1.15)  {$2'$};
				\draw[very thick] (vs) -- (1) (vs) -- (1p);
				\draw[very thick] (1) -- (2) (1) -- (3);
				\draw[very thick] (1p) -- (2p) (1p) -- (3p);
				\draw[semithick, dashed] (2) -- (3p) node[midway, above=1pt] {\scriptsize $\gamma_1$};
				\draw[semithick, dashed] (3) -- (2p) node[midway, below=1pt] {\scriptsize $g_*(\gamma_1)$};
			\end{tikzpicture}
			\caption{Twisted lift $\tilde{G}_\tau \cong \Theta_{3,3,2}$}
			\label{fig:theta-lift-c}
		\end{subfigure}
		\caption{Untwisted and $\tau$-twisted A\c{c}{\i}kme\c{s}e lifts of $G_{\{1\}}$ for $G = K_3$ (Example~\ref{ex:theta-triangle-benchmark}(i)). In~(b), $v_*$ is a cut-vertex ($w_1(\cL_{+1}) = 0$). In~(c), $w_1(\cL_\tau) \neq 0$ merges the sheets into the planar theta graph $\Theta_{3,3,2}$, on which $g$ acts by central inversion through $v_*$; thick edges form the $g$-invariant spanning tree $\tilde{T}$, and the dashed chords $\{2,3'\}$ and $\{3,2'\}$ close the fundamental $5$-cycles $\gamma_1$ and $g_*(\gamma_1)$ sharing $(1,v_*,1')$ in opposite orientation.}
		\label{fig:theta-lift}
	\end{figure}
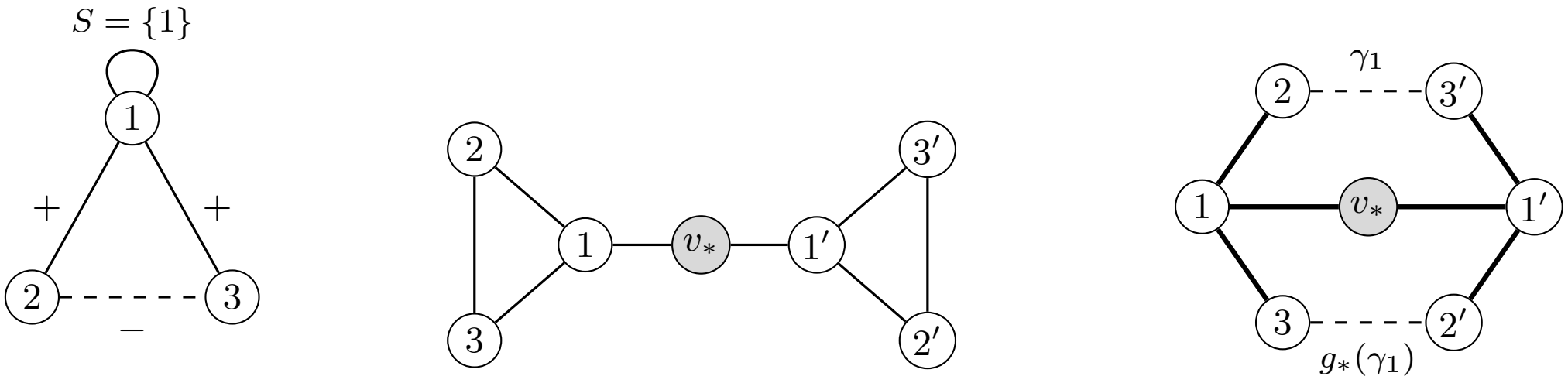

	\begin{example}\label{ex:theta-triangle-benchmark}
		Let $G = K_3$ on $V = \{1, 2, 3\}$ with signing $\tau_{12} = \tau_{13} = +1$ and $\tau_{23} = -1$, so $b_1(K_3) = 1$ and $w_1(\cL_\tau) = 1 \in H^1(K_3; \Z_2) \cong \Z_2$.
		\begin{enumerate}[(i)]
			\item Take $S = \{1\}$ ($\sigma = 1$, $r = b_1(K_3) + \sigma - 1 = 1$). Then, $\tilde{G}_\tau$ is a $7$-vertex theta graph $\Theta_{3,3,2}$  (see Figure~\ref{fig:theta-lift}) whose edge set $\tilde{E}_\tau$ consists of the $6$-cycle $(1, 2, 3', 1', 2', 3, 1)$ together with the path $(1, v_*, 1')$, so vertices $1$ and $1'$ are joined by three internally disjoint paths of lengths $3$, $3$, and $2$. Direct evaluation gives
			\[
			\cL(G_S) = \begin{pmatrix} 3 & -1 & -1 \\ -1 & 2 & -1 \\ -1 & -1 & 2 \end{pmatrix}, \qquad
			\cL(G_S; \tau) = \begin{pmatrix} 3 & -1 & -1 \\ -1 & 2 & 1 \\ -1 & 1 & 2 \end{pmatrix},
			\]
			with $\det \cL(G_S) = 3$ and $\det \cL(G_S; \tau) = 3 + 4 = 7$ (matching \eqref{eq:u1-crf-det} since $\cC\cF_{\mathrm{odd}}$ consists solely of the unicycle $K_3$ with $R_S = \emptyset$). By Theorem~\ref{thm:lattice-covolume-torsion}, $\kappa(\tilde{G}_\tau) = 3 \times 7 = 21$ (agreeing with $3\cdot 3 + 3\cdot 2 + 3\cdot 2 = 21$ on $\Theta_{3,3,2}$), while the fundamental $1$-cycle $\gamma_1 = (1, 2, 3', 1', v_*, 1)$ of length $5$ shares the two edges $(1, v_*)$ and $(1', v_*)$ in opposite orientation with $g_*(\gamma_1) = (1', 2', 3, 1, v_*, 1')$, giving $\norm{\gamma_1}^2 = 5$ and $\inp{\gamma_1}{g_*(\gamma_1)} = -2$. Hence, $\covol(H_1^+(\tilde{G}_\tau; \Z))^2 = \norm{\gamma_1 + g_*(\gamma_1)}^2 = 6 = 2^1 \det \cL(G_S)$, $\covol(H_1^-(\tilde{G}_\tau; \Z))^2 = \norm{\gamma_1 - g_*(\gamma_1)}^2 = 14 = 2^1 \det \cL(G_S; \tau)$, and $(T_{\mathrm{eq}}(\tilde{G}_\tau; g))^2 = 7 \cdot \frac{6}{14} = 3 < 7$.
			\item Take $S = \{1, 2\}$ ($\sigma = 2$, $r = 2$). Then, $\det \cL(G_S) = 8$, $\det \cL(G_S; \tau) = 8 + 4 = 12$, $\kappa(\tilde{G}_\tau) = 96$, $\covol(H_1^+(\tilde{G}_\tau; \Z))^2 = 2^2 \cdot 8 = 32$, $\covol(H_1^-(\tilde{G}_\tau; \Z))^2 = 2^2 \cdot 12 = 48$, and $(T_{\mathrm{eq}}(\tilde{G}_\tau; g))^2 = 7 \cdot \frac{8}{12} = \frac{14}{3} < 7$.
		\end{enumerate}
	\end{example}

	%%%%%%%%%%%%%%%%%%%%%%%%%%%%%%%%%%%%%%%%%%%%%%%%%%%%%%%%%%%%%%%%%%%%%%%%%%%%%%%%%%%%%%%%%%%%%%%%%%%%
	\section{Isospectrality Obstructions and Cohomological Reconstruction}
	\label{Sect.4}
	%%%%%%%%%%%%%%%%%%%%%%%%%%%%%%%%%%%%%%%%%%%%%%%%%%%%%%%%%%%%%%%%%%%%%%%%%%%%%%%%%%%%%%%%%%%%%%%%%%%%

The two signings of $K_8$ in \cite[Example 5.1]{CavaleriDonno2022} are cospectral and inequivalent under switching and relabelling. See also \cite[Figure 3]{GhorbaniEtAl2020}. Since $\cL(K_8;\tau)=7I-A(K_8;\tau)$, adding $\gamma I$ preserves cospectrality of their signed Laplacians. By \eqref{eq:twisted-isotypic} and \eqref{eq:torsion-det-ratio}, their lifts with $S=V$ have the same spectrum and torsion for every $\gamma>0$. We construct a family in which a prescribed single loop separates the two torsions for every positive weight.

	\subsection{Coalescence of triangles and cospectral signings}
	\label{Subsect.4.1}

	Coalescence identifies a specified vertex of one graph with a specified vertex of a disjoint graph \cite[Section 2.2, p.~30]{CvetkovicRowlinsonSimic2010}, \cite{GodsilMcKay1982,Schwenk1973} (see also \cite{BelardoEtAl2021} for switching-nonisomorphic cospectral signed graphs). We first derive an exact characteristic-polynomial identity for coalescing two $3$-cycles onto distinct vertices of a base graph $H$.

	\begin{theorem}\label{thm:coalescence-isospectrality}
		Let $H$ be a connected simple graph of order $n_0 \ge 2$, and let $u, v \in V(H)$ be two distinct vertices. Let $G$ be the connected simple graph of order $n = n_0 + 4$ obtained from $H$ by adjoining four new vertices $\{a_u, b_u, a_v, b_v\}$ and six edges forming two $3$-cycles $C^{(u)} = (u, a_u, b_u, u)$ and $C^{(v)} = (v, a_v, b_v, v)$. Let $\tau_1, \tau_2 : E(G) \to \{\pm 1\}$ be signings satisfying
		\[
		\<w_1(\cL_{\tau_1}), [C^{(u)}]\> = 1, \qquad \<w_1(\cL_{\tau_1}), [C]\> = 0 \quad \text{for every cycle } C \subseteq H \cup C^{(v)},
		\]
		\[
		\<w_1(\cL_{\tau_2}), [C^{(v)}]\> = 1, \qquad \<w_1(\cL_{\tau_2}), [C]\> = 0 \quad \text{for every cycle } C \subseteq H \cup C^{(u)}.
		\]
		For each $w \in V(H)$, denote by $M_{ww}(x) := \det\big((x I_{n_0} - \cL(H))[V(H) \setminus \{w\}]\big)$ the principal minor of $x I_{n_0} - \cL(H)$ obtained by deleting row and column $w$.
		\begin{enumerate}[(i)]
			\item For every $x \in \C$,
			\begin{equation}\label{eq:coalescence-char-diff}
				\det\big(x I_n - \cL(G; \tau_1)\big) - \det\big(x I_n - \cL(G; \tau_2)\big) = -4(x - 1)(x - 3)\big(M_{uu}(x) - M_{vv}(x)\big).
			\end{equation}
			\item Suppose that $M_{uu}(x) = M_{vv}(x)$ for all $x \in \C$. Then, for every $\gamma \ge 0$,
			\begin{equation}\label{eq:cospectral-base-and-fullloop}
				\spec\big(\cL(G; \tau_1) + \gamma I_n\big) = \spec\big(\cL(G; \tau_2) + \gamma I_n\big).
			\end{equation}
			In particular, for the full-loop set $S = V(G)$ and every $\gamma > 0$, the twisted lifts $\tilde{G}_1(\gamma) := \tilde{G}_{\tau_1, V(G)}(\gamma)$ and $\tilde{G}_2(\gamma) := \tilde{G}_{\tau_2, V(G)}(\gamma)$ satisfy $\spec(\cL(\tilde{G}_1(\gamma))) = \spec(\cL(\tilde{G}_2(\gamma)))$, $\chi_{q,t}^{\tilde{G}_1(\gamma)}(h) = \chi_{q,t}^{\tilde{G}_2(\gamma)}(h)$ for all $q \in \{0, 1\}$, $h \in \Z_2$, and $t > 0$, and
			\[
			T_{\mathrm{eq}}\big(\tilde{G}_1(\gamma); g\big) = T_{\mathrm{eq}}\big(\tilde{G}_2(\gamma); g\big).
			\]
		\end{enumerate}
	\end{theorem}

	\begin{proof}
(i) Since $C^{(u)}$ and $C^{(v)}$ share no edges with $H$ and intersect $H$ only at the cut-vertices $u$ and $v$, we have $H_1(G; \Z) = H_1(H; \Z) \oplus \Z[C^{(u)}] \oplus \Z[C^{(v)}]$. By Zaslavsky's switching theorem \cite[Proposition 3.2]{Zaslavsky1982} and gauge invariance of $\spec(\cL(G; \tau))$, we may represent $\cL_{\tau_1}$ by setting $\tau_1(a_u, b_u) = -1$ and $\tau_1(e) = +1$ on all other edges of $G$, and represent $\cL_{\tau_2}$ by setting $\tau_2(a_v, b_v) = -1$ and $\tau_2(e) = +1$ on all other edges of $G$.

		Order $V(G)$ as $V(H) \sqcup \{a_u, b_u\} \sqcup \{a_v, b_v\}$. For $\varepsilon \in \{\pm 1\}$, define $B_\varepsilon := \begin{pmatrix} 2 & -\varepsilon \\ -\varepsilon & 2 \end{pmatrix}$. Under a signing $\tau$ with $\tau(a_u, b_u) = \varepsilon_u \in \{\pm 1\}$, $\tau(a_v, b_v) = \varepsilon_v \in \{\pm 1\}$, and $\tau(e) = +1$ elsewhere, Definition~\ref{def:bundle-laplacian}(ii) gives
		\[
		x I_n - \cL(G; \tau) =
		\begin{pmatrix}
			x I_{n_0} - \cL(H) - 2 e_u e_u^\top - 2 e_v e_v^\top & e_u \mathbf{1}_2^\top & e_v \mathbf{1}_2^\top \\
			\mathbf{1}_2 e_u^\top & x I_2 - B_{\varepsilon_u} & 0 \\
			\mathbf{1}_2 e_v^\top & 0 & x I_2 - B_{\varepsilon_v}
		\end{pmatrix}.
		\]
		Note that $B_+ \mathbf{1}_2 = \mathbf{1}_2$ and $B_+(1, -1)^\top = 3(1, -1)^\top$, while $B_- \mathbf{1}_2 = 3\mathbf{1}_2$ and $B_-(1, -1)^\top = (1, -1)^\top$. Hence, $\det(x I_2 - B_\varepsilon) = (x - 1)(x - 3)$ for $\varepsilon \in \{\pm 1\}$, and for $x \notin \{1, 3\}$,
		\[
		\mathbf{1}_2^\top (x I_2 - B_+)^{-1} \mathbf{1}_2 = \frac{2}{x - 1}, \qquad \mathbf{1}_2^\top (x I_2 - B_-)^{-1} \mathbf{1}_2 = \frac{2}{x - 3}.
		\]
		Set $\alpha_+(x) := 2 + \frac{2}{x - 1}$ and $\alpha_-(x) := 2 + \frac{2}{x - 3}$. For $x \notin \{1, 3\}$, applying the Schur complement determinant formula \cite[Section 0.8.5]{HornJohnson2013} with respect to $(x I_2 - B_{\varepsilon_u}) \oplus (x I_2 - B_{\varepsilon_v})$ yields
		\begin{equation}\label{eq:schur-two-triangles}
			\det\big(x I_n - \cL(G; \tau)\big) = (x - 1)^2 (x - 3)^2 \det\!\big(M(x) - \alpha_{\varepsilon_u}(x) e_u e_u^\top - \alpha_{\varepsilon_v}(x) e_v e_v^\top\big),
		\end{equation}
		where $M(x) := x I_{n_0} - \cL(H)$. Expanding $\det(M(x) - a e_u e_u^\top - b e_v e_v^\top)$ linearly in row $u$ and row $v$ gives
		\[
		\det\big(M(x) - a e_u e_u^\top - b e_v e_v^\top\big) = \det M(x) - a M_{uu}(x) - b M_{vv}(x) + ab M_{uv,uv}(x),
		\]
		where $M_{uv,uv}(x) := \det(M(x)[V(H) \setminus \{u, v\}])$ (with $M_{uv,uv}(x) := 1$ if $n_0 = 2$). Applying \eqref{eq:schur-two-triangles} to $\tau_1$ ($\varepsilon_u = -1$, $\varepsilon_v = +1$) and $\tau_2$ ($\varepsilon_u = +1$, $\varepsilon_v = -1$) and subtracting cancels the symmetric terms $\det M(x)$ and $\alpha_-(x)\alpha_+(x) M_{uv,uv}(x)$, leaving
		\begin{align*}
			\det\big(x &I_n - \cL(G; \tau_1)\big) - \det\big(x I_n - \cL(G; \tau_2)\big) \\
			&= (x - 1)^2 (x - 3)^2 \big(\alpha_+(x) - \alpha_-(x)\big)\big(M_{uu}(x) - M_{vv}(x)\big) \\
			&= (x - 1)^2 (x - 3)^2 \left(\frac{2}{x - 1} - \frac{2}{x - 3}\right)\big(M_{uu}(x) - M_{vv}(x)\big) \\
			&= -4(x - 1)(x - 3)\big(M_{uu}(x) - M_{vv}(x)\big)
		\end{align*}
		for all $x \in \C \setminus \{1, 3\}$, and hence for all $x \in \C$ by polynomial continuity.

(ii) Equality of the two minors in \eqref{eq:coalescence-char-diff} gives equality of the characteristic polynomials. Replacing $x$ by $x-\gamma$ proves \eqref{eq:cospectral-base-and-fullloop}. By \eqref{eq:twisted-isotypic}, the two lifts have the same spectrum in each isotypic component of degree zero. In degree one, the positive eigenspaces are equivariantly identified with those in degree zero, and the two kernel multiplicities agree by \eqref{eq:lefschetz-cochain}. This proves the assertion for the heat characters. The torsions agree by \eqref{eq:torsion-det-ratio}.
	\end{proof}

	We now construct an explicit $14$-vertex graph $G$ satisfying the hypotheses of Theorem~\ref{thm:coalescence-isospectrality}(ii) in which $w_1(\cL_{\tau_1})$ and $w_1(\cL_{\tau_2})$ lie in distinct $\Aut(G)$-orbits of $H^1(G; \Z_2)$.

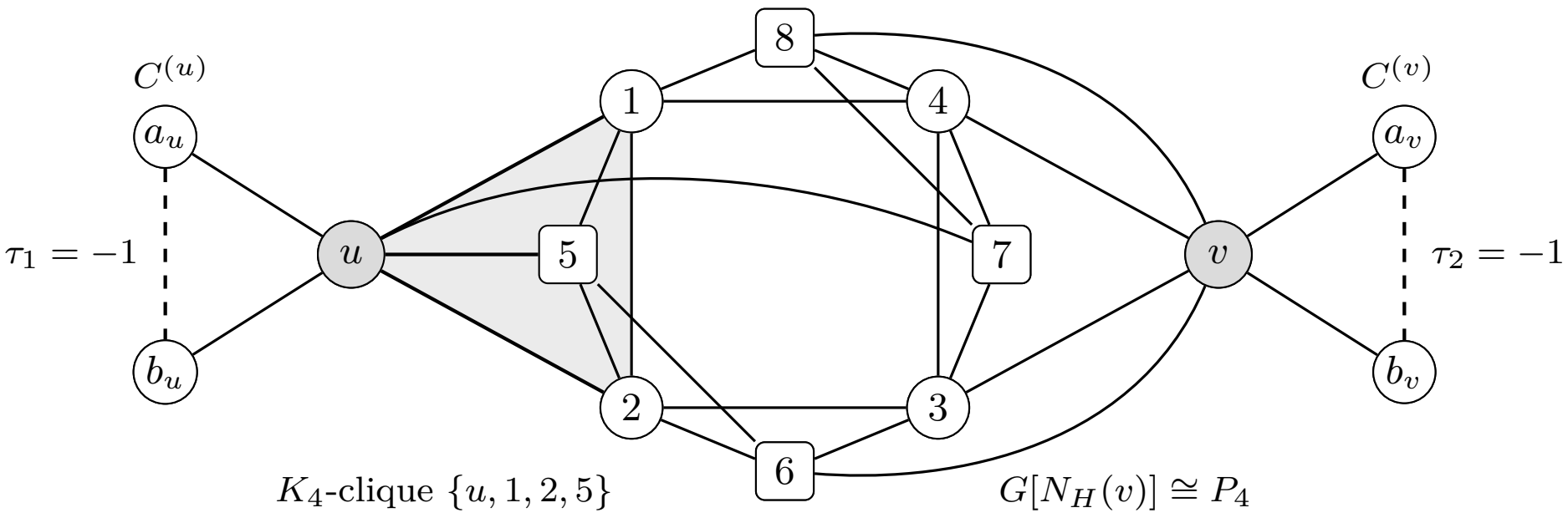
\begin{figure}[htbp]
		\centering
		\begin{tikzpicture}[scale=0.98, every node/.style={font=\footnotesize},
			x1v/.style={circle, draw=black, fill=white, inner sep=1.3pt, minimum size=14pt},
			x2v/.style={rectangle, rounded corners=2pt, draw=black, fill=white, inner sep=2pt, minimum size=13pt},
			uvv/.style={circle, draw=black, fill=black!14, inner sep=1.3pt, minimum size=15pt},
			triv/.style={circle, draw=black, fill=white, inner sep=1.0pt, minimum size=14pt}]
			% Define vertex anchors
			\node[x1v] (1) at (135:1.75) {$1$};
			\node[x2v] (5) at (180:1.75) {$5$};
			\node[x1v] (2) at (225:1.75) {$2$};
			\node[x2v] (6) at (270:1.75) {$6$};
			\node[x1v] (3) at (315:1.75) {$3$};
			\node[x2v] (7) at (0:1.75)   {$7$};
			\node[x1v] (4) at (45:1.75)  {$4$};
			\node[x2v] (8) at (90:1.75)  {$8$};
			\node[uvv] (u) at (-3.5, 0) {$u$};
			\node[uvv] (v) at (3.5, 0)  {$v$};
			\node[triv] (au) at (-5.0, 0.95)  {$a_u$};
			\node[triv] (bu) at (-5.0, -0.95) {$b_u$};
			\node[triv] (av) at (5.0, 0.95)   {$a_v$};
			\node[triv] (bv) at (5.0, -0.95)  {$b_v$};

			% Shade triangle {u, 1, 2} and draw edges first
			\fill[black!8] (u.center) -- (1.center) -- (2.center) -- cycle;

			\draw[semithick] (1) -- (5) -- (2) -- (6) -- (3) -- (7) -- (4) -- (8) -- (1);
			\draw[semithick] (1) -- (2) -- (3) -- (4) -- (1);
			\draw[semithick] (5) -- (6) (7) -- (8);

			\draw[thick] (u) -- (1) (u) -- (5) (u) -- (2);
			\draw[semithick] (u) .. controls (-2.0, 0.78) and (-0.1, 0.78) .. (7);

			\draw[semithick] (v) -- (4) (v) -- (3);
			\draw[semithick] (v) .. controls (2.8, 1.65) and (1.2, 1.85) .. (8);
			\draw[semithick] (v) .. controls (2.8, -1.65) and (1.2, -1.85) .. (6);

			\draw[semithick] (u) -- (au) (u) -- (bu);
			\draw[thick, dashed] (au) -- (bu) node[midway, left=2pt] {\scriptsize $\tau_1=-1$};
			\draw[semithick] (v) -- (av) (v) -- (bv);
			\draw[thick, dashed] (av) -- (bv) node[midway, right=2pt] {\scriptsize $\tau_2=-1$};

			% Redraw all 14 vertex nodes on top so labels (including 5) stay unobstructed
			\node[x1v] (1) at (135:1.75) {$1$};
			\node[x2v] (5) at (180:1.75) {$5$};
			\node[x1v] (2) at (225:1.75) {$2$};
			\node[x2v] (6) at (270:1.75) {$6$};
			\node[x1v] (3) at (315:1.75) {$3$};
			\node[x2v] (7) at (0:1.75)   {$7$};
			\node[x1v] (4) at (45:1.75)  {$4$};
			\node[x2v] (8) at (90:1.75)  {$8$};
			\node[uvv] (u) at (-3.5, 0) {$u$};
			\node[uvv] (v) at (3.5, 0)  {$v$};
			\node[triv] (au) at (-5.0, 0.95)  {$a_u$};
			\node[triv] (bu) at (-5.0, -0.95) {$b_u$};
			\node[triv] (av) at (5.0, 0.95)   {$a_v$};
			\node[triv] (bv) at (5.0, -0.95)  {$b_v$};

			% Annotations
			\node at (-4.95, 1.48)  {\scriptsize $C^{(u)}$};
			\node at (4.95, 1.48)   {\scriptsize $C^{(v)}$};
			\node at (-2.75, -1.92) {\scriptsize $K_4\text{-clique }\{u,1,2,5\}$};
			\node at (2.75, -1.92)  {\scriptsize $G[N_H(v)] \cong P_4$};
		\end{tikzpicture}
		\caption{The $14$-vertex graph $G$ of Examples~\ref{ex:14-vertex-obstruction} and~\ref{ex:14-vertex-separation}, obtained by coalescing $3$-cycles $C^{(u)}$ and $C^{(v)}$ onto the $10$-vertex base graph $H$ (circles: $X_1$, degree~$5$ in $H$; squares: $X_2$, degree~$4$ in $H$). Orthogonal switching fixes $\cL(H)$ and yields $M_{uu}(x) = M_{vv}(x)$, making $\cL(G;\tau_1)$ and $\cL(G;\tau_2)$ cospectral, whereas $\{u,1,2,5\} \cong K_4$ (shaded) versus $G[N_H(v)] \cong P_4$ prevents any automorphism of $G$ from mapping $C^{(u)}$ to $C^{(v)}$.}
		\label{fig:14-vertex-obstruction}
	\end{figure}

	\begin{example}\label{ex:14-vertex-obstruction}
		Define a connected simple graph $H$ of order $n_0 = 10$ on $V(H) = X_1 \sqcup X_2 \sqcup \{u, v\}$, where $X_1 = \{1, 2, 3, 4\}$ and $X_2 = \{5, 6, 7, 8\}$ (adapting fractional orthogonal switching \cite{GodsilMcKay1982,BelardoEtAl2021} to Laplacian minors), with edge set consisting of:
		\begin{itemize}
			\item the $4$-cycle $(1, 2, 3, 4, 1)$ on $X_1$, and the matching $\{\{5, 6\}, \{7, 8\}\}$ on $X_2$;
			\item the bipartite $8$-cycle $(1, 5, 2, 6, 3, 7, 4, 8, 1)$ between $X_1$ and $X_2$;
			\item the edges joining $u$ to $N_H(u) := \{1, 2, 5, 7\}$ and joining $v$ to $N_H(v) := \{3, 4, 6, 8\}$.
		\end{itemize}
		Every vertex in $X_1$ has degree $2 + 2 + 1 = 5$ in $H$, every vertex in $X_2$ has degree $1 + 2 + 1 = 4$ in $H$, and $d_H(u) = d_H(v) = 4$, so $D(H) = 5 I_4 \oplus 4 I_4 \oplus 4 I_2$. Let $J_4 = \mathbf{1}_4 \mathbf{1}_4^\top$ and set $H_4 := \frac{1}{2} J_4 - I_4$. Then, $H_4^\top = H_4$ and $H_4^2 = I_4$, so
		\[
		Q := H_4 \oplus H_4 \oplus \begin{pmatrix} 0 & 1 \\ 1 & 0 \end{pmatrix} \in O(10)
		\]
		commutes with $D(H)$. In the partition $X_1 \sqcup X_2 \sqcup \{u, v\}$, the adjacency blocks $A_{11}$ (row sums $2$), $A_{22}$ (row sums $1$), and $A_{12}$ (row and column sums $2$) satisfy $A_{11} J_4 = J_4 A_{11} = 2 J_4$, $A_{22} J_4 = J_4 A_{22} = J_4$, and $A_{12} J_4 = J_4 A_{12} = 2 J_4$, so $H_4 A_{ij} H_4 = A_{ij}$ for $(i, j) \in \{(1, 1), (2, 2), (1, 2)\}$. Moreover, for any $0$--$1$ vector $w \in \{0, 1\}^4$ with $\mathbf{1}_4^\top w = 2$, $H_4 w = \mathbf{1}_4 - w$. Applying this to $(1, 1, 0, 0)^\top$ and $(1, 0, 1, 0)^\top$ maps the incidence columns of $u$ on $X_1$ and $X_2$ to $(0, 0, 1, 1)^\top$ and $(0, 1, 0, 1)^\top$, which are the incidence columns of $v$. Consequently, $Q A(H) Q^\top = A(H)$ and $Q \cL(H) Q^\top = \cL(H)$ with $Q e_u = e_v$. For all $x \notin \spec(\cL(H))$,
		\begin{align*}
			\frac{M_{uu}(x)}{\det(x I_{10} - \cL(H))}
			&= e_u^\top \big(x I_{10} - \cL(H)\big)^{-1} e_u \\
			&= e_v^\top Q\big(x I_{10} - \cL(H)\big)^{-1} Q^\top e_v = \frac{M_{vv}(x)}{\det(x I_{10} - \cL(H))},
		\end{align*}
		proving $M_{uu}(x) = M_{vv}(x)$ identically.

		Now form the $14$-vertex graph $G$ and signings $\tau_1, \tau_2$ of Theorem~\ref{thm:coalescence-isospectrality} (see Figure~\ref{fig:14-vertex-obstruction}). By Theorem~\ref{thm:coalescence-isospectrality}(ii), $\cL(G; \tau_1)$ and $\cL(G; \tau_2)$ are cospectral, and their full-loop A\c{c}{\i}kme\c{s}e lifts have identical spectra, equivariant heat characters, and equivariant analytic torsions. However, in $H$, the induced subgraph on $N_H(u) = \{1, 2, 5, 7\}$ has edge set $\{\{1, 2\}, \{1, 5\}, \{2, 5\}\} \cong K_3 \sqcup K_1$, so $\{u, 1, 2, 5\}$ is a $4$-clique in $G$; whereas the induced subgraph on $N_H(v) = \{3, 4, 6, 8\}$ has edge set $\{\{6, 3\}, \{3, 4\}, \{4, 8\}\} \cong P_4$, which is triangle-free, and since $d_G(a_v) = d_G(b_v) = 2$, $v$ belongs to no $4$-clique in $G$. Furthermore, $\{a_u, b_u, a_v, b_v\}$ are the unique vertices of degree $2$ in $G$ (all other vertices have degree $4$, $5$, or $6$), with $u$ the unique common neighbor of $\{a_u, b_u\}$ and $v$ the unique common neighbor of $\{a_v, b_v\}$. Hence, every $\varphi \in \Aut(G)$ satisfies $\varphi(u) = u$, $\varphi(v) = v$, $\varphi(C^{(u)}) = C^{(u)}$, and $\varphi(C^{(v)}) = C^{(v)}$. Evaluating on $[C^{(u)}] \in H_1(G; \Z)$ gives
		\[
		\<\varphi^*\big(w_1(\cL_{\tau_2})\big), [C^{(u)}]\> = \<w_1(\cL_{\tau_2}), [\varphi(C^{(u)})]\> = \<w_1(\cL_{\tau_2}), [C^{(u)}]\> = 0 \neq 1 = \<w_1(\cL_{\tau_1}), [C^{(u)}]\>,
		\]
		so $w_1(\cL_{\tau_1})$ and $w_1(\cL_{\tau_2})$ belong to distinct $\Aut(G)$-orbits in $H^1(G; \Z_2)$, and by Lemma~\ref{lem:lift-gauge-cut}(i) the cospectral full-loop lifts $\tilde{G}_{\tau_1, V(G)}$ and $\tilde{G}_{\tau_2, V(G)}$ are not $\Z_2$-equivariantly isomorphic.
	\end{example}

The full-loop spectrum can therefore fail to distinguish the two assignments. We next show that a single self-loop at $a_u$ always distinguishes them. Let $\kappa_2(H;\{u,v\})$ denote the number of spanning forests with two components separating $u$ from $v$.

\begin{theorem}\label{thm:single-pin}
Let $H,u,v,G,\tau_1,\tau_2$ be as in Theorem~\ref{thm:coalescence-isospectrality}. For $S=\{a_u\}$ and $\gamma>0$, let $D_j(\gamma)=\det\cL(G_S;\tau_j,\gamma)$. Then,
\begin{equation}\label{eq:single-pin}
\begin{aligned}
D_1(\gamma)&=(12+9\gamma)\kappa(H),\\
D_2(\gamma)&=(12+17\gamma)\kappa(H)+12\gamma\kappa_2(H;\{u,v\}).
\end{aligned}
\end{equation}
In particular, $T_{\mathrm{eq}}(\tilde G_{\tau_1,S}(\gamma);g)>T_{\mathrm{eq}}(\tilde G_{\tau_2,S}(\gamma);g)$ for every $\gamma>0$, without any equality assumption on the vertex-deleted minors of $H$.
\end{theorem}

\begin{proof}
Switch the signs onto the two edges $a_u b_u$ and $a_v b_v$ as in Theorem~\ref{thm:coalescence-isospectrality}. For a triangle with sign $\varepsilon$ and loop weight $t$ at its first new vertex, the block on the two new vertices is
\[
B_\varepsilon(t)=\begin{pmatrix}2+t&-\varepsilon\\-\varepsilon&2\end{pmatrix},\qquad
\det B_\varepsilon(t)=3+2t.
\]
Eliminating the block adds the following quantity to the original diagonal entry of $\cL(H)$ at the attachment vertex,
\[
h_\varepsilon(t)=2-\mathbf1_2^\top B_\varepsilon(t)^{-1}\mathbf1_2
=\begin{cases}3t/(3+2t),&\varepsilon=+1,\\ (4+3t)/(3+2t),&\varepsilon=-1.\end{cases}
\]
By multilinearity and the all-minors matrix-tree theorem \cite{Chaiken1982},
\[
\det(\cL(H)+a e_u e_u^\top+b e_v e_v^\top)
=(a+b)\kappa(H)+ab\kappa_2(H;\{u,v\}).
\]
For $D_1$ take $(a,b)=(h_-(\gamma),h_+(0))$, and for $D_2$ take $(a,b)=(h_+(\gamma),h_-(0))$. Multiplication by $3(3+2\gamma)$ gives \eqref{eq:single-pin}. Thus,
\[
D_2(\gamma)-D_1(\gamma)=\gamma\big(8\kappa(H)+12\kappa_2(H;\{u,v\})\big)>0.
\]
The numerator in \eqref{eq:torsion-det-ratio} is the same for both signings, proving the assertion.
\end{proof}
	\subsection{Recovery of cycle signs from torsion}
	\label{Subsect.4.2}

By \cite[Proposition 1.9.1]{Diestel2005}, induced cycles generate the binary cycle space. Choose a basis of $H_1(G;\Z_2)$ from these cycles. We show how to evaluate $w_1$ on each basis element using one exact torsion value. For unitary line bundles the corresponding determinant gives a cosine.

	\begin{theorem}\label{thm:cohomological-reconstruction}
		Let $G = (V, E^\circ)$ be a connected simple graph of order $n \ge 3$.
		\begin{enumerate}[(i)]
			\item Suppose $G \cong C_n$. Fix any single vertex $v_0 \in V$ and set $S = \{v_0\}$ ($\sigma = 1$). For every flat $U(1)$-line bundle $\cL_\theta \to |G|$ and every $\gamma > 0$,
%			\begin{equation}%\label{eq:cn-single-loop-recon}
%				\det \cL\big(G_{\{v_0\}}; \cL_\theta, \gamma\big) - n\gamma = 4\sin^2\!\left(\frac{\<\hat{c}_1(\cL_\theta), [C_n]\>}{2}\right),
%			\end{equation}
			\begin{equation}\label{eq:cn-single-loop-recon}
				\det \cL\big(G_{\{v_0\}}; \cL_\theta, \gamma\big) - n\gamma = 4\sin^2\!\big(\pi\<\hat{c}_1(\cL_\theta), [C_n]\>\big),
			\end{equation}
			and for any flat $O(1)$-line bundle $\cL_\tau$, $\big(T_{\mathrm{eq}}(\tilde{G}_{\tau, \{v_0\}}(\gamma); g)\big)^2 = \frac{(2n + 1)n\gamma}{n\gamma + 4\<w_1(\cL_\tau), [C_n]\>}$ uniquely determines $w_1(\cL_\tau) \in H^1(C_n; \Z_2)$ at any fixed $\gamma > 0$.
			\item Suppose $G \not\cong C_n$, and let $C$ be any induced cycle of $G$. Then, $S_C := V \setminus V(C)$ has cardinality $\sigma_C = n - |V(C)| \ge 1$, $G_{S_C}$ is pseudo-connected, and for every flat $U(1)$-line bundle $\cL_\theta \to |G|$, $\det \cL(G_{S_C}; \cL_\theta, \gamma) - \det \cL(G_{S_C}; \gamma)$ is a polynomial in $\gamma$ of degree at most $\sigma_C$ satisfying
%			\begin{equation}\label{eq:complement-loop-c1}
%				\lim_{\gamma \to \infty} \gamma^{-\sigma_C} \Big(\det \cL\big(G_{S_C}; \cL_\theta, \gamma\big) - \det \cL\big(G_{S_C}; \gamma\big)\Big) = 4\sin^2\!\left(\frac{\<\hat{c}_1(\cL_\theta), [C]\>}{2}\right).
%			\end{equation}
			\begin{equation}\label{eq:complement-loop-c1}
				\lim_{\gamma \to \infty} \gamma^{-\sigma_C} \Big(\det \cL\big(G_{S_C}; \cL_\theta, \gamma\big) - \det \cL\big(G_{S_C}; \gamma\big)\Big) = 4\sin^2\!\big(\pi\<\hat{c}_1(\cL_\theta), [C]\>\big).
			\end{equation}
Thus, the determinant polynomial determines $\cos(2\pi\<\hat c_1(\cL_\theta),[C]\>)$.
			\item In the setting of \textup{(ii)}, define $D_C := \diag(d_G(w) - 2)_{w \in V(C)}$. Then, $\det(\cL(C) + D_C) > 0$, and for every flat $O(1)$-line bundle $\cL_\tau \to |G|$, the equivariant analytic torsion of $\tilde{G}_{\tau, S_C}(\gamma)$ satisfies
			\begin{equation}\label{eq:complement-loop-torsion}
				\lim_{\gamma \to \infty} \big(T_{\mathrm{eq}}(\tilde{G}_{\tau, S_C}(\gamma); g)\big)^2 = \frac{(2n + 1)\det\big(\cL(C) + D_C\big)}{\det\big(\cL(C) + D_C\big) + 4\<w_1(\cL_\tau), [C]\>}.
			\end{equation}
Thus, $w_1$ can be recovered on a basis of induced cycles by taking these limits, or by interpolation at $\sigma_C+1$ distinct positive weights for each $C$.
\item For a signing in \textup{(ii)}, write $P_\tau(x)=\det\cL(G_{S_C};\tau,x)$ and $P_+(x)=\det\cL(G_{S_C};x)$. Fix an integer $q\ge2$. Then,
\begin{equation}\label{eq:fixed-weight-residue}
R_C(q):=\frac{q^{\sigma_C}}4\big(P_\tau(1/q)-P_+(1/q)\big)\in\Z,\qquad
R_C(q)\equiv\<w_1(\cL_\tau),[C]\>\pmod q,
\end{equation}
where the pairing is represented by $0$ or $1$. In particular, on any known connected simple graph, $b_1(G)$ exact torsion values at the common weight $\gamma=1/2$ suffice to determine $w_1(\cL_\tau)$.
		\end{enumerate}
	\end{theorem}

	\begin{proof}
		(i) When $G = C_n$ and $S = \{v_0\}$, every $\{v_0\}$-rooted spanning forest of $C_n$ is a spanning tree of $C_n$ rooted at $v_0$, giving $\det \cL(G_{\{v_0\}}; \gamma) = \kappa(C_n)\gamma = n\gamma$. The unique element $U = F \sqcup R_S \in \cC\cF(C_n, \{v_0\})$ with $|\mathrm{Cycles}(U)| \ge 1$ is $U = E(C_n) \sqcup \emptyset$ ($|R_S| = 0$). Applying \eqref{eq:u1-crf-det} and \eqref{eq:o1-torsion-crf} yields \eqref{eq:cn-single-loop-recon} and the torsion formula.

(ii) Since $C$ is induced and $G\not\cong C_n$, $S_C$ is nonempty. For any matrix $A$ indexed by $V$, multilinearity gives
\begin{equation}\label{eq:leading-gamma-base}
[x^{\sigma_C}]\det(A+x\diag(\mathbf1_{S_C}))=\det A[V(C),V(C)].
\end{equation}
The degree is at most $\sigma_C$. For the bundle Laplacian the principal submatrix retains the degrees in $G$. In the determinant expansion, fixed points and transpositions give the same contributions as for the trivial line. Since $C$ has no chord, the only remaining terms are the two orientations of $C$. Each has permutation sign $(-1)^{|C|-1}$ and edge sign $(-1)^{|C|}$. With $z_C=\exp(2\pi\sqrt{-1}\<\hat c_1(\cL_\theta),[C]\>)$ denoting the unitary holonomy, the difference is $2-z_C-z_C^{-1}$, proving \eqref{eq:complement-loop-c1}.

(iii) The coefficient in \eqref{eq:leading-gamma-base} for $A=\cL(G)$ is $\det(\cL(C)+D_C)$. Since $G$ is connected and $C$ is proper, $D_C$ is nonnegative with at least one positive entry. The quadratic form of $\cL(C)+D_C$ is therefore positive definite. For a signing, part (ii) adds $4\<w_1(\cL_\tau),[C]\>$ to this coefficient. Dividing the leading terms in \eqref{eq:torsion-det-ratio} gives \eqref{eq:complement-loop-torsion}. For each $x>0$ we know $P_+(x)$ from $G$, and
\begin{equation}\label{eq:recover-pinned-det}
P_\tau(x)=\frac{(2n+1)P_+(x)}{T_{\mathrm{eq}}(\tilde G_{\tau,S_C}(x);g)^2}.
\end{equation}
Interpolation at $\sigma_C+1$ distinct weights therefore suffices.

(iv) For signs, every nonzero cycle factor in \eqref{eq:u1-crf-det} is $4$. Hence,
\[
\frac{P_\tau(x)-P_+(x)}4=\sum_{k=0}^{\sigma_C}a_kx^k,\qquad
a_k\in\Z_{\ge0},\qquad a_{\sigma_C}=\<w_1(\cL_\tau),[C]\>,
\]
where the last equality follows from (ii). Consequently, $R_C(q)=\sum_{k=0}^{\sigma_C}a_k q^{\sigma_C-k}$ has residue $a_{\sigma_C}$ modulo $q$. Equation \eqref{eq:recover-pinned-det} requires just one exact torsion value to compute this integer. Taking $q=2$ for all basis cycles determines the linear functional $w_1$. For $G=C_n$ use (i) at the same weight. For a tree $H^1(G;\Z_2)=0$ and no measurement is needed.
	\end{proof}

	\begin{remark}\label{rem:loewy-comparison}
For recovery from labelled principal minors see \cite[Theorem 3.5]{EngelSchneider1980} and \cite[Theorems 3.12 and 3.14]{RisingEtAl2015}. The proof of \cite[Proposition 1, (1) and Section 2.3]{UrschelEtAl2017} uses the signs on an induced-cycle basis when the diagonal and entry magnitudes are known. For more general matrices see \cite{Loewy1986}. In our setting, the full-loop spectrum gives sums of principal minors of each order. Equation \eqref{eq:leading-gamma-base} selects a labelled minor, whereas \eqref{eq:fixed-weight-residue} recovers its cycle sign from a single exact torsion value. The congruence gives no stability assertion for approximate data. For $U(1)$, conjugating the connection inverts all holonomies and preserves every such determinant. Thus, in general the cosines in (ii) do not determine the holonomy character.
	\end{remark}

	\begin{example}\label{ex:14-vertex-separation}
		Return to the $14$-vertex graph $G$ ($2n + 1 = 29$) and the cospectral signings $\tau_1, \tau_2$ of Example~\ref{ex:14-vertex-obstruction}, whose full-loop lifts $\tilde{G}_{\tau_1, V(G)}(\gamma)$ and $\tilde{G}_{\tau_2, V(G)}(\gamma)$ have identical spectra and equivariant analytic torsions for all $\gamma > 0$.
		\begin{enumerate}[(i)]
			\item Choose the induced $3$-cycle $C = C^{(u)} = (u, a_u, b_u, u)$, so $S_C = V(G) \setminus \{u, a_u, b_u\}$ ($\sigma_C = 11$). Since $d_G(u) = 6$ and $d_G(a_u) = d_G(b_u) = 2$, we have $D_C = \diag(4, 0, 0)$ and $\det(\cL(C^{(u)}) + D_C) = 4\kappa(K_3) = 12$. Theorem~\ref{thm:cohomological-reconstruction}(iii) yields
			\[
			\lim_{\gamma \to \infty} \big(T_{\mathrm{eq}}(\tilde{G}_{\tau_1, S_C}(\gamma); g)\big)^2 = \frac{29 \cdot 12}{12 + 4} = \frac{87}{4}, \qquad
			\lim_{\gamma \to \infty} \big(T_{\mathrm{eq}}(\tilde{G}_{\tau_2, S_C}(\gamma); g)\big)^2 = \frac{29 \cdot 12}{12 + 0} = 29,
			\]
			distinguishing $w_1(\cL_{\tau_1})$ from $w_1(\cL_{\tau_2})$ directly.
\item For $S=\{a_u\}$ and $\gamma=1$, the one- and two-vertex principal cofactors of $\cL(H)$ give $\kappa(H)=82\,460$ and $\kappa_2(H;\{u,v\})=52\,325$. By \eqref{eq:single-pin}, $D_1(1)=1\,731\,660$ and $D_2(1)=3\,019\,240$. Since $\det\cL(G_S)=9\kappa(H)$, we obtain
\[
\big(T_{\mathrm{eq}}(\tilde{G}_{\tau_1, \{a_u\}}; g)\big)^2 = \frac{29 \cdot 9}{21} = \frac{87}{7} > 9 > \frac{153\,729}{21\,566} = \big(T_{\mathrm{eq}}(\tilde{G}_{\tau_2, \{a_u\}}; g)\big)^2.
\]
\item For $C=C^{(u)}$ and $q=2$, direct evaluation gives
\[
\begin{aligned}
2^{11}P_+(1/2)&=37\,367\,072\,820,\\
2^{11}P_{\tau_1}(1/2)&=61\,993\,202\,040,\qquad
2^{11}P_{\tau_2}(1/2)=46\,684\,224\,180.
\end{aligned}
\]
Hence, the two integers $R_C(2)$ are $6\,156\,532\,305$ and $2\,329\,287\,840$, respectively. Their residues $1$ and $0$ recover the two signs on $C$.
		\end{enumerate}
	\end{example}

	%%%%%%%%%%%%%%%%%%%%%%%%%%%%%%%%%%%%%%%%%%%%%%%%%%%%%%%%%%%%%%%%%%%%%%%%%%%%%%%%%%%%%%%%%%%%%%%%%%%%
	%%%%%%%%%%%%%%%%%%%%%%%%%%%%%%%%%%%%%%%%%%%%%%%%%%
	\section{Borel Characteristic Classes and Nonabelian Branched Lifts}
	\label{Sect.5}
	%%%%%%%%%%%%%%%%%%%%%%%%%%%%%%%%%%%%%%%%%%%%%%%%%%

On the graph $G$, characteristic classes of degree at least two vanish by Proposition~\ref{prop:1d-classification}. The fixed vertex of a branched lift contributes a copy of $B\Gamma$ to its Borel construction. We distinguish the classes of the representation at this vertex from the holonomy of the voltage assignment on $G$.

	%%%%%%%%%%%%%%%%%%%%%%%%%%%%%%%%%%%%%%%%%%%%%%%%%%
	\subsection{Chiswell exactness, Borel characteristic classes, and cochain heat supertraces}
	\label{Subsect.5.1}
	%%%%%%%%%%%%%%%%%%%%%%%%%%%%%%%%%%%%%%%%%%%%%%%%%%

Throughout this section $G$ is connected, $S\ne\emptyset$, $\sigma=|S|$ and $\tau$ is a connection with values in a finite group $\Gamma$. Let $\cO_{\Gamma,\tau}=[\tilde G_{\Gamma,\tau}/\Gamma]$ and $Y=G*_S v_*$. Write $p_\tau([e,x])=[e]$ for the Borel projection, $\pi_Y([e,x])=\Gamma x$ for the map to $|Y|$, and $\iota_{v_*}([e])=[e,v_*]$ for the fixed-point section. Deleting $v_*$ and all incident edges leaves a free cover of $G$. Its Borel construction projects to $|G|$ with contractible fibre $E\Gamma$. A homotopy inverse followed by inclusion defines $\iota_G:|G|\to B\cO_{\Gamma,\tau}$ up to homotopy.

	\begin{proposition}\label{prop:chiswell-orbifold-splitting}
		Let $\cO_{\Gamma, \tau} = [\tilde{G}_{\Gamma, \tau} / \Gamma]$ be the $\Gamma$-branched A\c{c}{\i}kme\c{s}e $1$-orbifold of $G_S$ ($\sigma = |S| \ge 1$).
		\begin{enumerate}[(i)]
			\item The rational orbifold Euler characteristic of $\cO_{\Gamma, \tau}$ is given by
			\begin{equation}\label{eq:acikmese-orb-euler}
				\chi^{\mathrm{orb}}(\cO_{\Gamma, \tau}) = \frac{\chi(\tilde{G}_{\Gamma, \tau})}{|\Gamma|} = \frac{1}{|\Gamma|} - \big(b_1(G) + \sigma - 1\big).
			\end{equation}
			\item We have $p_\tau \circ \iota_{v_*} = \id_{B\Gamma}$. For every abelian coefficient group $R$, Chiswell's exact sequence \eqref{eq:chiswell-seq} yields a split short exact sequence in degree $1$,
			\begin{equation}\label{eq:chiswell-deg1-split}
				H^1_{\mathrm{orb}}(\cO_{\Gamma, \tau}; R) = \pi_Y^*\big(H^1(Y; R)\big) \oplus p_\tau^*\big(H^1(B\Gamma; R)\big) \cong R^{b_1(G) + \sigma - 1} \oplus H^1(B\Gamma; R),
			\end{equation}
			and for every integer $k \ge 2$, an isomorphism
			\begin{equation}\label{eq:chiswell-deg-ge2}
				\iota_{v_*}^* : H^k_{\mathrm{orb}}(\cO_{\Gamma, \tau}; R) \stackrel{\sim}{\longrightarrow} H^k(B\Gamma; R)
			\end{equation}
			whose inverse is $p_\tau^* : H^k(B\Gamma; R) \stackrel{\sim}{\longrightarrow} H^k_{\mathrm{orb}}(\cO_{\Gamma, \tau}; R)$.
			\item For any representation $\rho : \Gamma \to K$ into $K = O(d)$ or $K = U(d)$, let $\cV_\rho := |\tilde{G}_{\Gamma, \tau}| \times \mathbb{F}^d$ ($\mathbb{F} = \R$ or $\C$) be the flat $\Gamma$-equivariant product bundle with diagonal action $\gamma \cdot (x, \xi) = (\gamma \cdot x, \rho(\gamma)\xi)$, and let $\cE_\rho \to |G|$ be the flat $K$-bundle with connection $\rho \circ \tau$. Then, $E\Gamma \times_\Gamma \cV_\rho \cong p_\tau^*(E\Gamma \times_\Gamma \mathbb{F}^d)$, and $\iota_{v_*}^*$ identifies $w_k^{\mathrm{orb}}(\cV_\rho)$, $c_k^{\mathrm{orb}}(\cV_\rho)$, $p_k^{\mathrm{orb}}(\cV_\rho)$, and (when $\rho(\Gamma) \subseteq SO(d)$, so $w_1^{\mathrm{orb}}(\cV_\rho) = 0$) $e^{\mathrm{orb}}(\cV_\rho)$ with the corresponding characteristic classes of $E\Gamma \times_\Gamma \mathbb{F}^d \to B\Gamma$. Moreover, over the unbranched locus $|\tilde{G}_{\Gamma, \tau} \setminus \{v_*\}| / \Gamma = |G|$, the descended flat local system $(\cV_\rho|_{\tilde{G}_{\Gamma, \tau} \setminus \{v_*\}}) / \Gamma$ is canonically isomorphic to $\cE_\rho$; in particular,
			\begin{equation}\label{eq:unbranched-locus-pullback}
				\iota_G^*\big(w_1^{\mathrm{orb}}(\cV_\rho)\big) = w_1(\cE_\rho) \in H^1(G; \Z_2)
			\end{equation}
			\textup{(}for $K = O(d)$\textup{)}, and the holonomy character of the descended flat bundle equals $\hat{c}_1(\cE_\rho) \in \Hom(H_1(G; \Z), \R/\Z)$ \textup{(}for $K = U(d)$\textup{)}.
		\end{enumerate}
	\end{proposition}

	\begin{proof}
(i) The lift has $|\Gamma|n+1$ vertices and $|\Gamma|(m+\sigma)$ edges. The only nontrivial stabilizer possible is $\Gamma_{v_*}=\Gamma$. Thus, both expressions in \eqref{eq:acikmese-orb-euler} equal $|\Gamma|^{-1}+n-m-\sigma$.

(ii) In the graph of classifying spaces over $Y$, all edge spaces and all vertex spaces except $B\Gamma$ at $v_*$ are contractible. Replacing these spaces by points and collapsing a spanning tree of $Y$ gives
\[
B\cO_{\Gamma,\tau}\simeq B\Gamma\vee\bigvee^{b_1(G)+\sigma-1}S^1.
\]
Equivalently, in \eqref{eq:chiswell-seq} the edge terms vanish in positive degrees, and the degree-zero incidence map has cokernel $H^1(Y;R)$, included by $\pi_Y^*$. Since $p_\tau\iota_{v_*}=\id$, the restriction to $B\Gamma$ splits by $p_\tau^*$, proving \eqref{eq:chiswell-deg1-split} and \eqref{eq:chiswell-deg-ge2}.

(iii) The map $[e,(x,\xi)]\mapsto([e,x],[e,\xi])$ identifies the Borel bundle with $p_\tau^*(E\Gamma\times_\Gamma\mathbb F^d)$. Restriction along $\iota_{v_*}$ and naturality give the asserted classes. Over $G$, an equivariant section is of the form $\tilde\psi(i,h)=\rho(h)\psi_i$. Its coboundary on the lift from $(i,1_\Gamma)$ to $(j,\tau_{ij})$ is $\psi_i-\rho(\tau_{ij})\psi_j$. Thus, the descended connection is $\rho\circ\tau$, giving \eqref{eq:unbranched-locus-pullback} and the asserted holonomy character.
	\end{proof}

Write $\alpha|_{v_*}=\iota_{v_*}^*\alpha$. We recover the fixed fibre representation from the cochain heat supertrace, then apply the usual characteristic classes of representations \cite{Atiyah1961,Thomas1986}.

	\begin{theorem}\label{thm:orbifold-classes-supertrace}
		Let $\cO_{\Gamma, \tau} = [\tilde{G}_{\Gamma, \tau} / \Gamma]$ be a $\Gamma$-branched A\c{c}{\i}kme\c{s}e $1$-orbifold ($\sigma = |S| \ge 1$).
		\begin{enumerate}[(i)]
			\item Let $\cE \to |\tilde{G}_{\Gamma, \tau}|$ be any flat $\Gamma$-equivariant unitary (or orthogonal) vector bundle of rank $d \ge 1$, and let $\rho_{v_*} : \Gamma \to U(d)$ (or $O(d)$) denote the induced isotropy representation on the fiber $\cE_{v_*}$. For every $\gamma \in \Gamma \setminus \{1_\Gamma\}$ and every $t > 0$,
			\begin{equation}\label{eq:orbifold-heat-supertrace}
				\Lambda_{\cE}(\gamma) \myeq \chi_{0,t}^{\tilde{G}_{\Gamma, \tau}, \cE}(\gamma) - \chi_{1,t}^{\tilde{G}_{\Gamma, \tau}, \cE}(\gamma) = \tr_{\cE_{v_*}}\!\big(\rho_{v_*}(\gamma)\big).
			\end{equation}
			Consequently, the rank $d$ together with $\{\Lambda_{\cE}(\gamma)\}_{\gamma \in \Gamma \setminus \{1_\Gamma\}}$ uniquely determines the equivalence class of $\rho_{v_*}$ in $U(d)$ (or $O(d)$). In the unitary case, this uniquely determines both the topological $\Gamma$-equivariant complex isomorphism class of $\cE$ in $\Vect_{\Gamma, \C}^d(|\tilde{G}_{\Gamma, \tau}|)$ and all orbifold Chern classes $c_j^{\mathrm{orb}}(\cE)$ ($j \ge 1$). In the orthogonal case, it uniquely determines $w_k^{\mathrm{orb}}(\cE)$ ($k \ge 2$) and $p_j^{\mathrm{orb}}(\cE)$ ($j \ge 1$); moreover, if $d \ge 2$ and $w_1^{\mathrm{orb}}(\cE) = 0$, then $d$ and $\{\Lambda_{\cE}(\gamma)\}_{\gamma \in \Gamma \setminus \{1_\Gamma\}}$ determine $e^{\mathrm{orb}}(\cE) \in H^d_{\mathrm{orb}}(\cO_{\Gamma, \tau}; \Z)$ up to the choice of global orientation (i.e., up to sign).
			\item Suppose $\Gamma = \Z_2 = \{1, g\}$, so $H^*(B\Z_2; \Z_2) = \Z_2[x]$ ($\deg x = 1$) and $H^{2q}(B\Z_2; \Z) = \Z_2\langle u^q \rangle$ ($q \ge 1$), where $u = c_1(\sigma_{\C}) \in H^2(B\Z_2; \Z)$ reduces modulo $2$ to $x^2$ \cite[Section III.1]{Brown1982}, \cite[Chapter 5]{Thomas1986}. For any flat $\Z_2$-equivariant $O(d)$-bundle $\cE \to |\tilde{G}_\tau|$, the multiplicity $m \in \{0, \dots, d\}$ of eigenvalue $-1$ in $\rho_{v_*}(g) \in O(d)$ equals $m = \frac{1}{2}(d - \Lambda_{\cE}(g))$, and
			\begin{equation}\label{eq:z2-orb-wp}
				w_k^{\mathrm{orb}}(\cE)\big|_{v_*} = \binom{m}{k} x^k \in H^k(B\Z_2; \Z_2), \qquad p_j^{\mathrm{orb}}(\cE)\big|_{v_*} = \binom{m}{2j} u^{2j} \in H^{4j}(B\Z_2; \Z) \cong \Z_2
			\end{equation}
for all $k,j\ge1$, with $p_j^{\mathrm{orb}}(\cE)\bmod 2=(w_{2j}^{\mathrm{orb}}(\cE))^2$ \cite[Problem 15-A]{MilnorStasheff1974}. For $d\ge2$ and $m$ even, the representation lifts to a homomorphism $\Z_2\to\mathrm{Spin}(d)$ if and only if $m\equiv0\pmod4$, equivalently $w_2^{\mathrm{orb}}(\cE)=0$. If $w_1^{\mathrm{orb}}(\cE)=0$, this is also the criterion for a spin structure on the Borel bundle. If $m\equiv2\pmod4$, every preimage of $\rho_{v_*}(g)$ in $\mathrm{Spin}(d)$ has order four.
			\item Suppose $\Gamma = \Z_k = \langle \zeta \mid \zeta^k = 1 \rangle$ ($k \ge 3$), so $H^{2q}(B\Z_k; \Z) = \Z_k\langle u^q \rangle$ ($q \ge 1$), where $u = c_1(\chi_1) \in H^2(B\Z_k; \Z)$ for $\chi_1(\zeta) = e^{2\pi\sqrt{-1}/k}$ \cite[Section III.1]{Brown1982}, \cite[Chapter 5]{Thomas1986}. For $j \in \Z$, let $\chi_j = \chi_1^{\otimes j}$ and let $V_j \cong \R^2$ be its underlying oriented $SO(2)$-representation rotating by $2\pi j / k$. Then, the representation orbibundles $\cL_{\chi_j}$ and $\cV_j$ on $\cO_{\Z_k, \tau}$ satisfy
			\begin{equation}\label{eq:zk-orb-cep}
				c_1^{\mathrm{orb}}(\cL_{\chi_j})\big|_{v_*} = j u, \qquad e^{\mathrm{orb}}(\cV_j)\big|_{v_*} = j u \in \Z_k\langle u \rangle, \qquad p_1^{\mathrm{orb}}(\cV_j)\big|_{v_*} = j^2 u^2 \in \Z_k\langle u^2 \rangle,
			\end{equation}
			so $p_1^{\mathrm{orb}}(\cV_j) \neq 0$ in $H^4_{\mathrm{orb}}(\cO_{\Z_k, \tau}; \Z)$ whenever $k \nmid j^2$.
		\end{enumerate}
	\end{theorem}

	\begin{proof}
(i) For $\lambda>0$, the map $\lambda^{-1/2}d_0^{\cE}$ identifies the $\lambda$-eigenspaces of $\Delta_0^{\cE}$ and $\Delta_1^{\cE}$ equivariantly. Thus, the supertrace is independent of $t$ and equals $\tr(\rho_0(\gamma))-\tr(\rho_1(\gamma))$ at $t=0$. For $\gamma\ne1_\Gamma$, the only fixed cell is $v_*$, proving \eqref{eq:orbifold-heat-supertrace}. The rank supplies the character at $1_\Gamma$. The character determines the representation up to unitary or orthogonal equivalence \cite[Sections 2.3 and 13.2]{Serre1977}.

In the complex case, the other vertex and edge stabilizers are trivial, so Kim's classification \cite[Corollary 1.11 and Theorem 1.13]{Kim2017} identifies the equivariant topological bundle with the product having fibre $\cE_{v_*}$. In either case the restriction of the Borel bundle is $E\Gamma\times_\Gamma\cE_{v_*}$. Naturality and \eqref{eq:chiswell-deg-ge2} determine every indicated class of degree at least two. For an orientable real bundle of rank at least two, reversing the global orientation changes the sign of the Euler class.

(ii) For $\Gamma = \Z_2$, $\rho_{v_*}(g) \in O(d)$ is an orthogonal involution with eigenvalues $-1$ (multiplicity $m$) and $+1$ (multiplicity $d - m$), so $\Lambda_{\cE}(g) = (d - m) - m = d - 2m$, giving $m = \frac{1}{2}(d - \Lambda_{\cE}(g))$. Decomposing $\cE_{v_*} \cong \R_+^{\oplus(d - m)} \oplus \sigma^{\oplus m}$ as a $\Z_2$-module, where $\sigma$ is the $1$-dimensional sign representation ($w(\sigma) = 1 + x$), the Whitney product formula \cite[Section 4, Axiom 3]{MilnorStasheff1974} gives $w^{\mathrm{orb}}(\cE)|_{v_*} = (1 + x)^m = \sum_{k=0}^m \binom{m}{k} x^k$. Complexifying yields $\cE_{v_*} \otimes_\R \C \cong \C_+^{\oplus(d - m)} \oplus \sigma_{\C}^{\oplus m}$, so $c(\cE_{v_*} \otimes_\R \C) = (1 + u)^m = \sum_{r=0}^m \binom{m}{r} u^r$. Since $2u = 0$ implies $-u^{2j} = +u^{2j}$ in $H^{4j}(B\Z_2; \Z) \cong \Z_2$, we obtain
		\[
		p_j^{\mathrm{orb}}(\cE)|_{v_*} = (-1)^j c_{2j}(\cE_{v_*} \otimes_\R \C) = \binom{m}{2j} u^{2j},
		\]
proving \eqref{eq:z2-orb-wp}. Under modulo-$2$ reduction $u \mapsto x^2$, $\binom{m}{2j}^2 \equiv \binom{m}{2j} \pmod 2$ gives $p_j^{\mathrm{orb}}(\cE)|_{v_*} \bmod 2 = \binom{m}{2j} x^{4j} = \big(\binom{m}{2j} x^{2j}\big)^2 = \big(w_{2j}^{\mathrm{orb}}(\cE)|_{v_*}\big)^2$ in $\Z_2[x]$. Finally, when $m$ is even, let $\{f_1, \dots, f_d\}$ be an orthonormal eigenbasis of $\cE_{v_*}$ with $\rho_{v_*}(g)f_a = -f_a$ ($1 \le a \le m$) and $\rho_{v_*}(g)f_b = f_b$ ($m < b \le d$). In the Clifford algebra $\mathrm{Cl}(\R^d)$ ($f_a^2 = -1$, $f_a f_b = -f_b f_a$ for $a \neq b$), the two preimages of $\rho_{v_*}(g) \in SO(d)$ in $\mathrm{Spin}(d)$ are $\pm f_1 f_2 \cdots f_m$ \cite[Chapter I, Theorem 2.9]{LawsonMichelsohn1989}, whose square is
		\[
		(\pm f_1 f_2 \cdots f_m)^2 = (-1)^{\binom{m}{2}} f_1^2 f_2^2 \cdots f_m^2 = (-1)^{\binom{m}{2} + m} = (-1)^{\binom{m}{2}},
		\]
		which equals $+1$ if $m \equiv 0 \pmod 4$ ($w_2^{\mathrm{orb}} = 0$) and $-1$ (order $4$) if $m \equiv 2 \pmod 4$ ($w_2^{\mathrm{orb}} \neq 0$).

(iii) For $\Gamma = \Z_k$ ($k \ge 3$), $c_1(\chi_j) = c_1(\chi_1^{\otimes j}) = j u \in H^2(B\Z_k; \Z)$ \cite[Section 14]{MilnorStasheff1974}. Since $V_j$ is the underlying oriented real $2$-plane representation of $\chi_j$, $e(V_j) = c_1(\chi_j) = j u$ \cite[Section 14, definition of the top Chern class]{MilnorStasheff1974}, and $V_j \otimes_\R \C \cong \chi_j \oplus \ovl{\chi_j} = \chi_j \oplus \chi_{-j}$ \cite[Lemmas 14.9 and 15.4, Corollary 15.5]{MilnorStasheff1974}. By the Whitney product formula, $c(V_j \otimes_\R \C) = (1 + j u)(1 - j u) = 1 - j^2 u^2$, so $p_1^{\mathrm{orb}}(\cV_j)|_{v_*} = -c_2(V_j \otimes_\R \C) = j^2 u^2 \in \Z_k\langle u^2 \rangle$.
	\end{proof}

For real bundles, the graph summand of \eqref{eq:chiswell-deg1-split} can obstruct orientability. If $b_1(Y)>0$, pull back a nonorientable real line bundle on $Y$ to the lift. Its fixed fibre has trivial action, just as for the trivial line, but its Borel first Stiefel--Whitney class is nonzero by injectivity of $\pi_Y^*$. For complex bundles, topological equivalence also leaves open the question of flat holonomy.

\subsection{Torsion and conjugacy classes}
\label{Subsect:holonomy}

We now use trivial real coefficients and vary the group element in the torsion. Fix $v_0\in V$ and write $H_\tau=\Hol_\tau(\pi_1(|G|,v_0))\le\Gamma$. A change of basepoint conjugates $H_\tau$. Let $[a]_\Gamma$ denote the conjugacy class of $a$. Le Jan relates monodromy classes of loops to twisted determinants \cite[Section 4.3, Lemma 4.2]{LeJan2017}. Here we use the positivity of walk weights on the cover to detect which conjugacy classes meet $H_\tau$.

\begin{theorem}\label{thm:class-detection}
Let $N=|\Gamma|n+1$ and endow each edge incident with $v_*$ with conductance $\gamma>0$ and each other edge with conductance one. For every $a\in\Gamma\setminus\{1_\Gamma\}$,
\begin{equation}\label{eq:class-detection}
\begin{aligned}
T_{\mathrm{eq}}(\tilde G_{\Gamma,\tau}(\gamma);a)&\le\sqrt N,\\
T_{\mathrm{eq}}(\tilde G_{\Gamma,\tau}(\gamma);a)<\sqrt N
&\quad\Longleftrightarrow\quad [a]_\Gamma\cap H_\tau\ne\emptyset.
\end{aligned}
\end{equation}
\end{theorem}

\begin{proof}
Let $D_\tau$ be the principal submatrix obtained by deleting the row and column of $v_*$ from the weighted lift Laplacian. The diagonal retains $\gamma$ over $S$. Every vertex has a path to $v_*$, so the lift is connected and $D_\tau$ is positive definite by extension by zero. Let $P_a$ be the permutation matrix of left multiplication on $V\times\Gamma$.

Write $d=|\Gamma|$. On the normalized orbit sums the restriction of $D_\tau$ is $\cL(G_S;\gamma)$. Adjoining the coordinate at $v_*$ replaces this block by
\[
M=\begin{pmatrix}d\gamma\sigma&-\sqrt d\,\gamma s^\top\\
-\sqrt d\,\gamma s&\cL(G_S;\gamma)\end{pmatrix}.
\]
The orthogonal complement of the invariant subspace is unchanged. The unit null vector of $M$ is $N^{-1/2}(1,\sqrt d\,\mathbf1_n^\top)^\top$. Since the adjugate is $\Det'(M)$ times the projection onto this vector, the central cofactor gives $\Det'(M)=N\det\cL(G_S;\gamma)$. Positive eigenspaces in the two cochain degrees are equivariantly isomorphic. Taking the trace of the logarithm on these eigenspaces and subtracting the two invariant contributions gives
\begin{equation}\label{eq:class-log}
\log\frac{T_{\mathrm{eq}}(\tilde G_{\Gamma,\tau}(\gamma);a)^2}{N}
=\tr(P_a\log D_\tau).
\end{equation}

Choose $\alpha>\lambda_{\max}(D_\tau)$ and let $B=I-D_\tau/\alpha$. Its entries are nonnegative, its diagonal is positive and its spectral radius is less than one. Since $a\ne1_\Gamma$, $\tr(P_a)=0$. Hence,
\[
\tr(P_a\log D_\tau)=-\sum_{k\ge1}\frac{\tr(P_aB^k)}k\le0.
\]
Each trace is a sum of nonnegative entries $(B^k)_{x,ax}$. Some trace is positive precisely when a walk in the cover with $v_*$ deleted joins $x=(u,h)$ to $ax=(u,ah)$. Its projection is a closed walk $W$ at $u$ with $h\Hol_\tau(W)=ah$. Conversely, such a walk lifts to the required endpoints. The possible holonomies at $u$ form a conjugate of $H_\tau$, so the condition is equivalent to $[a]_\Gamma\cap H_\tau\ne\emptyset$. This proves \eqref{eq:class-detection}.
\end{proof}

\subsection{Holonomy and the spinor bundle for \texorpdfstring{$Q_8$}{Q8}}
	\label{Subsect.5.2}
	%%%%%%%%%%%%%%%%%%%%%%%%%%%%%%%%%%%%%%%%%%%%%%%%%%

	Let $Q_8 = \{\pm 1, \pm \mathbf{i}, \pm \mathbf{j}, \pm \mathbf{k}\}$ be the quaternion group of order $8$ inside the division ring $\mathbb{H} = \R \cdot 1 \oplus \R \cdot \mathbf{i} \oplus \R \cdot \mathbf{j} \oplus \R \cdot \mathbf{k}$ ($\mathbf{i}^2 = \mathbf{j}^2 = \mathbf{k}^2 = \mathbf{i}\mathbf{j}\mathbf{k} = -1$), with center and commutator subgroup $Z(Q_8) = [Q_8, Q_8] = \{\pm 1\} \cong \Z_2$ and abelianization $Q_8 / Z(Q_8) \cong \Z_2 \times \Z_2$. Its five complex irreducible representations $\widehat{Q}_8$ consist of four $1$-dimensional characters factoring through $Q_8 / Z(Q_8)$, that is, $\chi_{\mathrm{triv}} \equiv 1$ and $\chi_\alpha : Q_8 \to \{\pm 1\}$ ($\alpha \in \{\mathbf{i}, \mathbf{j}, \mathbf{k}\}$) defined by $\chi_\alpha(\pm 1) = \chi_\alpha(\pm \alpha) = +1$ and $\chi_\alpha(q) = -1$ for $q \notin \{\pm 1, \pm \alpha\}$, together with the faithful $2$-dimensional spinor representation $\rho_{\mathrm{spin}} : Q_8 \hookrightarrow SU(2)$ given by
	\[
	\rho_{\mathrm{spin}}(\pm 1) = \pm I_2, \quad
	\rho_{\mathrm{spin}}(\mathbf{i}) = \begin{pmatrix} \sqrt{-1} & 0 \\ 0 & -\sqrt{-1} \end{pmatrix},  %\quad
	\]
	\[
	\rho_{\mathrm{spin}}(\mathbf{j}) = \begin{pmatrix} 0 & -1 \\ 1 & 0 \end{pmatrix}, \quad
	\rho_{\mathrm{spin}}(\mathbf{k}) = \begin{pmatrix} 0 & -\sqrt{-1} \\ -\sqrt{-1} & 0 \end{pmatrix}.
	\]
	Equip $\mathbb{H} \cong \R^4$ with its standard Euclidean inner product $\inp{x}{y}_{\mathbb{H}} = \re(x\bar{y})$ in which $\{1, \mathbf{i}, \mathbf{j}, \mathbf{k}\}$ is orthonormal, and let $\rho_{\mathbb{H}} : Q_8 \hookrightarrow SO(4)$ denote left multiplication $\rho_{\mathbb{H}}(q)x = qx$. Identifying $\C^2 \stackrel{\sim}{\longrightarrow} \mathbb{H} = \C \oplus \mathbf{j}\C$ real-isometrically via $(z_1, z_2) \mapsto z_1 + \mathbf{j}z_2$ (under which complex scalar multiplication by $\sqrt{-1}$ on $\C^2$ becomes right multiplication $R_{\mathbb{H}}(\mathbf{i}) : x \mapsto x\mathbf{i}$ on $\mathbb{H}$) intertwines $\rho_{\mathrm{spin}}(q)$ with $\rho_{\mathbb{H}}(q)$ for every $q \in Q_8$.

	Given a connected simple graph $G = (V, E^\circ)$ of order $n$ and size $m$, a loop set $\emptyset \neq S \subseteq V$ ($\sigma = |S| \ge 1$), a weight $\gamma > 0$, and a $Q_8$-connection $\tau : \vec{E}^\circ \to Q_8$, form the $(8n + 1)$-vertex simple graph $\tilde{G}_{Q_8, \tau}$ of Definition~\ref{def:twisted-gamma-lifts}(ii) (assigning weight $\gamma$ to the $8\sigma$ edges incident with $v_*$ and weight $1$ to the $8m$ sheet edges to obtain $\tilde{G}_{Q_8, \tau}(\gamma)$) and its quotient $1$-orbifold
	\[
	\cO_{Q_8, \tau} = [\tilde{G}_{Q_8, \tau} / Q_8].
	\]
	Set $\tau_\alpha := \chi_\alpha \circ \tau : E^\circ \to \{\pm 1\}$ ($\alpha \in \{\mathbf{i}, \mathbf{j}, \mathbf{k}\}$), $\cE_{\mathrm{spin}} := (\C^2, \rho_{\mathrm{spin}} \circ \tau)$, and $\cV_{\mathbb{H}} := (\R^4, \rho_{\mathbb{H}} \circ \tau)$ on $G$, and denote by $\widetilde{\cV}_{\mathbb{H}} = |\tilde{G}_{Q_8, \tau}| \times \mathbb{H}$ the corresponding rank-$4$ oriented orthogonal representation orbibundle over $\cO_{Q_8, \tau}$ (oriented via $\C^2 \stackrel{\sim}{\longrightarrow} \mathbb{H}$).

	\begin{theorem}\label{thm:q8-lift-invariants}
		In the setting above, let $G = (V, E^\circ)$ be a connected simple graph of order $n$ with $\emptyset \neq S \subseteq V$ ($\sigma = |S| \ge 1$), $\gamma > 0$, and $\tau : \vec{E}^\circ \to Q_8$.
		\begin{enumerate}[(i)]
			\item Over $\R$, the Laplacian of $\tilde{G}_{Q_8, \tau}(\gamma)$ admits the explicit orthogonal decomposition
			\begin{equation}\label{eq:q8-real-block-split}
				\cL\big(\tilde{G}_{Q_8, \tau}(\gamma)\big) \cong_{\mathrm{orth}} M_{\mathrm{sym}}^{(8)}(G_S; \gamma) \oplus \cL(G_S; \tau_{\mathbf{i}}, \gamma) \oplus \cL(G_S; \tau_{\mathbf{j}}, \gamma) \oplus \cL(G_S; \tau_{\mathbf{k}}, \gamma) \oplus \cL(G_S; \cV_{\mathbb{H}}, \gamma),
			\end{equation}
			where $M_{\mathrm{sym}}^{(8)}(G_S; \gamma) := \begin{pmatrix} 8\gamma\sigma & -\sqrt{8}\gamma s^\top \\ -\sqrt{8}\gamma s & \cL(G_S; \gamma) \end{pmatrix}$ satisfies $\Det'\big(M_{\mathrm{sym}}^{(8)}(G_S; \gamma)\big) = (8n + 1)\det \cL(G_S; \gamma)$, every eigenvalue of the $2n \times 2n$ Hermitian operator $\cL(G_S; \cE_{\mathrm{spin}}, \gamma)$ appears in $\spec(\cL(G_S; \cV_{\mathbb{H}}, \gamma))$ with double multiplicity, and
			\[
			\det \cL(G_S; \cV_{\mathbb{H}}, \gamma) = \big(\det \cL(G_S; \cE_{\mathrm{spin}}, \gamma)\big)^2.
			\]
\item By \cite[Proposition 15]{Ebert2010} (see also \cite{CartanEilenberg1956,Thomas1986}), $H^4(BQ_8; \Z) \cong \Z_8$ is generated by $\xi := c_2(\rho_{\mathrm{spin}})$ and $H^4(BQ_8; \Z_2) \cong \Z_2$ is generated by $\bar{\xi} := \xi \bmod 2$. On the $1$-orbifold $\cO_{Q_8, \tau}$, the rank-$4$ real spinor orbibundle $\widetilde{\cV}_{\mathbb{H}}$ satisfies $w_1^{\mathrm{orb}}(\widetilde{\cV}_{\mathbb{H}}) = 0$, $w_2^{\mathrm{orb}}(\widetilde{\cV}_{\mathbb{H}}) = 0$, $w_3^{\mathrm{orb}}(\widetilde{\cV}_{\mathbb{H}}) = 0$, and
			\begin{align}\label{eq:q8-orbifold-classes}
				w_4^{\mathrm{orb}}(\widetilde{\cV}_{\mathbb{H}})\big|_{v_*} = \bar{\xi} \neq 0 \in \Z_2, \quad e^{\mathrm{orb}}(\widetilde{\cV}_{\mathbb{H}})\big|_{v_*} = \xi \in \Z_8, \nonumber \\ p_1^{\mathrm{orb}}(\widetilde{\cV}_{\mathbb{H}})\big|_{v_*} = -2\xi \equiv 6\xi \pmod 8 \in \Z_8,
			\end{align}
			so $p_1^{\mathrm{orb}}(\widetilde{\cV}_{\mathbb{H}})$ has order $4$ in $H^4_{\mathrm{orb}}(\cO_{Q_8, \tau}; \Z) \cong \Z_8$ (fixed by the $v_*$-isotropy representation $\rho_{\mathbb{H}}$ for every voltage assignment $\tau$, including $\tau \equiv 1$).
			\item At the central involution $-1 \in Z(Q_8)$ and at each order-$4$ element $\pm\alpha$ (where $(\alpha, \beta, \delta)$ is any permutation of $(\mathbf{i}, \mathbf{j}, \mathbf{k})$), the squared equivariant analytic torsions of $\tilde{G}_{Q_8, \tau}(\gamma)$ satisfy
			\begin{equation}\label{eq:q8-central-torsion}
				\big(T_{\mathrm{eq}}(\tilde{G}_{Q_8, \tau}(\gamma); -1)\big)^2 = \frac{(8n + 1)\,\det \cL(G_S; \gamma)\,\prod_{\nu \in \{\mathbf{i}, \mathbf{j}, \mathbf{k}\}} \det \cL(G_S; \tau_\nu, \gamma)}{\big(\det \cL(G_S; \cE_{\mathrm{spin}}, \gamma)\big)^2},
			\end{equation}
			\begin{equation}\label{eq:q8-order4-torsion}
				\big(T_{\mathrm{eq}}(\tilde{G}_{Q_8, \tau}(\gamma); \pm\alpha)\big)^2 = \frac{(8n + 1)\,\det \cL(G_S; \gamma)\,\det \cL(G_S; \tau_\alpha, \gamma)}{\det \cL(G_S; \tau_\beta, \gamma)\,\det \cL(G_S; \tau_\delta, \gamma)}.
			\end{equation}
			Multiplying over the four nontrivial conjugacy classes $\{-1\}, \{\pm\mathbf{i}\}, \{\pm\mathbf{j}\}, \{\pm\mathbf{k}\}$ eliminates all abelian twisted determinants and yields
			\begin{equation}\label{eq:q8-conjugacy-product}
				T_{\mathrm{eq}}\big(\tilde{G}_{Q_8, \tau}(\gamma); -1\big) \prod_{\alpha \in \{\mathbf{i}, \mathbf{j}, \mathbf{k}\}} T_{\mathrm{eq}}\big(\tilde{G}_{Q_8, \tau}(\gamma); \alpha\big) = (8n + 1)^2\, \frac{\big(\det \cL(G_S; \gamma)\big)^2}{\det \cL(G_S; \cE_{\mathrm{spin}}, \gamma)} \le (8n + 1)^2,
			\end{equation}
with equality if and only if $\tau$ is gauge-equivalent to the trivial $Q_8$-connection.
\item Write $T(a)=T_{\mathrm{eq}}(\tilde G_{Q_8,\tau}(\gamma);a)$ and $M_0=\sqrt{8n+1}$. Then,
\begin{equation}\label{eq:q8-recovery}
H_\tau=\{1\}\cup\{a\in Q_8\setminus\{1\}:T(a)<M_0\},\qquad
T(-1)=M_0\ \Longleftrightarrow\ H_\tau=\{1\}.
\end{equation}
		\end{enumerate}
	\end{theorem}

	\begin{proof}
(i) The four normalized real characters $8^{-1/2}\chi_\nu$ form an orthonormal basis of the even functions $f(-h)=f(h)$ on $Q_8$. Since $\chi_\nu(h\tau_{uv})=\chi_\nu(h)\chi_\nu(\tau_{uv})$, they give the three signed blocks and, together with $e_{v_*}$, the invariant block of \eqref{eq:q8-real-block-split}. Its positive determinant was computed in the proof of Theorem~\ref{thm:class-detection}.

The map $x\mapsto f_x$, $f_x(h)=2^{-1/2}\inp{h^{-1}}{x}_{\mathbb H}$, is an isometry from $\mathbb H$ onto the odd functions, since the eight quaternions are the two signs of an orthonormal basis. For each edge,
\[
f_{x_u}(h)-f_{x_v}(h\tau_{uv})
=2^{-1/2}\inp{h^{-1}}{x_u-\tau_{uv}x_v}_{\mathbb H}.
\]
This gives the last block of \eqref{eq:q8-real-block-split}. Under $\C^2\cong\mathbb H$ it is the realification of $\cL(G_S;\cE_{\mathrm{spin}},\gamma)$. Each complex eigenspace has twice its complex dimension over $\R$, giving the determinant identity.

(ii) Since $\rho_{\mathrm{spin}}$ takes values in $SU(2)$, its first Chern class vanishes. Its second Chern class $\xi$ generates $H^4(BQ_8;\Z)\cong\Z_8$ by \cite[Proposition 15]{Ebert2010}. Since $H^5(BQ_8;\Z)=0$ by periodicity \cite{CartanEilenberg1956,Thomas1986}, reduction gives $H^4(BQ_8;\Z_2)=\Z_2\langle\bar\xi\rangle$. With the complex orientation, the Euler class is $c_2$, the odd Stiefel--Whitney classes vanish and the even ones are the reductions of the Chern classes \cite[Section 14 and Problem 14-B]{MilnorStasheff1974}. By \cite[Lemmas 14.9 and 15.4, Corollary 15.5]{MilnorStasheff1974},
\[
\rho_{\mathbb H}\otimes_\R\C\cong\rho_{\mathrm{spin}}\oplus\overline{\rho_{\mathrm{spin}}},\qquad
p_1(\rho_{\mathbb H})=c_1(\rho_{\mathrm{spin}})^2-2c_2(\rho_{\mathrm{spin}})=-2\xi.
\]
Proposition~\ref{prop:chiswell-orbifold-splitting}(iii) gives the stated Borel classes.

		(iii) By the intertwining argument of Theorem~\ref{thm:orbifold-classes-supertrace}(i), $\zeta_{1, a}(z; \tilde{G}_{Q_8, \tau}(\gamma)) = \zeta_{0, a}(z; \tilde{G}_{Q_8, \tau}(\gamma))$ for every $a \in Q_8 \setminus \{1\}$, so $(T_{\mathrm{eq}}(\tilde{G}_{Q_8, \tau}(\gamma); a))^2$ coincides with the $a$-equivariant regularized $\zeta$-determinant $\det_\zeta^a(\Delta_0(\gamma)')$ in the sense of \cite[Definitions 7.1 and 7.3]{LimWang2024}. Left translation $\rho_0(a)$ acts as $+I_n$ on $(\ker M_{\mathrm{sym}}^{(8)}(G_S; \gamma))^\perp$, as $\chi_\nu(a) I_n$ on the $\cL(G_S; \tau_\nu, \gamma)$ sector ($\nu \in \{\mathbf{i}, \mathbf{j}, \mathbf{k}\}$), and as $I_n \otimes R_{\mathbb{H}}(a^{-1})$ on the $\cL(G_S; \cV_{\mathbb{H}}, \gamma)$ sector (since $\inp{(a^{-1}h)^{-1}}{x_u}_{\mathbb{H}} = \inp{h^{-1}}{x_u a^{-1}}_{\mathbb{H}}$). When $a = -1$, $\chi_\nu(-1) = +1$ for all $\nu \in \{\mathbf{i}, \mathbf{j}, \mathbf{k}\}$ and $R_{\mathbb{H}}(-1) = -I_4$, so differentiating $\zeta_{0, -1}(z)$ at $z = 0$ and applying (i) yields \eqref{eq:q8-central-torsion}. When $a = \pm\alpha \in \{\pm\mathbf{i}, \pm\mathbf{j}, \pm\mathbf{k}\}$, we have $\chi_\alpha(\pm\alpha) = +1$ and $\chi_\beta(\pm\alpha) = \chi_\delta(\pm\alpha) = -1$, while $J_a := I_n \otimes R_{\mathbb{H}}(a^{-1})$ is orthogonal and satisfies $J_a^2 = -I_{4n}$, so $J_a^\top = -J_a$. Since $A_z := \cL(G_S; \cV_{\mathbb{H}}, \gamma)^{-z}$ is symmetric and commutes with $J_a$,
		\[
		\tr(A_z J_a) = \tr\big((A_z J_a)^\top\big) = \tr(J_a^\top A_z) = -\tr(J_a A_z) = -\tr(A_z J_a),
		\]
forcing $\tr(\cL(G_S; \cV_{\mathbb{H}}, \gamma)^{-z} \rho_0(\pm\alpha)) = 0$ identically for all $z \in \C$. Differentiating $\zeta_{0, \pm\alpha}(z)$ at $z = 0$ therefore produces \eqref{eq:q8-order4-torsion}. Multiplying \eqref{eq:q8-central-torsion} by \eqref{eq:q8-order4-torsion} over $\alpha \in \{\mathbf{i}, \mathbf{j}, \mathbf{k}\}$ cancels $\prod_{\nu \in \{\mathbf{i}, \mathbf{j}, \mathbf{k}\}} (\det \cL(G_S; \tau_\nu, \gamma))^2$ and gives the equality in \eqref{eq:q8-conjugacy-product} upon taking positive square roots. The inequality and equality characterization in \eqref{eq:q8-conjugacy-product} follow immediately from Theorem~\ref{thm:crf-unitary-rigidity}(ii) applied to $\cE_{\mathrm{spin}}$ ($r = 2$) together with injectivity of $\rho_{\mathrm{spin}} : Q_8 \hookrightarrow SU(2)$.

(iv) Every subgroup of $Q_8$ is normal, so $[a]_{Q_8}\cap H_\tau\ne\emptyset$ precisely when $a\in H_\tau$. Every nontrivial subgroup contains $-1$. Thus, Theorem~\ref{thm:class-detection} gives both assertions.
	\end{proof}
The four comparisons in \eqref{eq:q8-recovery} are displayed below. Each entry compares $T(a)$ with $M_0$.
\[
\begin{array}{c|cccc}
H_\tau\backslash a&-1&\mathbf i&\mathbf j&\mathbf k\\ \hline
\{1\}&=&=&=&=\\
\{\pm1\}&<&=&=&=\\
\langle\mathbf i\rangle&<&<&=&=\\
\langle\mathbf j\rangle&<&=&<&=\\
\langle\mathbf k\rangle&<&=&=&<\\
Q_8&<&<&<&<
\end{array}
\]
The subgroup alone does not determine the holonomy homomorphism. For instance, on a graph with two free generators the assignments $(\mathbf i,1)$ and $(1,\mathbf i)$ have the same image and are not simultaneously conjugate.
	\begin{remark}\label{rem:chiral-blindness-lim-wang}
As in Remark~\ref{rem:lim-wang-boundary-modulus}, the grading of the Hodge--Dirac operator pairs its opposite eigenvalues equivariantly and $\eta_a(D_\gamma,s)=0$. The positive torsion satisfies
\[
T_{\mathrm{eq}}(\tilde G_{Q_8,\tau}(\gamma);a)=\exp\!\left(-\tfrac14\dot\zeta_a((D_\gamma')^2,0)\right).
\]
The spinor contribution vanishes for elements of order four because their spin character is zero. The product \eqref{eq:q8-conjugacy-product} isolates the spinor determinant by cancelling the three signed determinants.
	\end{remark}

	\begin{example}\label{ex:q8-lifts-explicit}
		We illustrate Theorem~\ref{thm:q8-lift-invariants} at $\gamma = 1$ on two concrete $Q_8$-branched lifts.
		\begin{enumerate}[(i)]
			\item (\emph{Central holonomy invisible to all abelian quotients on $G = K_3$.}) Let $G = K_3$ on $\{1, 2, 3\}$ with $S = \{1\}$ ($\sigma = 1$), so $\tilde{G}_{Q_8, \tau}$ is a simple graph of order $8(3) + 1 = 25$ and size $8(3 + 1) = 32$ (see Figure~\ref{fig:q8-orbifold}), with $\chi^{\mathrm{orb}}(\cO_{Q_8, \tau}) = \frac{1}{8} - 1 = -\frac{7}{8}$. Assign $\tau_{12} = \mathbf{i}$, $\tau_{23} = \mathbf{j}$, and $\tau_{31} = \mathbf{k}$, so $\Hol_\tau(1, 2, 3, 1) = \mathbf{i}\mathbf{j}\mathbf{k} = -1 \in Z(Q_8)$ (gauge-equivalent via $\eta = (1, \mathbf{i}, -\mathbf{k})$ to $\tau'_{12} = \tau'_{13} = 1$, $\tau'_{23} = -1$). Since $-1 \in \ker \chi_\alpha$, all three abelian classes vanish: $w_1(\cL_{\tau_{\mathbf{i}}}) = w_1(\cL_{\tau_{\mathbf{j}}}) = w_1(\cL_{\tau_{\mathbf{k}}}) = 0$, $\det \cL(G_{\{1\}}; \tau_\alpha) = \det \cL(G_{\{1\}}) = 3$, and $T_{\mathrm{eq}}(\tilde{G}_{Q_8, \tau}; \pm\alpha) = 5 = \sqrt{25}$ for every $\alpha \in \{\mathbf{i}, \mathbf{j}, \mathbf{k}\}$. While the isotropy representation $\rho_{\mathbb{H}}$ at $v_*$ and its Pontryagin class $p_1^{\mathrm{orb}}(\widetilde{\cV}_{\mathbb{H}})|_{v_*} = 6\xi \in \Z_8$ are fixed across all $Q_8$-connections (including the trivial connection $\tau_0 \equiv 1$, where $\det \cL(G_{\{1\}}; \cE_{\mathrm{spin}}) = 3^2 = 9$ and $T_{\mathrm{eq}}(-1) = 5$), here $\rho_{\mathrm{spin}}(-1) = -I_2$ shifts the spinor determinant to $\det \cL(G_{\{1\}}; \cE_{\mathrm{spin}}) = 7^2 = 49$ (cf.\ Example~\ref{ex:theta-triangle-benchmark}(i)), so \eqref{eq:q8-central-torsion} gives
			\[
			T_{\mathrm{eq}}\big(\tilde{G}_{Q_8, \tau}; -1\big) = 5 \cdot \frac{3^2}{49} = \frac{45}{49} < 5, \qquad \kappa(\tilde{G}_{Q_8, \tau}) = 3^4 \cdot 49^2 = 194\,481,
			\]
			distinguishing the central holonomy from $\tau_0 \equiv 1$.
					
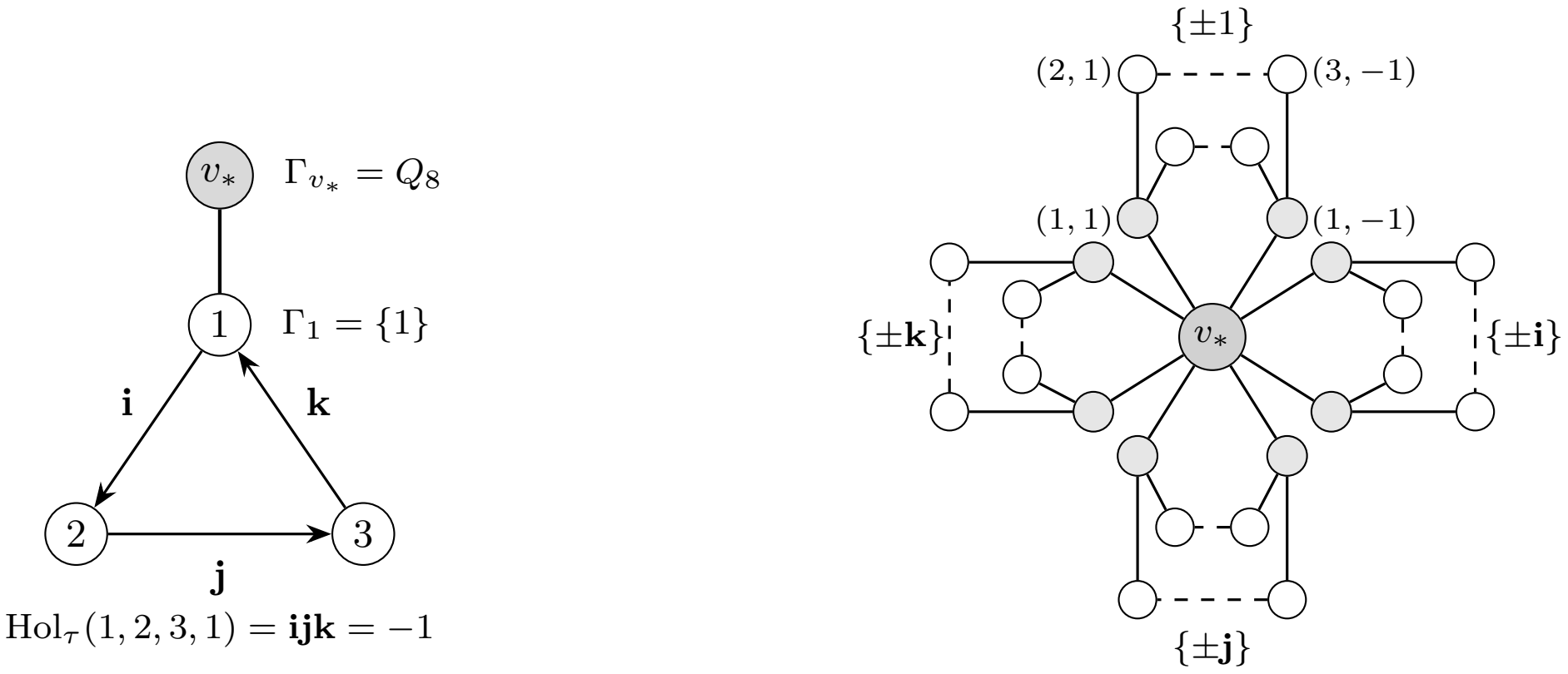
\begin{figure}[H]
				\centering
				\begin{subfigure}[b]{0.40\textwidth}
					\centering
					\begin{tikzpicture}[scale=0.95, every node/.style={font=\footnotesize},
						vtx/.style={circle, draw=black, fill=white, inner sep=1.4pt, minimum size=14pt},
						starv/.style={circle, draw=black, fill=black!15, inner sep=1.2pt, minimum size=15pt}]
						\node[starv] (vs) at (0, 2.15) {$v_*$};
						\node[right=3pt of vs] {\scriptsize $\Gamma_{v_*} = Q_8$};
						\node[vtx] (1) at (0, 0.90) {$1$};
						\node[right=3pt of 1] {\scriptsize $\Gamma_1 = \{1\}$};
						\node[vtx] (2) at (-1.2, -0.85) {$2$};
						\node[vtx] (3) at (1.2, -0.85) {$3$};
						\draw[thick] (vs) -- (1);
						\draw[semithick, ->, >=Stealth] (1) -- (2) node[midway, above left=-1pt] {$\mathbf{i}$};
						\draw[semithick, ->, >=Stealth] (2) -- (3) node[midway, below=2pt] {$\mathbf{j}$};
						\draw[semithick, ->, >=Stealth] (3) -- (1) node[midway, above right=-1pt] {$\mathbf{k}$};
						\node at (0, -1.65) {\scriptsize $\Hol_\tau(1,2,3,1) = \mathbf{i}\mathbf{j}\mathbf{k} = -1$};
						\path (0, -2.1);
					\end{tikzpicture}
					\caption{Quotient $1$-orbifold $\cO_{Q_8,\tau}$ over $Y = K_3 *_{\{1\}} v_*$}
					\label{fig:q8-orbifold-a}
				\end{subfigure}
				\hfill
				\begin{subfigure}[b]{0.57\textwidth}
					\centering
					\begin{tikzpicture}[scale=0.90, every node/.style={font=\scriptsize},
						vtx/.style={circle, draw=black, fill=white, inner sep=0.7pt, minimum size=8.5pt},
						vtx1/.style={circle, draw=black, fill=black!10, inner sep=0.7pt, minimum size=9pt},
						starv/.style={circle, draw=black, fill=black!18, inner sep=1.2pt, minimum size=15pt}]
						\node[starv] (vs) at (0,0) {$v_*$};
						\foreach \ang/\clab in {
							0/{\{\pm 1\}},
							270/{\{\pm\mathbf{i}\}},
							180/{\{\pm\mathbf{j}\}},
							90/{\{\pm\mathbf{k}\}}} {
							\begin{scope}[rotate=\ang]
								\node[vtx1] (p1) at (-0.66, 1.05) {};
								\node[vtx1] (m1) at ( 0.66, 1.05) {};
								\node[vtx]  (p3) at (-0.33, 1.68) {};
								\node[vtx]  (m2) at ( 0.33, 1.68) {};
								\node[vtx]  (p2) at (-0.66, 2.32) {};
								\node[vtx]  (m3) at ( 0.66, 2.32) {};
								\draw[semithick] (vs) -- (p1) (vs) -- (m1);
								\draw[semithick] (p1) -- (p3) (m2) -- (m1);
								\draw[semithick, dashed] (p3) -- (m2);
								\draw[semithick] (p1) -- (p2) (m3) -- (m1);
								\draw[semithick, dashed] (p2) -- (m3);
								\node at (0, 2.75) {$\clab$};
							\end{scope}
						}
						\node[left=1pt]  at (-0.68, 1.02) {\tiny $(1,1)$};
						\node[right=1pt] at ( 0.68, 1.02) {\tiny $(1,-1)$};
						\node[left=1pt]  at (-0.68, 2.34) {\tiny $(2,1)$};
						\node[right=1pt] at ( 0.68, 2.34) {\tiny $(3,-1)$};
					\end{tikzpicture}
					\caption{Planar $25$-vertex lift $\tilde{G}_{Q_8,\tau}$ (four $\Theta_{3,3,2}$ petals wedged at $v_*$)}
					\label{fig:q8-orbifold-b}
				\end{subfigure}
				\caption{The $Q_8$-branched A\c{c}{\i}kme\c{s}e lift of $(K_3)_{\{1\}}$ with central holonomy $-1 \in Z(Q_8)$ (Example~\ref{ex:q8-lifts-explicit}(i)). In the switched gauge $\tau'_{12}=\tau'_{13}=1, \tau'_{23}=-1$, each central coset $\{\pm q\} \in Q_8/Z(Q_8)$ spans a planar $\Theta_{3,3,2}$ petal joined to $v_*$ (dashed edges indicate cross-sign transitions $\tau'_{23}=-1$). Order-$4$ elements exchange the four petals in pairs ($T_{\mathrm{eq}}(\pm\alpha)=5$), whereas $-1 \in Z(Q_8)$ exchanges $(u,q) \leftrightarrow (u,-q)$ inside every petal ($T_{\mathrm{eq}}(-1)=45/49$).}
				\label{fig:q8-orbifold}
			\end{figure}
			\item (\emph{Surjective non-abelian $Q_8$ holonomy on the diamond graph.}) Let $G = K_4 \setminus \{\{3, 4\}\}$ on $\{1, 2, 3, 4\}$ with $S = \{1\}$ ($\sigma = 1$, $b_1(G) = 2$), giving a $33$-vertex simple graph $\tilde{G}_{Q_8, \tau}$. Set $\tau_{12} = \tau_{13} = \tau_{14} = 1$, $\tau_{23} = \mathbf{i}$, and $\tau_{24} = \mathbf{j}$ (generating all of $Q_8$). Then, $\det \cL(G_{\{1\}}) = \kappa(G) = 8$, while \eqref{eq:u1-crf-det} gives $\det \cL(G_{\{1\}}; \tau_{\mathbf{i}}) = \det \cL(G_{\{1\}}; \tau_{\mathbf{j}}) = 8 + 3 \cdot 4 = 20$ and $\det \cL(G_{\{1\}}; \tau_{\mathbf{k}}) = 8 + 4 \cdot 4 = 24$. Taking the block Schur complement of $\cL(G_{\{1\}}; \cE_{\mathrm{spin}})$ with respect to $2 I_4$ on $\{3, 4\}$ leaves $\begin{pmatrix} 3 I_2 & -I_2 + X \\ -I_2 - X & 2 I_2 \end{pmatrix}$ with $X = \frac{1}{2}(\rho_{\mathrm{spin}}(\mathbf{i}) + \rho_{\mathrm{spin}}(\mathbf{j}))$; using $X^2 = -\frac{1}{2}I_2$ gives $\det \cL(G_{\{1\}}; \cE_{\mathrm{spin}}) = 16 \cdot 4 \cdot \det\big(\frac{9}{4}I_2\big) = 324$. Theorem~\ref{thm:q8-lift-invariants}(iii) yields
			\[
			\big(T_{\mathrm{eq}}(-1)\big)^2 = \frac{17600}{729}, \qquad \big(T_{\mathrm{eq}}(\mathbf{i})\big)^2 = \big(T_{\mathrm{eq}}(\mathbf{j})\big)^2 = 11, \qquad \big(T_{\mathrm{eq}}(\mathbf{k})\big)^2 = \frac{396}{25},
			\]
			with $\kappa(\tilde{G}_{Q_8, \tau}) = 8 \cdot 20 \cdot 20 \cdot 24 \cdot 324^2 = 8\,062\,156\,800$, and the product of the four positive torsions equals $\frac{1936}{9} = 33^2 \cdot \frac{8^2}{324} < 33^2 = 1089$, in agreement with \eqref{eq:q8-conjugacy-product}.
		\end{enumerate}
	\end{example}

%%%%%%%%%%%%%%%%%%%%%%%%%%%%%%%%%%%%%%%%%%%

\vspace{0.2cm}
\textbf{Acknowledgement.} Johnny Lim acknowledges the support from the Ministry of Higher Education Malaysia for Fundamental Research Grant Scheme with Project Code:\\
FRGS/1/2025/STG06/USM/02/1.

%%%%%%%%%%%%%%%%%%%%%%%%%%%%%%%%%%%%%%%%%%%
\vspace{0.2cm}
\textbf{Conflicts of interest.} None. 
%%%%%%%%%%%%%%%%%%%%%%%%%%%%%%%%%%%%%%%%%%%

\vspace{0.2cm}
\textbf{Data Availability.} No data is required for this research.

%%%%%%%%%%%%%%%%%%%%%%%%%%%%%%%%%%%%%%%%%%%
%%%%%%%%%%%%%%%%%%%%%%%%%%%%%%%%%%%%%%%%%%%

% Keep MR identifiers in the database and omit them uniformly in the printed list.
\begingroup
\def\MR#1{\unskip}
\bibliography{bibliography}

\providecommand{\bysame}{\leavevmode\hbox to3em{\hrulefill}\thinspace}
\providecommand{\MR}{\relax\ifhmode\unskip\space\fi MR }
% \MRhref is called by the amsart/book/proc definition of \MR.
\providecommand{\MRhref}[2]{%
  \href{http://www.ams.org/mathscinet-getitem?mr=#1}{#2}
}
\providecommand{\href}[2]{#2}
\begin{thebibliography}{10}

\bibitem{Acikmese2015}
B.~A{\c{c}}{\i}kme{\c{s}}e, \emph{Spectrum of {L}aplacians for graphs with
  self-loops}, arXiv preprint arXiv:1505.08133, 2015.

\bibitem{AdemLeidaRuan2007}
A.~Adem, J.~Leida, and Y.~Ruan, \emph{Orbifolds and stringy topology},
  Cambridge Tracts in Mathematics, vol. 171, Cambridge University Press,
  Cambridge, 2007. \MR{2359514}

\bibitem{Atiyah1961}
M.~F. Atiyah, \emph{Characters and cohomology of finite groups}, Inst. Hautes
  {\'E}tudes Sci. Publ. Math. (1961), no.~9, 23--64. \MR{0148722}

\bibitem{AtiyahBott1967}
M.~F. Atiyah and R.~Bott, \emph{A {L}efschetz fixed point formula for elliptic
  complexes: {I}}, Ann. of Math. (2) \textbf{86} (1967), no.~2, 374--407.
  \MR{0212836}

\bibitem{AtiyahSegal1968}
M.~F. Atiyah and G.~B. Segal, \emph{The index of elliptic operators: {II}},
  Ann. of Math. (2) \textbf{87} (1968), no.~3, 531--545. \MR{0236951}

\bibitem{Bacher1997}
R.~Bacher, P.~de~la Harpe, and T.~Nagnibeda, \emph{The lattice of integral
  flows and the lattice of integral cuts on a finite graph}, Bull. Soc. Math.
  France \textbf{125} (1997), no.~2, 167--198. \MR{1478029}

\bibitem{BandBerkolaikoJoynerLiu2026}
R.~Band, G.~Berkolaiko, C.~H. Joyner, and W.~Liu, \emph{Quotients of graph
  operators by symmetry representations}, J. Anal. Math. \textbf{159} (2026),
  121--188.

\bibitem{BelardoEtAl2021}
F.~Belardo, M.~Brunetti, M.~Cavaleri, and A.~Donno, \emph{Constructing
  cospectral signed graphs}, Linear Multilinear Algebra \textbf{69} (2021),
  no.~14, 2717--2732.

\bibitem{Biggs1993}
N.~Biggs, \emph{Algebraic graph theory}, second ed., Cambridge Mathematical
  Library, Cambridge University Press, Cambridge, 1993. \MR{1271140}

\bibitem{BiluLinial2006}
Y.~Bilu and N.~Linial, \emph{Lifts, discrepancy and nearly optimal spectral
  gap}, Combinatorica \textbf{26} (2006), no.~5, 495--519. \MR{2279667}

\bibitem{BismutZhang1992}
J.-M. Bismut and W.~Zhang, \emph{An extension of a theorem by {C}heeger and
  {M}{\"u}ller}, Ast{\'e}risque \textbf{205} (1992), 7--218. \MR{1185803}

\bibitem{BismutZhang1994}
\bysame, \emph{Milnor and {Ray--Singer} metrics on the equivariant determinant
  of a flat vector bundle}, Geom. Funct. Anal. \textbf{4} (1994), no.~2,
  136--212.

\bibitem{BrouwerHaemers2011}
A.~E. Brouwer and W.~H. Haemers, \emph{Spectra of graphs}, Universitext,
  Springer, New York, NY, 2012. \MR{2882891}

\bibitem{Brown1982}
K.~S. Brown, \emph{Cohomology of groups}, Graduate Texts in Mathematics,
  vol.~87, Springer-Verlag, New York-Berlin, 1982. \MR{0672956}

\bibitem{BrydgesFrohlichSeiler1979}
D.~Brydges, J.~Fr{\"o}hlich, and E.~Seiler, \emph{On the construction of
  quantized gauge fields. {I}. {G}eneral results}, Ann. Physics \textbf{121}
  (1979), no.~1-2, 227--284, Preprint {IHES/P/78/237} (1978).

\bibitem{CartanEilenberg1956}
H.~Cartan and S.~Eilenberg, \emph{Homological algebra}, Princeton University
  Press, Princeton, NJ, 1956. \MR{0077480}

\bibitem{Cassels1997}
J.~W.~S. Cassels, \emph{An introduction to the geometry of numbers}, Classics
  in Mathematics, Springer-Verlag, Berlin, 1997. \MR{1434478}

\bibitem{CavaleriDonno2022}
M.~Cavaleri and A.~Donno, \emph{On cospectrality of gain graphs}, Spec.
  Matrices \textbf{10} (2022), 343--365.

\bibitem{Chaiken1982}
S.~Chaiken, \emph{A combinatorial proof of the all minors matrix tree theorem},
  SIAM J. Algebraic Discrete Methods \textbf{3} (1982), no.~3, 319--329.
  \MR{0666857}

\bibitem{CheegerSimons1985}
J.~Cheeger and J.~Simons, \emph{Differential characters and geometric
  invariants}, Geometry and Topology ({C}ollege {P}ark, {M}d., 1983/84),
  Lecture Notes in Math., vol. 1167, Springer, Berlin, 1985, pp.~50--80.
  \MR{0827262}

\bibitem{Chiswell1976}
I.~M. Chiswell, \emph{Exact sequences associated with a graph of groups}, J.
  Pure Appl. Algebra \textbf{8} (1976), no.~1, 63--74. \MR{0399296}

\bibitem{Chung1997}
F.~R.~K. Chung, \emph{Spectral graph theory}, CBMS Regional Conference Series
  in Mathematics, vol.~92, American Mathematical Society, Providence, RI, 1997.
  \MR{1421568}

\bibitem{CvetkovicRowlinsonSimic2010}
D.~M. Cvetkovi{\'c}, P.~Rowlinson, and S.~Simi{\'c}, \emph{An introduction to
  the theory of graph spectra}, London Mathematical Society Student Texts,
  vol.~75, Cambridge University Press, Cambridge, 2010. \MR{2571608}

\bibitem{Diestel2005}
R.~Diestel, \emph{Graph theory}, third ed., Graduate Texts in Mathematics, vol.
  173, Springer-Verlag, Berlin, 2005. \MR{2159259}

\bibitem{Ebert2010}
J.~Ebert, \emph{The icosahedral group and the homotopy of the stable mapping
  class group}, M{\"u}nster J. Math. \textbf{3} (2010), 221--232.

\bibitem{EngelSchneider1980}
G.~M. Engel and H.~Schneider, \emph{Matrices diagonally similar to a symmetric
  matrix}, Linear Algebra Appl. \textbf{29} (1980), 131--138.

\bibitem{Forman1993}
R.~Forman, \emph{Determinants of {L}aplacians on graphs}, Topology \textbf{32}
  (1993), no.~1, 35--46. \MR{1204404}

\bibitem{GhorbaniEtAl2020}
E.~Ghorbani, W.~H. Haemers, H.~R. Maimani, and L.~Parsaei~Majd, \emph{On
  sign-symmetric signed graphs}, Ars Math. Contemp. \textbf{19} (2020), no.~1,
  83--93.

\bibitem{GhoshZakharov2023}
A.~Ghosh and D.~Zakharov, \emph{The {Prym} variety of a dilated double cover of
  metric graphs}, arXiv:2303.03904, 2023.

\bibitem{GodsilMcKay1982}
C.~D. Godsil and B.~D. McKay, \emph{Constructing cospectral graphs},
  Aequationes Math. \textbf{25} (1982), no.~2-3, 257--268. \MR{0730486}

\bibitem{GrossTucker1977}
J.~L. Gross and T.~W. Tucker, \emph{Generating all graph coverings by
  permutation voltage assignments}, Discrete Math. \textbf{18} (1977), no.~3,
  273--283. \MR{0465917}

\bibitem{GrossmanKulkarniSchochetman1995}
J.~W. Grossman, D.~M. Kulkarni, and I.~E. Schochetman, \emph{On the minors of
  an incidence matrix and its {S}mith normal form}, Linear Algebra Appl.
  \textbf{218} (1995), 213--224. \MR{1324059}

\bibitem{HornJohnson2013}
R.~A. Horn and C.~R. Johnson, \emph{Matrix analysis}, second ed., Cambridge
  University Press, Cambridge, 2013. \MR{2978290}

\bibitem{KasselLevy2021}
A.~Kassel and T.~L{\'e}vy, \emph{Covariant {Symanzik} identities}, Probab.
  Math. Phys. \textbf{2} (2021), no.~3, 419--475.

\bibitem{Kenyon2011}
R.~Kenyon, \emph{Spanning forests and the vector bundle {L}aplacian}, Ann.
  Probab. \textbf{39} (2011), no.~5, 1983--2017. \MR{2884879}

\bibitem{Kim2017}
M.~K. Kim, \emph{Equivariant vector bundles over graphs}, J. Korean Math. Soc.
  \textbf{54} (2017), no.~1, 227--248.

\bibitem{KobayashiNomizu1963}
S.~Kobayashi and K.~Nomizu, \emph{Foundations of differential geometry,
  {V}ol.~{I}}, Interscience Publishers, New York-London, 1963. \MR{0152974}

\bibitem{KobayashiNomizu1969}
\bysame, \emph{Foundations of differential geometry, {V}ol.~{II}}, Interscience
  Publishers, New York-London-Sydney, 1969. \MR{0238225}

\bibitem{LawsonMichelsohn1989}
H.~B. Lawson, Jr. and M.-L. Michelsohn, \emph{Spin geometry}, Princeton
  Mathematical Series, vol.~38, Princeton University Press, Princeton, NJ,
  1989. \MR{1031992}

\bibitem{LeJan2017}
Y.~Le~Jan, \emph{{Markov} loops, coverings and fields}, Ann. Fac. Sci. Toulouse
  Math. (6) \textbf{26} (2017), no.~2, 401--416.

\bibitem{Lim2025}
J.~Lim, \emph{Closed walks of low dimension and twisted moments on self-loop
  graphs}, Bull. Malays. Math. Sci. Soc. \textbf{48} (2025), no.~6, Paper No.
  194.

\bibitem{Lim2026}
\bysame, \emph{Equivariant analytic spectral invariants of
  {A}{\c{c}}{\i}kme{\c{s}}e lifts of graphs with self-loops}, arXiv preprint
  arXiv:2608.29982, 2026.

\bibitem{LimWang2024}
J.~Lim and H.~Wang, \emph{Equivariant spectral flow and equivariant
  {$\eta$}-invariants on manifolds with boundary}, Internat. J. Math.
  \textbf{35} (2024), no.~4, Paper No. 2450006, 44. \MR{4727283}

\bibitem{Loewy1986}
R.~Loewy, \emph{Principal minors and diagonal similarity of matrices}, Linear
  Algebra Appl. \textbf{78} (1986), 23--64.

\bibitem{LottRothenberg1991}
J.~Lott and M.~Rothenberg, \emph{Analytic torsion for group actions}, J.
  Differential Geom. \textbf{34} (1991), no.~2, 431--481. \MR{1131439}

\bibitem{McKeanSinger1967}
H.~P. McKean, Jr. and I.~M. Singer, \emph{Curvature and the eigenvalues of the
  {L}aplacian}, J. Differential Geom. \textbf{1} (1967), 43--69. \MR{0217739}

\bibitem{Melikhov2009}
S.~A. Melikhov, \emph{The {van Kampen} obstruction and its relatives}, Proc.
  Steklov Inst. Math. \textbf{266} (2009), 142--176.

\bibitem{MeyerZakharov2025}
M.~Meyer and D.~Zakharov, \emph{Chip-firing on graphs of groups}, Discrete
  Math. \textbf{348} (2025), no.~12, 114631.

\bibitem{MilnorStasheff1974}
J.~W. Milnor and J.~D. Stasheff, \emph{Characteristic classes}, Annals of
  Mathematics Studies, no.~76, Princeton University Press, Princeton, NJ, 1974.
  \MR{0440554}

\bibitem{Mitchell2011}
S.~A. Mitchell, \emph{Notes on principal bundles and classifying spaces},
  Lecture notes, University of Washington, June 2011.

\bibitem{RaySinger1971}
D.~B. Ray and I.~M. Singer, \emph{{$R$}-torsion and the {L}aplacian on
  {R}iemannian manifolds}, Adv. in Math. \textbf{7} (1971), 145--210.
  \MR{0295381}

\bibitem{ReinerTseng2014}
V.~Reiner and D.~Tseng, \emph{Critical groups of covering, voltage and signed
  graphs}, Discrete Math. \textbf{318} (2014), 10--40.

\bibitem{RisingEtAl2015}
J.~Rising, A.~Kulesza, and B.~Taskar, \emph{An efficient algorithm for the
  symmetric principal minor assignment problem}, Linear Algebra Appl.
  \textbf{473} (2015), 126--144.

\bibitem{RohrleZakharov2025}
F.~R{\"o}hrle and D.~Zakharov, \emph{The tropical {$n$}-gonal construction},
  Algebr. Comb. \textbf{8} (2025), no.~2, 319--378.

\bibitem{Schwenk1973}
A.~J. Schwenk, \emph{Almost all trees are cospectral}, New Directions in the
  Theory of Graphs ({P}roc. {T}hird {A}nn {A}rbor {C}onf., {U}niv. {M}ichigan,
  {A}nn {A}rbor, {M}ich., 1971), Academic Press, New York, 1973, pp.~275--307.

\bibitem{Serre1977}
J.-P. Serre, \emph{Linear representations of finite groups}, Graduate Texts in
  Mathematics, vol.~42, Springer-Verlag, New York-Heidelberg, 1977.
  \MR{0450380}

\bibitem{Serre1980}
\bysame, \emph{Trees}, Springer-Verlag, Berlin-New York, 1980. \MR{0607504}

\bibitem{Thomas1986}
C.~B. Thomas, \emph{Characteristic classes and the cohomology of finite
  groups}, Cambridge Studies in Advanced Mathematics, vol.~9, Cambridge
  University Press, Cambridge, 1986. \MR{0878978}

\bibitem{UrschelEtAl2017}
J.~Urschel, V.-E. Brunel, A.~Moitra, and P.~Rigollet, \emph{Learning
  determinantal point processes with moments and cycles}, Proceedings of the
  34th International Conference on Machine Learning, Proceedings of Machine
  Learning Research, vol.~70, 2017, pp.~3511--3520.

\bibitem{Wall1961}
C.~T.~C. Wall, \emph{Rational {E}uler characteristics}, Proc. Cambridge Philos.
  Soc. \textbf{57} (1961), 182--184. \MR{0122853}

\bibitem{Whitehead1978}
G.~W. Whitehead, \emph{Elements of homotopy theory}, Graduate Texts in
  Mathematics, vol.~61, Springer-Verlag, New York-Berlin, 1978. \MR{0516508}

\bibitem{Zaslavsky1982}
T.~Zaslavsky, \emph{Signed graphs}, Discrete Appl. Math. \textbf{4} (1982),
  no.~1, 47--74. \MR{0676405}

\end{thebibliography}
\endgroup
\bibliographystyle{amsplain}

%%%%%%%%%%%%%%%%%%%%%%%%%%%%%%%%%%%%%%%%%%%%%

\end{document}